\documentclass[11pt]{article}
\usepackage[letterpaper,margin=0.9in,headheight=14pt]{geometry}
\usepackage[T1]{fontenc}
\usepackage{lmodern,microtype}
\usepackage{amsmath,amssymb,amsthm,mathtools,bm}
\usepackage{booktabs,array}
\usepackage[numbers,sort&compress]{natbib}
\usepackage{algorithm,algpseudocode}
\usepackage{enumitem,placeins,needspace,fancyhdr}
\usepackage[hyphens]{url}
\usepackage[hidelinks,pdfauthor={Kimon Antonakopoulos and Stephen J. Wright},pdftitle={Accelerated Second-Order Methods for Monotone Equations under Higher-Order Smoothness}]{hyperref}
\usepackage{xcolor}
\usepackage{graphicx}

\newcommand{\R}{\mathbb R}
\newcommand{\norm}[1]{\left\lVert #1\right\rVert}
\newcommand{\ip}[2]{\left\langle #1,#2\right\rangle}
\newcommand{\sym}{\operatorname{sym}}
\newcommand{\Gap}{\operatorname{Gap}}
\newcommand{\D}{\mathrm D}
\newcommand{\F}{\mathcal F}
\newcommand{\Smat}{\mathcal S}
\newcommand{\FD}{\textnormal{\textsc{FDStep}}}

\newtheorem{theorem}{Theorem}[section]
\newtheorem{lemma}[theorem]{Lemma}
\newtheorem{proposition}[theorem]{Proposition}
\newtheorem{corollary}[theorem]{Corollary}
\theoremstyle{definition}
\newtheorem{assumption}{Assumption}[section]
\newtheorem{definition}{Definition}[section]
\theoremstyle{remark}
\newtheorem{remark}[theorem]{Remark}
\numberwithin{equation}{section}
\algrenewcommand\algorithmicrequire{\textbf{Input:}}
\algrenewcommand\algorithmicensure{\textbf{Output:}}
\algrenewcommand\algorithmicindent{1.1em}
\algrenewcommand\algorithmiccomment[1]{\hfill\(\triangleright\)\ \textit{#1}}
\allowdisplaybreaks[2]
\newif\ifshoweditnotes
\showeditnotesfalse

\newcommand{\sw}[1]{\ifshoweditnotes\textcolor{purple}{{[Steve: #1]}}\fi}

\title{Accelerated Second-Order Methods for Monotone Equations\newline under Higher-Order Smoothness}
\newcommand{\AntonakopoulosUnit}{Wisconsin Institute for Discovery}
\newcommand{\WrightUnit}{Department of Computer Sciences}
\newcommand{\AuthorUniversity}{University of Wisconsin--Madison}
\newcommand{\AuthorEmail}[1]{\href{mailto:#1}{\texttt{#1}}}
\author{Kimon Antonakopoulos\\
{\small\AntonakopoulosUnit}\\
{\small\AuthorUniversity}\\
{\small\AuthorEmail{antonakopoul@wisc.edu}}
\and
Stephen J. Wright\\
{\small\WrightUnit}\\
{\small\AuthorUniversity}\\
{\small\AuthorEmail{swright@cs.wisc.edu}}}
\date{November 5, 2026\\[2pt]\small Revised December 6, 2026}
\begin{document}
\maketitle
\vspace{-2em}
\begin{abstract}
We describe a method for solving the equation $A(x)=0$, where $A:\R^n\to\R^n$ is a monotone operator whose second derivative is Lipschitz continuous. The method uses only values and Jacobians of $A$; its second derivative is never evaluated or formed. For a prescribed number $T$ of outer iterations, the method returns a point at which the residual norm is $O(T^{-4})$, using $O(T\log(2+\kappa T))$ evaluations each of the operator and its Jacobian and the same order of nonsymmetric linear-system solves, where $\kappa$ depends on the initial problem data. This rate matches that of accelerated methods that also use second derivatives of the operator. The outer loop is an accelerated Halpern iteration, whose approximate proximal points are computed by following a path of anchored, regularized equations. Each step along this path solves a reflected model of the operator, which uses operator values at two points to supply the second-order Taylor information needed for third-order local convergence. The model equation is solved by a Newton continuation method that uses full nonsymmetric Jacobians; a curvature estimate derived from monotonicity shows that its cost is logarithmic. Our analysis accounts for all inner iterations and unsuccessful trials and gives explicit constants. We also describe a joint choice of the inner regularization parameters and a restart procedure that removes the need to know the distance from the starting point to a solution.
\end{abstract}
\vspace{0.4em}

% BEGIN sections/01_introduction.tex
\section{Introduction}\label{sec:intro}
We study the monotone equation $A(x^\star)=0$, where $A:\R^n\to\R^n$ is a monotone operator, that is, $\langle A(u)-A(v),u-v \rangle \ge 0$ for all $u,v \in \R^n$. This formulation includes smooth unconstrained convex minimization, convex--concave saddle-point problems, and fixed-point equations for nonexpansive mappings, without requiring $A$ to admit a scalar potential \citep{ryuboyd2016,bauschkecombettes2017}. Our central question is: 
\begin{center}
\emph{Can accelerated third-order convergence be attained using only operator values and full Jacobians?}
\end{center}
We answer this question for globally monotone $C^2$ operators with a globally Lipschitz second derivative and a nonempty zero set. The method never evaluates or forms the second-derivative tensor $\partial^2A$. After $T$ outer iterations, its last iterate has residual $O(T^{-4})$, with $O(T\log(2+\kappa T))$ evaluations of each available oracle and the same order of nonsymmetric linear-system solves. Here $\kappa$ depends only on the initial problem data. The bound includes all nonlinear inner iterations and unsuccessful trials. 
{\em The accelerated third-order rate is obtained with second-order information}, up to logarithmic overhead in oracle complexity.

The method has three nested components. An accelerated inexact proximal iteration specifies a sequence of strongly monotone equations. An anchored regularization procedure solves these equations from predictors supplied by the outer iteration. Each local step is implemented by Newton continuation on a reflected operator model. At a center $w$, the identity
\[
 \frac{F(w+s)+F(w-s)}2
 =F(w)+\frac12\partial^2F(w)[s,s]+O(L\|s\|^3)
\]
recovers quadratic Taylor information from values of the auxiliary operator $F$. These operators are known affine perturbations of $A$, so their values and Jacobians are available from the original oracle. Adding $\partial F(w)s$ and a cubic regularization produces a monotone model whose full Jacobian can also be evaluated without a tensor oracle.

The main analytical task is to implement these model steps at a cost compatible with acceleration. Monotonicity controls the symmetric part of the Jacobian but does not turn a general operator equation into convex minimization. We derive a curvature estimate in the metric induced by that symmetric part while retaining the entire nonsymmetric Jacobian in each Newton system. The estimate provides a uniform local convergence neighborhood and a logarithmic continuation bound for a computable relative cubic residual test. The anchored solver then converts these local steps into approximate proximal points. An exact-square potential estimate bounds the aggregate predictor distances and, consequently, the total number of reflected steps. The proof therefore separates accelerated outer progress from the work needed to obtain it.

The outer schedule is the order-three specialization of the accelerated Halpern framework of \citet{zhang2026}. Our contribution is its fully accounted-for realization using only $(A,\partial A)$ for general monotone equations. We also give an explicit calibration of the anchoring and continuation parameters and a residual-certified restart procedure for an unknown initial solution distance. The analysis is global, Euclidean, and exact-arithmetic.
Strong monotonicity is required only for auxiliary equations.

\subsection*{Relation to previous work}\label{sec:related}
\paragraph{Higher-order variational-inequality methods.}
Extragradient and proximal constructions are basic tools for smooth monotone problems. Mirror-prox attains an $O(T^{-1})$ gap bound for Lipschitz monotone operators \citep{nemirovski2004}; the Newton proximal extragradient method incorporates Jacobian information through approximate proximal steps \citep{monteiro2012}. \citet{bullins2022} develop higher-order extensions, while generalized optimistic methods \citep{jiangmokhtari2025} and search-free tensor methods \citep{adil2022,linjordan2025} provide related regularized constructions. Under Lipschitz continuity of the $(p-1)$st derivative, the latter attain weak-gap bounds of order $T^{-(p+1)/2}$. A bound on the number of tensor-model steps does not, by itself, determine the cost of implementing them with lower-order information.

\paragraph{Anchoring and residual acceleration.}
Potential-based Halpern methods yield residual guarantees for monotone inclusions \citep{diakonikolas2020}. \citet{yoonryu2021} combine anchoring with extragradient steps and obtain an $O(T^{-2})$ last-iterate bound on the squared residual. In higher-order minimax optimization, \citet{chenminimax2025} obtain $\widetilde O(\epsilon^{-4/7})$ second-order complexity for the duality gap, with a subsequent higher-order extension \citep{chenminimax2026}. For general monotone variational inequalities, \citet{chen2026} introduce an anchored tensor solver. \citet{zhang2026} combine it with accelerated Halpern iteration and attain the residual exponent $(3p-1)/2$. Their order-$p$ oracle includes derivatives through order $p-1$: exponent four at $p=3$ therefore uses $(A,\partial A,\partial^2A)$. Our method removes the last of these queries while retaining the $O(T^{-4})$ rate. \sw{added this last phrase - OK?} This is an oracle-order reduction under higher regularity, not an improvement over their $p=2$ guarantee on the entire Lipschitz-Jacobian class. The constrained formulation of \cite{zhang2026} is also broader than the unconstrained monotone equations setting considered here.

\paragraph{Concurrent work on Jacobian-only methods.}
The LongTails project of \citet{tyurin2026longtails} also obtains a dimension-independent oracle bound for the last-iterate residual of an unconstrained monotone equation with Lipschitz second derivative, using only values and full Jacobians \citep{longtails2026homotopy}. For fixed problem data, their method reaches $\|A(u)\|\le\varepsilon$ in $O(\varepsilon^{-1/4}\log^2(1/\varepsilon))$ calls to each oracle. It applies Newton corrections directly along a Tikhonov regularization path. Our reflected cubic model yields $O(\varepsilon^{-1/4}\log(1/\varepsilon))$ operator evaluations, Jacobian evaluations, and nonsymmetric linear solves for the same residual criterion.

\paragraph{Lower-order implementations and approximate models.}
\citet{nesterov2021} obtains a superfast second-order method for convex minimization by replacing third-order tensor contractions with central gradient differences and solving a scalar auxiliary problem. \citet{kamzolovgasnikov2020} combine this principle with faster tensor acceleration. Their guarantees concern objective values; ours concerns the norm of a general monotone operator. The scalar subproblem argument does not transfer directly: the gradient of $s\mapsto\tfrac12\langle Js,s\rangle$ is $\sym(J)s$, not $Js$. Our local subproblem is therefore an operator equation. Its Newton corrections use fresh Jacobians at reflected points, unlike Nesterov's cached-Hessian construction. \citet{huangzhang2025} give an approximation-based regularized extragradient framework and the radial-error geometry underlying our local cubic estimate. We establish the residual certificates and implementation costs needed to combine that estimate with acceleration.

\paragraph{Nonsymmetric subproblems and their computational cost.}
Nonsymmetry is already accommodated in monotone-operator theory \citep{ryuboyd2016} and in Newton methods for self-concordant monotone operators \citep[Chapter~7]{nesterovnemirovskii1994}. Parameter continuation with Newton corrections is classical \citep{allgowergeorg1990}. More recent work gives explicit second-order subproblem routines \citep{linmertikopoulos2026}, homotopy inexact proximal-Newton methods \citep{alves2024}, and operator-based relative smoothness for mirror-free proximal methods \citep{vyasbullins2026}. The latter's third-order model retains the second derivative of the operator. Here the required metric estimates follow from global monotonicity and Lipschitz continuity of $\partial^2A$, and they enforce the particular relative cubic certificate used by our accelerated construction. Inexact Jacobians \citep{agafonov2024} and derivative reuse \citep{chenlazy2025} address complementary computational questions.

\paragraph{Scope of complexity comparisons.}
Weak gaps, operator residuals, tangent residuals, and objective errors are different performance criteria. Query domains also matter: the complete-jet lower bounds of \citet{haihanzhang2026} use feasible queries on a compact convex set, whereas the present method evaluates reflected points throughout $\R^n$ under global assumptions. We do not transfer lower bounds between these models without a reduction. Our guarantee is a second-order realization of accelerated third-order convergence, with the work of all nested solves counted explicitly.

\paragraph{Organization.}
Section~\ref{sec:setting} states the problem, assumptions, and oracle model. Section~\ref{sec:components-overview} specifies  the algorithms in full. 
Section~\ref{sec:analysis} starts with the main convergence and complexity theorem and then analyzes each component and their composition. Section~\ref{sec:parameters} explains the parameter choices, and Section~\ref{sec:discussion} discusses the scope of the result. Appendix~\ref{app:scalar} records the elementary numerical estimates used in the proofs, and Appendix~\ref{app:numerics} reports numerical tests in which the algorithms are run as specified and the bounds of Section~\ref{sec:analysis} are compared with the quantities observed along the runs.

% END sections/01_introduction.tex

\FloatBarrier

% BEGIN sections/02_setting.tex
\section{Problem setting}\label{sec:setting}
We consider the unconstrained monotone equation
\begin{equation}\label{eq:monotone-equation}
 \text{find }x^\star\in\R^n\quad\text{such that}\quad A(x^\star)=0,
\end{equation}
where $A:\R^n\to\R^n$ is single-valued. On $\R^n$, this problem is equivalent to the variational inequality $\langle A(x^\star),x-x^\star\rangle\ge0$ for every $x\in\R^n$. Indeed, choosing $x=x^\star-A(x^\star)$ proves the nontrivial implication.

\begin{assumption}[Monotonicity, regularity, and solvability]\label{ass:problem}
The zero set of $A$ is nonempty. For some $L\ge0$, we have
\begin{equation}\label{eq:assumptions}
\begin{aligned}
 &A\in C^2(\R^n;\R^n),\\
 &\langle A(u)-A(v),u-v\rangle\ge0
       &&\text{for all }u,v\in\R^n,\\
 &\|\partial^2A(u)-\partial^2A(v)\|\le L\|u-v\|
       &&\text{for all }u,v\in\R^n.
\end{aligned}
\end{equation}
\end{assumption}
Vector norms are Euclidean, matrix norms are spectral, and the norm of a bilinear map $B:\R^n\times\R^n\to\R^n$ is
$\|B\|=\sup_{\|u\|=\|v\|=1}\|B[u,v]\|$.
We write $\sym(J)=(J+J^\top)/2$ and use  $X \succeq Y$ for symmetric matrices $X$ and $Y$ to mean that $X-Y$ is positive semidefinite (and $X\succ Y$ to mean that $X-Y$ is positive definite).
% the Loewner order \sw{What is this, and do we really need it?} for symmetric matrices. 
All regularity conditions hold globally, including at reflected query points. The operator need not be strongly monotone or admit a scalar potential, and its Jacobian need not be symmetric. Lipschitz continuity of $\partial^2A$ does not require a third derivative to exist everywhere.

\subsection{Oracle model and performance criteria}\label{subsec:oracle}
At any point $w\in\R^n$, the available oracle returns $A(w)$ and the full matrix $\partial A(w)$. We call this a \emph{second-order oracle}; the order convention counts $A$ as first-order information. No evaluation of $\partial^2A$, exact resolvent, or general variational-inequality solver is available. All evaluations and linear-system solves are exact. We count operator evaluations, Jacobian evaluations, and linear solves separately. Scalar arithmetic, comparisons, and square and cube roots have unit cost; dense elimination requires $O(n^3)$ operations per linear solve in addition to oracle costs.

Our primary performance criterion is the residual $\|A(u)\|$. For a compact test set $\mathcal X$ containing a zero, we also use the restricted Minty gap
\begin{equation}\label{eq:gap-definition}
 \Gap_{\mathcal X}(u)=\sup_{z\in\mathcal X}\langle A(z),u-z\rangle.
\end{equation}
This quantity is nonnegative, since a zero belongs to $\mathcal X$. The output need not lie in $\mathcal X$. No claim about a constrained VI is implicit in this definition.

\subsection{Motivating examples}\label{subsec:applications}
The following familiar formulations fall within the stated class whenever the associated operator satisfies Assumption~\ref{ass:problem} \citep{ryuboyd2016,bauschkecombettes2017}.

\paragraph{Convex minimization.}
For a differentiable convex function $f:\R^n\to\R$, the choice $A=\nabla f$ turns \eqref{eq:monotone-equation} into the first-order optimality condition for unconstrained minimization. The permitted oracle then evaluates the gradient and Hessian of $f$; the higher regularity assumption concerns its third derivative.

\paragraph{Saddle points and games.}
For a smooth convex--concave function $\mathcal L:\R^{n_1}\times\R^{n_2}\to\R$, the operator
\[
 A(\theta,\phi)=\bigl(\nabla_\theta\mathcal L(\theta,\phi),
                      -\nabla_\phi\mathcal L(\theta,\phi)\bigr),
 \qquad n=n_1+n_2,
\]
is monotone, and its zeros are precisely the unconstrained saddle points. These are the Nash equilibria of the associated two-player zero-sum game. More generally, for a smooth game with losses $\ell_i(x_i;x_{-i})$ convex in each player's own action, the pseudogradient $A(x)=(\nabla_{x_i}\ell_i(x))_{i=1}^m$ collects the individual optimality conditions. Its zeros are Nash equilibria. In a general game, monotonicity of this pseudogradient is an additional assumption, not a consequence of individual convexity. Player interactions generally produce a nonsymmetric Jacobian; no potential is needed in our analysis.

\paragraph{Fixed points.}
If $\mathcal T:\R^n\to\R^n$ is nonexpansive, then $A=I-\mathcal T$ is monotone because
\[
 \langle A(u)-A(v),u-v\rangle
 \ge \|u-v\|^2-\|\mathcal T(u)-\mathcal T(v)\|\|u-v\|\ge0.
\]
The equation $A(x^\star)=0$ is equivalent to $\mathcal T(x^\star)=x^\star$. The smoothness and existence conditions in Assumption~\ref{ass:problem} remain additional requirements; nonexpansiveness alone does not imply them.

% END sections/02_setting.tex

\FloatBarrier

%%% ZZZZZ steve position marker

% BEGIN sections/03_framework.tex
\section{Algorithmic framework}\label{sec:components-overview}
Our method has three nested levels: an accelerated inexact proximal iteration,
an anchored solver for its proximal equations, and a reflected Newton-continuation
routine for each local step. The call hierarchy is
\[
 \textsc{FineGrad}\ \longrightarrow\ \textsc{AnchoredSolve}
 \ \longrightarrow\ \textsc{FDStep}\ \longrightarrow\ \textsc{Extrapolate}.
\]
The last call is omitted when the local residual is already sufficiently small.
An optional distance-doubling wrapper surrounds the entire computation. We specify
all routines here, using the names above.
Section~\ref{sec:analysis} proves their termination, accuracy, and oracle complexity.

\subsection{Inputs, notation, and oracle information}
\label{subsec:components-inputs}
A fixed-horizon run takes $x_0\in\R^n$, an integer $T\ge1$ (the outer horizon), and constants $H$, $D$, and $\lambda$ satisfying
\[
 H>0,\quad H\ge L,\qquad D\ge\|x_0-x^\star\|,
 \qquad \lambda\in[1/400,1].
\]
Here $L$ is from  \eqref{eq:assumptions}, $H$ is a supplied  bound on $L$, and $\lambda$
scales the proximal steps. 
% The original field is $A$, \sw{Why are we now calling it a "field"?} and 
For the original operator $A$, the proximal operator is $G_t$ defined below in \eqref{eq:components-proximal}.
% We use $F$ to denote the  auxiliary operator $F$  \sw{Don't we need to define "auxiliary operator"? Is this used? Not much} 
Every local operator $F$ has the affine form
\begin{equation}\label{eq:components-affine}
 F(z)=A(z)+\nu z-b,\qquad
 \partial F(z)=\partial A(z)+\nu I,\qquad
 \partial^2F(z)=\partial^2A(z),
\end{equation}
with known $\nu>0$ and $b\in\R^n$. Thus each value or Jacobian evaluation of $F$
uses one corresponding query to the original oracle. The coefficients and the
local center are fixed during an individual model solve.

\begin{definition}[Oracle interfaces and monitored state]
\label{def:components-state}
Every operator argument supplies exact value and full-Jacobian evaluations.
All point-valued routines return a point, not a displacement. 
There is an optional shared-record argument $\mathcal C$.
A direct run uses $\mathcal C=\varnothing$. \sw{what is a "direct run"?}
In distance-adaptive mode, all nested calls share a
record $\mathcal C=(D,T,c)$, passed by reference, where $c$ counts admitted
\textsc{FDStep} calls, $T$ is an iteration count, and $D$ is the diameter defined above.
A fresh distance guess initializes $c=0$.
The signal \textsc{RejectGuess} aborts the entire current outer run and transfers
to the wrapper's next guess; it is not a point. By contrast, \textsf{NextTrial}
restarts only the anchored solver's radius trial and does not reset $c$. 
% \sw{I added some more explanation into this definition. the GPT writing is already really sketchy.}
\end{definition}
The algorithms never query an exact resolvent, a tensor, a spectral norm, or a
distance to an unknown solution.

\subsection{The accelerated inexact proximal iteration}
\label{subsec:components-outer}
The outer schedules are
\begin{equation}\label{eq:components-schedule}
 \eta_0=\frac{\lambda}{HD^2},\qquad
 \eta_t=\eta_0\frac{(t+5)(t+6)(t+7)}{210},\qquad
 \beta_t=\frac4{t+4},\qquad \delta_T=\frac{D}{T^{3/2}}.
\end{equation}
Set $x_t=y_t=x_0$ at $t=0$. For $t\ge1$, use the previous accepted point and its
cached value $v_{t-1}=A(u_{t-1})$ to form
\begin{equation}\label{eq:components-predictor}
 x_t=(1-\beta_t)u_{t-1}+\beta_t x_0,\qquad
 y_t=x_t-\eta_t v_{t-1}.
\end{equation}
The proximal center $x_t$ and the starting predictor $y_t$ have distinct roles.
With $\mu_t=1/\eta_t$, the operator
\begin{equation}\label{eq:components-proximal}
 G_t(z)=A(z)+\mu_t(z-x_t)
\end{equation}
has the unique zero $P_{\eta_t}(x_t)$, where $P_\eta=(I+\eta A)^{-1}$.
This exact point is an analysis object, not an oracle. Its approximation is
accepted under the computable condition
\begin{equation}\label{eq:components-proximal-certificate}
 \|G_t(u_t)\|\le\mu_t\delta_T,
 \qquad\text{equivalently}\qquad
 \|u_t-x_t+\eta_tA(u_t)\|\le\delta_T.
\end{equation}

\begin{definition}[Accelerated inexact proximal routine]
\label{def:components-outer}
\textsc{FineGrad} is Algorithm~\ref{alg:components-outer}. Each proximal call
starts at $y_t$ for the operator centered at $x_t$ and returns only after verifying
\eqref{eq:components-proximal-certificate}. The output is the last accepted
point, without averaging. A monitored call may instead raise
\textsc{RejectGuess}, before any subsequent point test or oracle evaluation.
\end{definition}
The prescribed horizon affects the inner tolerance $\delta_T$; runs with different
horizons need not be prefixes of the same trajectory.

\begin{algorithm}[htbp]
\small
\caption{Accelerated inexact proximal iteration: \textsc{FineGrad}}
\label{alg:components-outer}
\begin{algorithmic}[1]
\Require Oracles $(A,\partial A)$; $x_0\in\mathbb R^n$; $H,D>0$;
integer $T\ge1$; $\lambda\in[1/400,1]$.
\Require $H\ge L$; optional shared record $\mathcal C$ (default $\varnothing$).
A direct run assumes $D\ge\|x_0-x^\star\|$ for some zero $x^\star$.
\Ensure $x_0$ if $A(x_0)=0$; otherwise $u_{T-1}$.
A monitored run may raise \textsc{RejectGuess}.
\If{$A(x_0)=0$}
  \State \Return $x_0$.
\EndIf
\State $\eta_0\gets\lambda/(HD^2)$; $\delta_T\gets D/T^{3/2}$.
\For{$t=0,\ldots,T-1$}
  \State $\eta_t\gets\eta_0(t+5)(t+6)(t+7)/210$; $\mu_t\gets1/\eta_t$.
  \If{$t=0$}
    \State $x_t\gets x_0$; $y_t\gets x_0$.
  \Else
    \State $\beta_t\gets4/(t+4)$.
    \State $x_t\gets(1-\beta_t)u_{t-1}+\beta_t x_0$.
    \State $y_t\gets x_t-\eta_t v_{t-1}$.
  \EndIf
  \State Define $G_t(z)=A(z)+\mu_t(z-x_t)$.
  \State Define $\partial G_t(z)=\partial A(z)+\mu_t I$.
  \State $u_t\gets\Call{AnchoredSolve}{G_t,y_t,\mu_t,H,\delta_T;\mathcal C}$.
  \If{$\mathcal C\ne\varnothing$ \textbf{and} $\|u_t-x_0\|>3D$}
    \State \textbf{raise} \textsc{RejectGuess}.
  \EndIf
  \State Evaluate and cache $v_t\gets A(u_t)$.
\EndFor
\State \Return $u_{T-1}$.
\end{algorithmic}
\end{algorithm}

\sw{ZZZZZZ edit marker}

\subsection{Anchored regularization for the proximal equations}
\label{subsec:components-anchoring}
The anchored solver computes the approximate proximal points needed by the
outer iteration. Given a globally $\mu$-strongly monotone operator $G$, a
predictor $y$, and a tolerance $\delta>0$, it seeks a point $u$ with
$\|G(u)\|\le\mu\delta$ by applying reflected steps (calls to \textsc{FDStep},
described in the next subsection) to operators of the form
\begin{equation}\label{eq:components-anchored-family}
 F_\nu(z)=G(z)+(\nu-\mu)(z-y),\qquad \nu\ge\mu.
\end{equation}
The linear term anchors $F_\nu$ at $y$ and vanishes at the final value
$\nu=\mu$. For $G=G_t$, the operator $F_\nu$ has the form
\eqref{eq:components-affine} with $b=\mu_t x_t+(\nu-\mu_t)y_t$.

Four constants govern the contraction achieved by a reflected step and the
speed at which $\nu$ is decreased:
\sw{suddenly we get a bunch of new constants with no indication what is their purpose}
\begin{equation}\label{eq:components-local-constants}
 c_\star=\frac{16}{3\sqrt{15}},\qquad
 \vartheta=2-\sqrt3,\qquad \alpha=1+\sqrt3,\qquad
 \omega=\sqrt{\vartheta/c_\star}.
\end{equation}
Here $c_\star$ is the coefficient in the cubic error bound for a reflected
step, proved in Section~\ref{subsec:local-analysis}. Because
$c_\star\omega^2=\vartheta$, this bound implies that for a $\nu$-strongly
monotone operator, a reflected step from a center within distance
$\omega\sqrt{\nu/H}$ of its zero contracts that distance by the factor
$\vartheta$, up to the accuracy floor $\xi$ defined below. The constant
$\alpha$ sets the speed at which $\nu$ is decreased, through the radii $r_k$
defined below. A larger $\vartheta$ allows a larger local radius, and hence
fewer stages, but requires a slower decrease of $\nu$, that is, a larger
$\alpha$. In Section~\ref{sec:parameters}, we choose $(\alpha,\vartheta)$
jointly to minimize the leading coefficient $\alpha/\omega$ in the number of
stages.

We then define
\begin{equation}\label{eq:components-inner-accuracy}
 \begin{aligned}
 \rho&=\omega\sqrt{\mu/H}, &\xi&=\min\{\delta,\vartheta\rho\},\\
 S&=\min\{s\in\mathbb Z_{\ge0}:\rho\vartheta^{(3^{s+1}-1)/2}\le\delta\},
 &M&=S+1.
 \end{aligned}
\end{equation}
Thus $\rho$ is the local radius for $G$ itself, that is, for $\nu=\mu$. The
floor $\xi$ allows a reflected step to return its center unchanged when the
residual there is already small; the bound $\xi\le\delta$ makes such an early
return consistent with the final tolerance, and $\xi\le\vartheta\rho$ makes it
consistent with the contraction. Finally, $M=S+1$ is the number of final
refinement steps for $G$. The cubic error bound for $G$ gives the recurrence
$a\gets\vartheta a^3/\rho^2$ for a bound $a$ on the distance to the zero, and
$M$ is the smallest positive number of steps for which this recurrence takes
$a=\rho$ to a value at most $\delta$. Algorithm~\ref{alg:components-anchor}
computes $S$ in this way.

Since the distance from $y$ to the zero $z^\star$ of $G$ is unknown, the solver
makes a sequence of trials from $y$, with radii $R_j=2^jM\rho$ that double from
one trial to the next. Trial $j$ uses the schedule
\begin{equation}\label{eq:components-anchor-schedule}
 K_j=\left\lceil\alpha\left(\frac{R_j}{\rho}-1\right)\right\rceil,
 \quad r_k=\max\left\{\rho,\frac{R_j}{1+k/\alpha}\right\},
 \quad \nu_k=\frac{Hr_k^2}{\omega^2}.
\end{equation}
Here $K_j$, the number of anchoring stages, is the smallest integer $k\ge0$
with $R_j/(1+k/\alpha)\le\rho$. At stage $k$, $r_k$ is the target bound on the
distance from the current center to the zero of $F_k=F_{\nu_k}$, and $\nu_k$ is
chosen so that
$r_k=\omega\sqrt{\nu_k/H}$ is exactly the local radius for $F_k$. We show in
Section~\ref{subsec:anchored-analysis} that when $R_j\ge\|y-z^\star\|$, the
contraction by $\vartheta$ at each stage outweighs the movement of the zero as
$\nu$ decreases, so that every center meets its target. Since $r_{K_j}=\rho$,
we have $\nu_{K_j}=\mu$, and the anchoring stages are followed by the $M$
refinement steps for $G$.

Algorithm~\ref{alg:components-anchor} gives the details. A trial is abandoned
if a new point $w$ violates $\|w-y\|\le2R_j$, before $w$ is used as a center,
or if the final point violates $\|G(w)\|\le\mu\delta$; the next trial then
starts from $y$. The first test keeps the centers of unsuccessful trials in a
bounded region. Reflected steps may evaluate the operator outside this region,
which is why our regularity assumptions are global. In distance-adaptive mode,
a radius exceeding $\max\{M\rho,24\mathcal C.D\}$ raises \textsc{RejectGuess}
instead.

\begin{algorithm}[htbp]
\small
\caption{Anchored regularization with radius trials: \textsc{AnchoredSolve}}
\label{alg:components-anchor}
\begin{algorithmic}[1]
\Require Oracles $(G,\partial G)$; $y\in\mathbb R^n$; $\mu,H,\delta>0$;
$G$ globally $\mu$-strongly monotone; $H\ge L$.
\Require Constants in \eqref{eq:components-local-constants}; optional shared record $\mathcal C$.
\Ensure A point $u$ with $\|G(u)\|\le\mu\delta$, or a \textsc{RejectGuess} signal.
\State $\rho\gets\omega\sqrt{\mu/H}$; $\xi\gets\min\{\delta,\vartheta\rho\}$.
\State $S\gets0$; $a\gets\vartheta\rho$.
\While{$a>\delta$}
  \State $a\gets\vartheta a^3/\rho^2$; $S\gets S+1$.
\EndWhile
\State $M\gets S+1$.
\For{$j=0,1,2,\ldots$}
  \State $R_j\gets2^j M\rho$.
  \If{$\mathcal C\ne\varnothing$ \textbf{and} $R_j>\max\{M\rho,24\mathcal C.D\}$}
    \State \textbf{raise} \textsc{RejectGuess}.
  \EndIf
  \State $K_j\gets\lceil\alpha(R_j/\rho-1)\rceil$; $w\gets y$.
  \For{$k=0,\ldots,K_j-1$} \Comment{Anchoring stages; empty if $K_j=0$.}
    \State $r_k\gets\max\{\rho,R_j/(1+k/\alpha)\}$; $\nu_k\gets Hr_k^2/\omega^2$.
    \State Define $F_k(z)=G(z)+(\nu_k-\mu)(z-y)$.
    \State Define $\partial F_k(z)=\partial G(z)+(\nu_k-\mu)I$.
    \State $w\gets\Call{FDStep}{F_k,w;\nu_k,H,\xi,\mathcal C}$.
    \If{$\|w-y\|>2R_j$}
      \State \textbf{go to} \textsf{NextTrial}.
    \EndIf
  \EndFor
  \For{$i=0,\ldots,S$} \Comment{Refinement.}
    \State $w\gets\Call{FDStep}{G,w;\mu,H,\xi,\mathcal C}$.
    \If{$\|w-y\|>2R_j$}
      \State \textbf{go to} \textsf{NextTrial}.
    \EndIf
  \EndFor
  \If{$\|G(w)\|\le\mu\delta$}
    \State \Return $w$.
  \EndIf
  \State \textsf{NextTrial}: discard $w$ and advance the $j$-loop; do not reset $\mathcal C.c$.
\EndFor
\end{algorithmic}
\end{algorithm}

\subsection{The accuracy-floored reflected step}
\label{subsec:components-reflection}
A reflected step is one call to \textsc{FDStep}. At a center $w$, the routine
first checks whether
\begin{equation}\label{eq:components-floor}
 \|F(w)\|\le\nu\xi.
\end{equation}
Since $F$ is $\nu$-strongly monotone, this condition implies that $w$ is
within distance $\xi$ of the zero of $F$, so no further work is needed.
Otherwise, the routine finds an approximate zero $s$ of the reflected model
\begin{equation}\label{eq:components-reflected-model}
 \mathcal F_{w,\sigma}(s)
 =\frac{F(w+s)+F(w-s)}2+\partial F(w)s+\sigma\|s\|^2s,
 \qquad\sigma\ge H,
\end{equation}
with $\sigma=H$, in the sense that
\begin{equation}\label{eq:components-model-certificate}
 \|\mathcal F_{w,H}(s)\|\le\frac H{12}\|s\|^3.
\end{equation}
The average of $F(w+s)$ and $F(w-s)$ supplies second-order Taylor information
about $F$ at $w$, using only values of $F$. We show in
Section~\ref{subsec:local-analysis} that condition
\eqref{eq:components-model-certificate} implies a cubic local error estimate.

For a globally $\nu$-strongly monotone $F$ that satisfies our regularity
assumptions, the reflected step is thus
\[
 \textsc{FDStep}(F,w;\nu,H,\xi)=
 \begin{cases}
 w,&\|F(w)\|\le\nu\xi,\\
 \textsc{Extrapolate}(F,w,H),&\|F(w)\|>\nu\xi.
 \end{cases}
\]
In the second case, the Newton continuation routine returns $w+s$, where
$s\ne0$ satisfies \eqref{eq:components-model-certificate}. In
distance-adaptive mode, Algorithm~\ref{alg:components-fd} also counts every
call, including early returns, and raises \textsc{RejectGuess} rather than
exceed $4000\mathcal C.T$ calls. The early return saves work, and it ensures
that the model equation is solved only when $\|F(w)\|>\nu\xi$;
Section~\ref{subsec:total-analysis} uses this lower bound to control the cost
of Newton continuation.

\begin{algorithm}[htbp]
\small
\caption{Accuracy-floored reflected step: \textsc{FDStep}}
\label{alg:components-fd}
\begin{algorithmic}[1]
\Require Oracles $(F,\partial F)$; $w\in\mathbb R^n$; $\nu,H,\xi>0$;
$F$ globally $\nu$-strongly monotone; $H\ge L$.
\Require Optional shared record $\mathcal C$ (default $\varnothing$).
\Ensure $w$ if $\|F(w)\|\le\nu\xi$; otherwise the point
$w+s$ with \eqref{eq:components-model-certificate}; possibly \textsc{RejectGuess}.
\If{$\mathcal C\ne\varnothing$}
  \If{$\mathcal C.c=4000\mathcal C.T$}
    \State \textbf{raise} \textsc{RejectGuess}.
  \EndIf
  \State $\mathcal C.c\gets\mathcal C.c+1$.
\EndIf
\State Evaluate $f\gets F(w)$.
\If{$\|f\|\le\nu\xi$}
  \State \Return $w$.
\EndIf
\State \Return $\Call{Extrapolate}{F,w,H}$.
\end{algorithmic}
\end{algorithm}

\subsection{Full-Jacobian Newton continuation}
\label{subsec:components-newton}
The Newton continuation routine \textsc{Extrapolate} computes the step in the
second case of \textsc{FDStep}. Throughout a call, $F$ and $w$ are fixed, and
the model Jacobian is
\begin{equation}\label{eq:components-model-jacobian}
 \begin{aligned}
 \mathrm D\mathcal F_{w,\sigma}(s)
 ={}&\partial F(w)+\frac{\partial F(w+s)-\partial F(w-s)}2\\
 &+\sigma\bigl(\|s\|^2I+2ss^\top\bigr).
 \end{aligned}
\end{equation}
Since $\partial F(w)$ is cached, each subsequent model value requires two
operator evaluations, and each model Jacobian two Jacobian evaluations, at
$w\pm s$. Every Newton correction solves a linear system with the full matrix
\eqref{eq:components-model-jacobian}.

Initialization doubles $\sigma$, starting from $H$, until the step $s$ that
solves $F(w)+\sigma\|s\|^2s=0$ satisfies
$\|\mathcal F_{w,\sigma}(s)\|\le\|F(w)\|/107$. Continuation then reduces
$\sigma$ to $H$ by factors $1-\varepsilon_c$, with one full Newton correction
per reduction, and final refinement takes Newton steps at $\sigma=H$ until
\eqref{eq:components-model-certificate} holds. The decrement is defined by
\begin{equation}\label{eq:components-continuation-constant}
 \frac{1/75+\sqrt{2/5}\,\varepsilon_c}
 {\sqrt{(1-2\varepsilon_c)(1-\varepsilon_c)}}=\frac1{33},
 \qquad 0<\varepsilon_c<\frac12.
\end{equation}
Here $1/75$ and $1/33$ are thresholds for a normalized model residual that is
used only in the analysis (Section~\ref{subsec:newton-analysis}). Newton's
method converges quadratically while this residual is at most $1/33$, and
$\varepsilon_c$ is the largest decrement for which our estimates ensure that a
reduction of $\sigma$ takes a residual of at most $1/75$ to one of at most
$1/33$; one Newton step then restores the bound $1/75$.
Squaring both sides of the equation gives a quadratic equation for
$\varepsilon_c$. To write its positive root explicitly, we define
\[
 \bar q=1/75,\quad q_{\max}=1/33,\quad a_c=\sqrt{2/5},\quad
 A_c=a_c^2-2q_{\max}^2,\quad
 B_c=2\bar q a_c+3q_{\max}^2,\quad C_c=\bar q^2-q_{\max}^2.
\]
Then
\begin{equation}\label{eq:components-epsilon-explicit}
 \varepsilon_c=\frac{\sqrt{B_c^2-4A_cC_c}-B_c}{2A_c}
 \simeq0.0250287346.
\end{equation}

Algorithm~\ref{alg:components-newton} gives the details. It applies to any
globally monotone $C^2$ operator $F$ with $L$-Lipschitz second derivative,
which need not have a zero. Note that $\nu$ changes the \emph{linear}
anchoring term of $F_\nu$, whereas $\sigma$ changes the \emph{cubic}
regularization of a fixed local model.

\begin{algorithm}[htbp]
\small
\caption{Full-Jacobian Newton continuation: \textsc{Extrapolate}}
\label{alg:components-newton}
\begin{algorithmic}[1]
\Require Oracles $(F,\partial F)$ for a globally monotone $C^2$ operator with
$L$-Lipschitz second derivative; center $w$; $H>0$, $H\ge L$.
\Ensure $w$ if $F(w)=0$; otherwise $w+s$ with $s\ne0$ and
$\|\mathcal F_{w,H}(s)\|\le(H/12)\|s\|^3$.
\State Evaluate $f_0\gets F(w)$.
\If{$f_0=0$}
  \State \Return $w$.
\EndIf
\State $a\gets\|f_0\|$; evaluate and cache $J\gets\partial F(w)$.
\State Use \eqref{eq:components-reflected-model} and
\eqref{eq:components-model-jacobian}, with cached $J$.
\State Compute $\varepsilon_c$ by \eqref{eq:components-epsilon-explicit}; $\sigma\gets H$.
\Loop \Comment{Initialization.}
  \State $\psi\gets(a/\sigma)^{1/3}$; $s\gets-\psi f_0/a$.
  \If{$\|\mathcal F_{w,\sigma}(s)\|\le a/107$}
    \State \textbf{break}.
  \EndIf
  \State $\sigma\gets2\sigma$.
\EndLoop
\While{$\sigma>H$} \Comment{Continuation.}
  \State $\sigma'\gets\max\{H,(1-\varepsilon_c)\sigma\}$.
  \State Solve $\mathrm D\mathcal F_{w,\sigma'}(s)v=-\mathcal F_{w,\sigma'}(s)$ for $v$.
  \State $s\gets s+v$; $\sigma\gets\sigma'$.
\EndWhile
\While{$\|\mathcal F_{w,H}(s)\|>(H/12)\|s\|^3$} \Comment{Final refinement.}
  \State Solve $\mathrm D\mathcal F_{w,H}(s)v=-\mathcal F_{w,H}(s)$ for $v$.
  \State $s\gets s+v$.
\EndWhile
\State \Return $w+s$.
\end{algorithmic}
\end{algorithm}

\subsection{Acceptance conditions and work accounting}
\label{subsec:components-accounting}
The algorithms use three computable tests:
\begin{align*}
 \mathrm{FloorOK}(F,w;\nu,\xi)&\ \Longleftrightarrow\ \|F(w)\|\le\nu\xi,\\
 \mathrm{ModelOK}(F,w,s;H)&\ \Longleftrightarrow\
        \|\mathcal F_{w,H}(s)\|\le(H/12)\|s\|^3,\\
 \mathrm{ProxOK}(G,u;\mu,\delta)&\ \Longleftrightarrow\ \|G(u)\|\le\mu\delta.
\end{align*}
The floor test decides whether a reflected step returns early, the model test
terminates the Newton continuation routine, and the proximal test terminates
the anchored solver. Only the proximal test, which involves the true operator
$G$, is used to accept an approximate proximal point. All three tests involve
only quantities that the algorithms compute.

In a finite execution, $N_A$, $N_{\partial A}$, and $N_{\mathrm{lin}}$ denote
the numbers of evaluations of the original operator, evaluations of its full
Jacobian, and Newton linear solves. We count reflected steps separately:
$N_{\mathrm{FD}}$ is the number of calls to \textsc{FDStep} that are carried
out, including early returns and calls in abandoned trials; in
distance-adaptive mode, $\mathcal C.c=N_{\mathrm{FD}}$ for the current distance
guess. Since a
reflected step may require many evaluations and solves, its cost is bounded
separately. Section~\ref{sec:analysis} derives the implications of each test
and accounts for every nested evaluation.

\subsection{Restarts when the solution distance is unknown}
\label{subsec:components-distance}
Algorithm~\ref{alg:components-outer} requires a bound $D\ge\|x_0-x^\star\|$.
When none is known, an optional wrapper restarts the method with increasing
distance guesses. For a target residual $\epsilon>0$ and an arbitrary
$D_0>0$, it uses
\begin{equation}\label{eq:components-distance-schedule}
 D_\ell=2^\ell D_0,\qquad
 T_\ell=\max\left\{1,\left\lceil
 \left(\frac{1728HD_\ell^3}{\lambda\epsilon}\right)^{1/4}
 \right\rceil\right\},\qquad \ell=0,1,\ldots.
\end{equation}
Thus $T_\ell$ is the smallest horizon for which the residual bound of
Theorem~\ref{thm:main}, with $D=D_\ell$, is at most $\epsilon$.

The wrapper, \textsc{AdaptiveFineGrad}, is
Algorithm~\ref{alg:components-adaptive}. Each guess starts a fresh run of
Algorithm~\ref{alg:components-outer} in distance-adaptive mode, with shared
record $(D_\ell,T_\ell,0)$. The guess is rejected before the run exceeds
$4000T_\ell$ calls to \textsc{FDStep}, after an outer iterate leaves
$B(x_0,3D_\ell)$, or before a trial radius exceeds
$\max\{M_t\rho_t,24D_\ell\}$, where $M_t$ and $\rho_t$ are the values of $M$
and $\rho$ at outer iteration $t$. Rejection raises \textsc{RejectGuess}, which
skips the rest of the run, including the final residual test, and transfers
control to \textsf{NextGuess}. A completed run is accepted only if its output
satisfies $\|A(u)\|\le\epsilon$. The counter $\mathcal C.c$ is reset for each
new guess, but not for a new radius trial. These rules limit the cost of
invalid guesses, and we show in Section~\ref{subsec:distance-analysis} that
they never reject a guess with $D_\ell\ge\|x_0-x^\star\|$. The wrapper still
needs the smoothness bound $H$, and its guarantee concerns the residual
$\|A(u)\|$.

\begin{algorithm}[htbp]
\small
\caption{Distance-doubling wrapper: \textsc{AdaptiveFineGrad}}
\label{alg:components-adaptive}
\begin{algorithmic}[1]
\Require Oracles $(A,\partial A)$; $x_0\in\mathbb R^n$;
$H,\epsilon,D_0>0$; $H\ge L$; fixed $\lambda\in[1/400,1]$.
\Require $A$ satisfies the problem assumptions and has a zero;
$D_0$ need not bound its distance.
\Ensure A point $u$ with $\|A(u)\|\le\epsilon$.
\If{$\|A(x_0)\|\le\epsilon$}
  \State \Return $x_0$.
\EndIf
\For{$\ell=0,1,2,\ldots$}
  \State $D_\ell\gets2^\ell D_0$.
  \State $T_\ell\gets\max\{1,\lceil(1728HD_\ell^3/(\lambda\epsilon))^{1/4}\rceil\}$.
  \State Create fresh shared record $\mathcal C$ with
  $\mathcal C.D=D_\ell$, $\mathcal C.T=T_\ell$, $\mathcal C.c=0$.
  \State Install the handler: any nested \textsc{RejectGuess}
  transfers to \textsf{NextGuess}.
  \State $u\gets\Call{FineGrad}{A,x_0,H,D_\ell,T_\ell;\lambda,\mathcal C}$.
  \If{$\|A(u)\|\le\epsilon$}
    \State \Return $u$.
  \EndIf
  \State \textsf{NextGuess}: discard all run-local state and advance the $\ell$-loop.
\EndFor
\end{algorithmic}
\end{algorithm}

\FloatBarrier

% END sections/03_framework.tex

\FloatBarrier

% BEGIN sections/04_main_theorem.tex
\section{Convergence and oracle complexity}\label{sec:analysis}
In this section, we state our main result and then prove it. We first analyze
the outer iteration, assuming only that each proximal subproblem is solved to
the required accuracy, and then show how the reflected step, Newton
continuation, and the anchored solver achieve this accuracy and at what cost,
counting all unsuccessful inner trials.

To state the result, we use the constants in
\eqref{eq:components-local-constants}, let $\Theta=\log(1/\vartheta)$, and define
\begin{equation}\label{eq:work-function}
 \mathcal B(\lambda)=(2\alpha+1)\left[
 \frac53+\frac{\log(\omega\sqrt{210}/\sqrt\lambda)+3/2}{3\Theta}
       +\frac{32\sqrt\lambda}{\omega}\right].
\end{equation}
The function $\mathcal B$ gives the coefficient of $T$ in our bound on the total
number of reflected steps. All logarithms are natural unless a base is
indicated.
\begin{theorem}[Accelerated second-order oracle complexity]\label{thm:main}
Suppose that Assumption~\ref{ass:problem} holds and that the inputs of
Algorithm~\ref{alg:components-outer} satisfy $H>0$, $H\ge L$, $D>0$, and
$D\ge\|x_0-x^\star\|$ for some zero $x^\star$. Then for every integer $T\ge1$
and every $\lambda\in[1/400,1]$, the routines of
Section~\ref{sec:components-overview}, run with a supplied distance bound
($\mathcal C=\varnothing$), terminate and return $u_{T-1}$ satisfying
\begin{equation}\label{eq:main-rate}
 \norm{A(u_{T-1})}\le\frac{1728HD^3}{\lambda T^4}.
\end{equation}
Each outer iterate $u_t$ satisfies the analogous bound with $T^4$ replaced by
$(t+1)^4$. The total number $N_{\rm FD}$ of reflected steps, including early
returns and the steps taken in unsuccessful inner trials, satisfies
\begin{equation}\label{eq:main-fd}
 N_{\rm FD}<\mathcal B(\lambda)T<500T.
\end{equation}
In particular, $\mathcal B(1/400)<45$. The total numbers of operator
evaluations, full-Jacobian evaluations, and nonsymmetric linear-system solves
are each
\begin{equation}\label{eq:main-count}
 O\bigl(\mathcal B(\lambda)T\log(2+\kappa T)\bigr),
 \qquad \kappa=1+\frac{\norm{\partial A(x_0)}}{HD^2}.
\end{equation}
The hidden constants are numerical and independent of $n$, $T$, and
$\lambda\in[1/400,1]$. If $A(x_0)=0$, the algorithm instead returns $x_0$
immediately.

For a compact set $\mathcal X$ containing $x^\star$, let
$R_{\mathcal X}=\sup_{z\in\mathcal X}\norm{z-x_0}$ and
$\Gap_{\mathcal X}(u)=\sup_{z\in\mathcal X}\ip{A(z)}{u-z}$.
Then
\begin{equation}\label{eq:main-gap}
 \Gap_{\mathcal X}(u_{T-1})
 \le\frac{1728HD^3(R_{\mathcal X}+3D)}{\lambda T^4}.
\end{equation}
For every fixed $\lambda\in[1/400,1]$, the rate in terms of the total
second-order oracle budget $N$ is $\widetilde O(N^{-4})$.
\end{theorem}

The choice $\lambda=1$ gives the smaller residual bound per outer iteration,
$1728HD^3/T^4$. The choice $\lambda=1/400$ gives the explicit pair
$\|A(u_{T-1})\|\le691200HD^3/T^4$ and $N_{\rm FD}<45T$, in which the larger
residual constant is offset by a smaller coefficient in the bound on inner
work. In Section~\ref{sec:parameters}, we choose $\lambda$ to minimize the
leading factor in the residual bound for a fixed budget of reflected steps,
rather than a fixed number of outer iterations.

\paragraph{Outline of the proof.}
We prove the convergence rate of the outer iteration in
Section~\ref{subsec:outer-analysis} using only the acceptance condition that
the algorithm checks for each proximal subproblem, with no assumption on the
cost of satisfying it. Sections~\ref{subsec:local-analysis}
and~\ref{subsec:newton-analysis} establish the local error bound for a
reflected step, show that each reflected step terminates, and bound its cost.
Section~\ref{subsec:anchored-analysis} shows that the anchored solver returns a
point satisfying the acceptance condition, and the weighted predictor estimate
then bounds the total inner work, which completes the proof of
Theorem~\ref{thm:main} in Section~\ref{subsec:total-analysis}.
Table~\ref{tab:component-guarantees} summarizes these results.
\begin{table}[H]
\centering\small
\caption{Guarantees for the components of the method. The local operator $F$,
the center $w$, and the distance $r=\|y-z^\star\|$ refer to a single inner call.}
\label{tab:component-guarantees}
\begin{tabular}{@{}p{.22\linewidth}p{.51\linewidth}p{.19\linewidth}@{}}
\toprule
Component & Guarantee & Analysis\\\midrule
Outer iteration & $\|A(u_t)\|\le1728D/[\eta_0(t+1)^4]$;
weighted predictor energy below $400D^2$ & Section~\ref{subsec:outer-analysis}\\[3pt]
Reflected step & Cubic local error bound, up to the accuracy floor $\xi$ &
Section~\ref{subsec:local-analysis}\\[3pt]
Newton continuation & $O(\log(2+\|\partial F(w)\|^3/[H\|F(w)\|^2]))$ evaluations and linear solves &
Section~\ref{subsec:newton-analysis}\\[3pt]
Anchored solver & Residual $\|G(u)\|\le\mu\delta$;
fewer than $(2\alpha+1)(M+2r/\rho)$ reflected steps &
Section~\ref{subsec:anchored-analysis}\\[3pt]
Composition & Fewer than $\mathcal B(\lambda)T$ reflected steps;
$O(\mathcal B(\lambda)T\log(2+\kappa T))$ evaluations and linear solves in total &
Section~\ref{subsec:total-analysis}\\[3pt]
Distance adaptation & Guaranteed residual accuracy without a valid initial distance bound &
Section~\ref{subsec:distance-analysis}\\\bottomrule
\end{tabular}
\end{table}

% END sections/04_main_theorem.tex

% BEGIN sections/04a_resolvents.tex
\subsection{Solvability and resolvent identities}\label{subsec:resolvent-facts}
We use the following standard facts about strongly monotone equations and resolvents \citep{ryuboyd2016,bauschkecombettes2017}, and include their elementary proofs to keep the subsequent error estimates self-contained.
\begin{lemma}[Strongly monotone equations and resolvents]\label{lem:resolvent-facts}
If $F:\R^n\to\R^n$ is continuous and $\nu$-strongly monotone, with $\nu>0$, then $F$ has a unique zero $z_\nu$, and for all $w$,
\begin{equation}\label{eq:strong-error-bound}
 \norm{w-z_\nu}\le \nu^{-1}\norm{F(w)}.
\end{equation}
If $A$ is continuous and monotone, then for $\eta>0$, the resolvent $P_\eta=(I+\eta A)^{-1}$ is defined everywhere and satisfies
\begin{equation}\label{eq:firm-resolvent}
 \norm{P_\eta(a)-P_\eta(b)}^2
 \le\ip{P_\eta(a)-P_\eta(b)}{a-b}.
\end{equation}
Both $P_\eta$ and $I-P_\eta$ are nonexpansive; in particular,
\begin{equation}\label{eq:complement-resolvent}
 \|(a-P_\eta(a))-(b-P_\eta(b))\|\le\|a-b\|.
\end{equation}
If $A(x^\star)=0$, then
\begin{equation}\label{eq:resolvent-displacement}
 \norm{P_\eta(a)-x^\star}^2+\norm{a-P_\eta(a)}^2
 \le\norm{a-x^\star}^2.
\end{equation}
\end{lemma}
\begin{proof}
Strong monotonicity gives
$\ip{F(w)}w\ge\nu\norm w^2-\norm{F(0)}\norm w$, so $F$ points strictly outward on every sufficiently large sphere about the origin, say of radius $R$. If $F$ had no zero in the enclosed ball, the continuous map $w\mapsto-RF(w)/\norm{F(w)}$ would map this ball into itself, and a Brouwer fixed point would lie on the boundary and satisfy $\ip{F(w)}w=-R\norm{F(w)}<0$, a contradiction. Uniqueness and \eqref{eq:strong-error-bound} follow from
\[
 \nu\norm{w-z_\nu}^2\le\ip{F(w)-F(z_\nu)}{w-z_\nu}
 \le\norm{F(w)}\norm{w-z_\nu}.
\]
Applying this result to the $1$-strongly monotone operator $w\mapsto w+\eta A(w)-a$ shows that $P_\eta(a)$ is defined. If $u=P_\eta(a)$ and $v=P_\eta(b)$, then monotonicity of $A$ gives
\[
 \ip{u-v}{a-b}=\norm{u-v}^2+\eta\ip{u-v}{A(u)-A(v)}\ge\norm{u-v}^2.
\]
This proves \eqref{eq:firm-resolvent}, and the Cauchy--Schwarz inequality then gives nonexpansiveness of $P_\eta$. Moreover, \eqref{eq:firm-resolvent} implies
\[
 \|(a-u)-(b-v)\|^2
 =\|a-b\|^2+\|u-v\|^2-2\langle a-b,u-v\rangle
 \le\|a-b\|^2-\|u-v\|^2\le\|a-b\|^2,
\]
which proves \eqref{eq:complement-resolvent}. Finally, since $a-u=\eta A(u)$ and $A(x^\star)=0$, monotonicity gives $\ip{u-x^\star}{a-u}\ge0$, and expanding $\norm{a-x^\star}^2$ proves \eqref{eq:resolvent-displacement}.
\end{proof}

% END sections/04a_resolvents.tex

% BEGIN sections/04b_outer.tex
\subsection{The accelerated iteration: residual and predictor bounds}\label{subsec:outer-analysis}
In this subsection, we analyze the outer iteration assuming only that each accepted point satisfies \eqref{eq:components-proximal-certificate}; the termination and cost of the inner solver play no role. The schedule and potential specialize the accelerated Halpern framework of
\citet[Algorithm~1 and Condition~4.1]{zhang2026} to order three. We prove a residual bound with an explicit constant and a bound on the predictor distances, which is used later to bound the total inner work.

For $t\ge1$, the schedule \eqref{eq:components-schedule} satisfies
\begin{equation}\label{eq:eta-bounds}
 \frac{(t+1)^3}{210}\le\frac{\eta_t}{\eta_0}\le(t+1)^3,
 \qquad \eta_t\ge\eta_0,
 \qquad \frac{\eta_t}{\eta_{t-1}}=\frac{t+7}{t+4}\le\frac85.
\end{equation}
The lower bound on $\eta_t/\eta_0$ follows from $t+i\ge t+1$ for $i=5,6,7$, and the upper bound follows from $(t+i)/i\le t+1$ for the same indices.

\subsubsection{Inexact resolvents and bounded outer iterates}
We define
\begin{equation}\label{eq:error-def}
 v_t=A(u_t),\qquad e_t=u_t-x_t+\eta_tv_t.
\end{equation}
The acceptance condition \eqref{eq:components-proximal-certificate} is then exactly $\norm{e_t}\le\delta_T$, and
\begin{equation}\label{eq:exact-error-resolvent}
 u_t=P_{\eta_t}(x_t+e_t),\qquad
 \norm{u_t-P_{\eta_t}(x_t)}\le\norm{e_t}.
\end{equation}
The second claim follows from nonexpansiveness of $P_{\eta_t}$ (Lemma~\ref{lem:resolvent-facts}). Because $\delta_T=D/T^{3/2}$, we also have
\begin{equation}\label{eq:basic-error-sums}
 \sum_{t=0}^{T-1}\norm{e_t}\le T\delta_T\le D,
 \qquad
 \sum_{t=1}^{T-1}(t+1)^2\norm{e_t}^2\le D^2/2,
\end{equation}
where the second sum is empty for $T=1$. For $T\ge2$, the second bound uses $\sum_{k=2}^T k^2\le T^3/2$; by the formula for a sum of squares, six times the difference between the two sides is
$(T-2)(T^2-T-3)\ge0$, which is zero at $T=2$ and positive for $T\ge3$.

Since $P_{\eta_0}(x^\star)=x^\star$, nonexpansiveness gives $\norm{u_0-x^\star}\le D+\norm{e_0}$. If
$\norm{u_{t-1}-x^\star}\le D+\sum_{s<t}\norm{e_s}$, then, because $x_t$ is a convex combination of $u_{t-1}$ and $x_0$, we have
\[
 \norm{x_t-x^\star}\le D+\sum_{s<t}\norm{e_s},\qquad
 \norm{u_t-x^\star}\le D+\sum_{s\le t}\norm{e_s}.
\]
By induction and \eqref{eq:basic-error-sums}, every outer iterate therefore satisfies
\begin{equation}\label{eq:outer-radius}
 \norm{u_t-x^\star}\le2D,\qquad
 \norm{x_t-x^\star}\le2D,\qquad
 \norm{u_t-x_0}\le3D.
\end{equation}
These bounds require neither a bounded feasible set nor a uniform bound on $A$.

The complementary resolvent gives a sharper bound on $\eta_t\|v_t\|$ than the triangle inequality applied through $u_t$. Since $x_t+e_t-u_t=\eta_tv_t$ and $(I-P_{\eta_t})(x^\star)=0$, we have from \eqref{eq:complement-resolvent} and the induction above that
\begin{equation}\label{eq:scaled-residual}
 \eta_t\|v_t\|=\|(I-P_{\eta_t})(x_t+e_t)\|
 \le\|x_t+e_t-x^\star\|
 \le D+\sum_{s=0}^t\|e_s\|\le2D.
\end{equation}
In particular,
\begin{equation}\label{eq:initial-residual}
 \eta_0\|v_0\|\le D+\delta_T.
\end{equation}

\subsubsection{The coefficients and the potential identity}
We define the coefficients
\begin{equation}\label{eq:potential-coefficients}
 B_t=\frac{(t+1)(t+2)(t+3)(t+4)}{24},\qquad
 C_t=\frac{\eta_0}{20160}\prod_{i=0}^{7}(t+i),
\end{equation}
and the potential
\begin{equation}\label{eq:potential}
 \mathcal P_t=2B_t\ip{v_t}{u_t-x_0}+C_{t+1}\norm{v_t}^2.
\end{equation}
Note that $C_0=0$, $B_0=1$, and $C_1=2\eta_0$. For $t\ge1$, the coefficients satisfy
\begin{equation}\label{eq:weight-identities}
 B_{t-1}=B_t(1-\beta_t),\qquad
 C_t=B_{t-1}\eta_t/\beta_t,\qquad
 C_{t+1}-C_t=2B_t\eta_t.
\end{equation}
For the last identity, we factor $\prod_{i=1}^7(t+i)$ out of $C_{t+1}-C_t$; the remaining difference is $(t+8)-t=8$.

We also need the bounds
\begin{align}
 \frac{B_t^2}{C_{t+1}}&\le\frac{35}{\eta_0},\label{eq:Q-bound}\\
 \frac{25(t+1)^2}{128\eta_0}
 \le\frac{C_t}{\eta_t^2}&\le\frac{35(t+1)^2}{16\eta_0}
 \quad(t\ge1),\label{eq:coefficient-bounds}\\
 C_{t+1}&\ge\frac{\eta_0(t+1)^8}{20160}.\label{eq:C-lower}
\end{align}
For the first, we have
\[
 \frac{B_t^2}{C_{t+1}}
 =\frac{35}{\eta_0}\prod_{i=1}^4\frac{t+i}{t+4+i}
 \le\frac{35}{\eta_0},
\]
and for the second,
\[
 \frac{C_t}{\eta_t^2}
 =\frac{35(t+1)^2}{16\eta_0}
 \frac{t}{t+1}\frac{t+2}{t+5}\frac{t+3}{t+6}\frac{t+4}{t+7}.
\]
Each of the four final factors is less than one and increasing in $t$, so their product lies between one and its value at $t=1$, which is
$\tfrac12\cdot\tfrac36\cdot\tfrac47\cdot\tfrac58=5/56$. Multiplying by $35(t+1)^2/(16\eta_0)$ proves both sides of \eqref{eq:coefficient-bounds}. Finally, \eqref{eq:C-lower} holds because every factor of $C_{t+1}$ is at least $t+1$.

For $t\ge1$, we define $w_t=v_t-v_{t-1}$ and $d_t=u_t-u_{t-1}$, so that
\begin{equation}\label{eq:outer-difference}
 d_t=-\beta_t(u_{t-1}-x_0)-\eta_tv_t+e_t.
\end{equation}
To expose the cancellation, we substitute
$u_t-x_0=(1-\beta_t)(u_{t-1}-x_0)-\eta_tv_t+e_t$
into \eqref{eq:potential}, apply \eqref{eq:weight-identities}, and then use the formula for $d_t$, to obtain
\begin{align*}
 \mathcal P_t-\mathcal P_{t-1}
 &=2B_{t-1}\ip{w_t}{u_{t-1}-x_0}
   +C_t(\norm{v_t}^2-\norm{v_{t-1}}^2)
   +2B_t\ip{v_t}{e_t}\\
 &=-\frac{2B_{t-1}}{\beta_t}\ip{w_t}{d_t}
   -2C_t\ip{w_t}{v_t}+\frac{2C_t}{\eta_t}\ip{w_t}{e_t}
   +C_t(\norm{v_t}^2-\norm{v_{t-1}}^2)
   +2B_t\ip{v_t}{e_t}.
\end{align*}
Since $2\ip{w_t}{v_t}=\norm{v_t}^2-\norm{v_{t-1}}^2+\norm{w_t}^2$, we arrive at the identity
\begin{equation}\label{eq:potential-identity}
 \mathcal P_t-\mathcal P_{t-1}
 =-C_t\norm{w_t}^2-\frac{2B_{t-1}}{\beta_t}\ip{w_t}{d_t}
   +\frac{2C_t}{\eta_t}\ip{w_t}{e_t}+2B_t\ip{v_t}{e_t}.
\end{equation}
Because $\ip{w_t}{d_t}\ge0$ by monotonicity, completing the square gives the key descent estimate
\begin{equation}\label{eq:potential-recursion}
 \boxed{\begin{aligned}
 \mathcal P_t-\mathcal P_{t-1}
 \le{}&-\frac{C_t}{\eta_t^2}\|\eta_tw_t-e_t\|^2
       +\frac{C_t}{\eta_t^2}\|e_t\|^2
       +2B_t\|v_t\|\|e_t\|.
 \end{aligned}}
\end{equation}
The retained square measures the distance from the predictor to the accepted point, since
\begin{equation}\label{eq:predictor-step-identity}
 \eta_tw_t-e_t=y_t-u_t.
\end{equation}
Keeping this square, rather than bounding the cross term by Young's inequality, is what later allows us to control the predictor distances.

At $t=0$, we have $u_0-x_0=-\eta_0v_0+e_0$ and $C_1=2\eta_0$, so that, with \eqref{eq:initial-residual},
\begin{equation}\label{eq:initial-potential}
 \mathcal P_0=2\langle v_0,e_0\rangle,\qquad
 \frac{\eta_0\mathcal P_0}{D^2}
 \le\frac2{T^{3/2}}+\frac2{T^3}.
\end{equation}
This upper bound is less than one for every $T\ge2$.

\subsubsection{A monotonicity-based lower bound}
The potential need not be nonnegative, but monotonicity gives a lower bound in terms of the solution distance $D$, rather than the radius $3D$ of the ball $B(x_0,3D)$ that contains the iterates:
\begin{equation}\label{eq:monotone-lower}
 \langle v_t,u_t-x_0\rangle
 =\langle A(u_t)-A(x^\star),u_t-x^\star\rangle
 -\langle v_t,x_0-x^\star\rangle
 \ge-D\|v_t\|.
\end{equation}
Minimizing over $\|v_t\|$ and using the bound on $B_t^2/C_{t+1}$, we obtain from \eqref{eq:potential} that
\begin{equation}\label{eq:potential-lower-square}
 \mathcal P_t\ge C_{t+1}\|v_t\|^2-2B_tD\|v_t\|
 \ge-\frac{B_t^2D^2}{C_{t+1}}\ge-\frac{35D^2}{\eta_0}.
\end{equation}
This bound requires only monotonicity of $A$, and it is the source of the improved residual constant.

\subsubsection{An explicit residual bound}
\begin{theorem}[Residual bound with an explicit constant]\label{thm:residual}
Let $T\ge1$ be an integer, and suppose that Algorithm~\ref{alg:components-outer} is run with any inner solver whose outputs satisfy \eqref{eq:components-proximal-certificate}. Then for $0\le t<T$, we have
\[
 \norm{A(u_t)}\le\frac{1728D}{\eta_0(t+1)^4}
 =\frac{1728HD^3}{\lambda(t+1)^4}.
\]
\end{theorem}
\begin{proof}
Let
\[
 R=\max_{0\le s<T}\frac{\eta_0(s+1)^4\norm{v_s}}D
\]
and let $t$ be an index at which the maximum is attained. If $t=0$, then $R\le2$ by \eqref{eq:initial-residual}.
Otherwise, let $m=t+1\ge2$; since $T\ge m$, \eqref{eq:initial-potential} gives
\begin{equation}\label{eq:p0}
 \frac{\eta_0\mathcal P_0}{D^2}\le\frac2{m^{3/2}}+\frac2{m^3}.
\end{equation}
We define $g_k=(1+1/k)(1+2/k)(1+3/k)/24$, so that
$B_s/(s+1)^4=g_{s+1}$.
By telescoping \eqref{eq:potential-recursion}, dropping the negative square, and using the coefficient bounds and $\delta_T\le D/m^{3/2}$, we obtain
\begin{equation}\label{eq:upper}
 \frac{\eta_0\mathcal P_t}{D^2}\le
 \frac2{m^{3/2}}+\frac2{m^3}
 +\frac{35}{16m^3}\sum_{k=2}^m k^2
 +\frac{2R}{m^{3/2}}\sum_{k=2}^m g_k.
\end{equation}
On the other hand, \eqref{eq:monotone-lower} and the maximality of $t$ give
\begin{equation}\label{eq:lower}
 \frac{\eta_0\mathcal P_t}{D^2}\ge a_mR^2-b_mR,
 \quad a_m=\frac1{20160}\prod_{j=0}^7(1+j/m),\quad
 b_m=\frac1{12}\prod_{j=1}^3(1+j/m).
\end{equation}
We now show that, for every integer $m\ge2$, the lower bound in \eqref{eq:lower} at $R=1728$ strictly exceeds the upper bound in \eqref{eq:upper} at the same value.
For $m=2,3,4$, the lower values are $208872$, $40320$, and $116505/8$, while the upper values are below $400$; Appendix~\ref{app:scalar} records the exact comparisons.

For $m\ge5$, we keep only the constant and linear terms of the positive product defining $a_m$, to obtain
\begin{align}\label{eq:polynomial-lower}
 a_m1728^2-b_m1728
 &\ge\frac{144}{35}+\frac{16416}{5m}-\frac{1584}{m^2}-\frac{864}{m^3}\\
 &\ge\frac{144}{35}+\frac{73296}{25m}.\notag
\end{align}
The second inequality uses $m^{-2}\le(5m)^{-1}$ and $m^{-3}\le(25m)^{-1}$.
By Lemma~\ref{lem:scalar-sums}, we have
\[
 \sum_{k=2}^m g_k\le\frac m{24}+\frac{\sqrt m}{3},\qquad
 \frac2{m^{3/2}}+\frac2{m^3}
 +\frac{35}{16m^3}\sum_{k=2}^m k^2<\frac{57}{50}.
\]
Hence, at $R=1728$, the right-hand side of \eqref{eq:upper} is at most
\begin{equation}\label{eq:polynomial-upper}
 \frac{57}{50}+\frac{144}{\sqrt m}+\frac{1152}{m}.
\end{equation}
Subtracting this bound from \eqref{eq:polynomial-lower} and completing the square in $m^{-1/2}$ gives a margin that is positive uniformly in $m\ge5$:
\begin{align*}
 \frac{144}{35}-\frac{57}{50}+\frac{44496}{25m}-\frac{144}{\sqrt m}
 &\ge\frac{144}{35}-\frac{57}{50}
       -\frac{144^2}{4(44496/25)}\\
 &=\frac{2223}{36050}>0.
\end{align*}
Finally, \eqref{eq:upper} and \eqref{eq:lower} together give a quadratic inequality in $R$ with positive leading coefficient and negative constant term. The unique nonnegative root of this quadratic bounds $R$, and it lies strictly below $1728$ because the quadratic is positive there. Therefore $R<1728$.
\end{proof}

\subsubsection{The residual--error coupling and the completed-square energy}
We now use Theorem~\ref{thm:residual} to bound the residual--error terms in \eqref{eq:potential-recursion}.
\begin{lemma}[The residual--error coupling]\label{lem:coupling}
For every horizon $T\ge1$, we have
\begin{equation}\label{eq:coupling-bound}
 2\delta_T\sum_{t=1}^{T-1}B_t\|v_t\|<\frac{34D^2}{\eta_0}.
\end{equation}
\end{lemma}
\begin{proof}
We treat the indices $t\le10$ and $t\ge11$ separately. For $t\le10$, we use the bound $\eta_t\|v_t\|\le2D$ from \eqref{eq:scaled-residual}, together with the exact value
\[
 2\sum_{t=1}^{10}\frac{B_t}{\eta_t/\eta_0}
 =\frac{9575955}{19448}<493.
\]
For $t\ge11$, we have from Theorem~\ref{thm:residual}, and the fact that $g_{t+1}$ decreases with $t$, that
\[
 B_t\|v_t\|\le\frac{1728g_{12}D}{\eta_0}
 =\frac{455D}{4\eta_0}.
\]
Consequently, for $T\ge11$, the left-hand side of \eqref{eq:coupling-bound}, multiplied by $\eta_0/D^2$, is bounded by
\[
 \frac2{T^{3/2}}\left(493+\frac{455}4(T-11)\right)
 =\frac{2(\hat cT-\hat a)}{T^{3/2}},
 \quad \hat c=\frac{455}4,\quad \hat a=\frac{3033}4.
\]
As a function of $T\ge11$, this expression is maximized at $T=3\hat a/\hat c=9099/455$, where its square equals
\[
 \frac{16\hat c^3}{27\hat a}=\frac{94196375}{81891}<34^2.
\]
For $1\le T\le10$, only the early indices occur, and we have directly
\[
 \frac4{T^{3/2}}\sum_{t=1}^{T-1}\frac{B_t}{\eta_t/\eta_0}<27.
\]
After squaring, these are finite comparisons of rational numbers; Appendix~\ref{app:scalar} supplies exact upper bounds.
\end{proof}

We next bound the sum of the squares retained in \eqref{eq:potential-recursion}.
\begin{lemma}[Energy of the predictor-to-iterate displacements]\label{lem:increment-energy}
For $T\ge2$,
\begin{equation}\label{eq:w-energy}
 \sum_{t=1}^{T-1}\frac{C_t}{\eta_t^2}\|y_t-u_t\|^2
 \le\frac{2275D^2}{32\eta_0}.
\end{equation}
For $T=1$, the sum is empty.
\end{lemma}
\begin{proof}
Summing the completed-square bound \eqref{eq:potential-recursion} over $t=1,\dots,T-1$, and using \eqref{eq:predictor-step-identity} and $\|e_t\|\le\delta_T$, we obtain
\begin{align*}
 \sum_{t=1}^{T-1}\frac{C_t}{\eta_t^2}\|y_t-u_t\|^2
 \le{}&\mathcal P_0-\mathcal P_{T-1}
 +\sum_{t=1}^{T-1}\frac{C_t}{\eta_t^2}\|e_t\|^2
 +2\delta_T\sum_{t=1}^{T-1}B_t\|v_t\|.
\end{align*}
For $T\ge2$, \eqref{eq:initial-potential} gives $\mathcal P_0<D^2/\eta_0$. The remaining terms are bounded by \eqref{eq:potential-lower-square}, by \eqref{eq:coefficient-bounds} together with \eqref{eq:basic-error-sums}, and by \eqref{eq:coupling-bound}, respectively, so the right-hand side is at most
\[
 \left(1+35+\frac{35}{32}+34\right)\frac{D^2}{\eta_0}
 =\frac{2275D^2}{32\eta_0}.
\]
\end{proof}

\subsubsection{Bounds on the predictor distances}
The work of the anchored solver at iteration $t$ depends on the distance from its starting point $y_t$ to the zero $P_{\eta_t}(x_t)$ of $G_t$, which we denote by
\begin{equation}\label{eq:predictor-distance-def}
 r_t=\|y_t-P_{\eta_t}(x_t)\|.
\end{equation}
Of the pointwise bounds in the next lemma, only $r_0\le D$ is used later, to bound $r_0$ relative to the local radius $\rho_0$ when we count reflected steps. For $t\ge1$, the theorem that follows bounds the distances $r_t$ in aggregate, using the displacements $y_t-u_t$ retained in \eqref{eq:potential-recursion}.

\begin{lemma}[Predictor error with one inexactness term]\label{lem:predictor-pointwise}
We have $r_0\le D$, and for every $t\ge1$,
\begin{equation}\label{eq:predictor-one-error}
 r_t\le\eta_t\|v_t-v_{t-1}\|+\|e_t\|.
\end{equation}
\end{lemma}
\begin{proof}
Since $y_0=x_0$, the first claim follows from \eqref{eq:resolvent-displacement} with $a=x_0$. For $t\ge1$, let $p_t=P_{\eta_t}(x_t)$ and recall that $u_t=P_{\eta_t}(x_t+e_t)$. Then
\[
 y_t-p_t
 =\eta_t(v_t-v_{t-1})
 -\bigl[(x_t+e_t-u_t)-(x_t-p_t)\bigr].
\]
The bracketed term is the difference between the values of $I-P_{\eta_t}$ at $x_t+e_t$ and at $x_t$, so \eqref{eq:complement-resolvent} bounds its norm by $\|e_t\|$. The triangle inequality now gives \eqref{eq:predictor-one-error}.
\end{proof}

\begin{theorem}[Weighted predictor energy]\label{lem:outer-energy}
For every horizon $T\ge1$,
\begin{equation}\label{eq:predictor-energy}
 \sum_{t=1}^{T-1}(t+1)^2r_t^2
 \le\left(\sqrt{364}+\frac1{\sqrt2}\right)^2D^2
 <400D^2.
\end{equation}
\end{theorem}
\begin{proof}
The claim is immediate for $T=1$. For $T\ge2$, the lower bound in \eqref{eq:coefficient-bounds} and Lemma~\ref{lem:increment-energy} give
\[
 \sum_{t=1}^{T-1}(t+1)^2\|y_t-u_t\|^2
 \le\frac{128\eta_0}{25}
       \sum_{t=1}^{T-1}\frac{C_t}{\eta_t^2}\|y_t-u_t\|^2
 \le364D^2.
\]
With $p_t=P_{\eta_t}(x_t)$ as before, nonexpansiveness and the acceptance condition give
$\|u_t-p_t\|\le\|e_t\|$. By applying the triangle inequality in the weighted Euclidean norm on the product space to
$y_t-p_t=(y_t-u_t)+(u_t-p_t)$, and using \eqref{eq:basic-error-sums}, we obtain
\begin{align*}
 \left(\sum_{t=1}^{T-1}(t+1)^2r_t^2\right)^{1/2}
 &\le\left(\sum_{t=1}^{T-1}(t+1)^2\|y_t-u_t\|^2\right)^{1/2}
    +\left(\sum_{t=1}^{T-1}(t+1)^2\|e_t\|^2\right)^{1/2}\\
 &\le\left(\sqrt{364}+\frac1{\sqrt2}\right)D.
\end{align*}
The square of the final constant is $729/2+2\sqrt{182}<783/2<400$, since $182<(27/2)^2$.
\end{proof}

\begin{remark}[Dependency order]
Theorem~\ref{thm:residual} is proved from the error bounds and the potential estimates, without the predictor-energy bound. The residual bound then controls the residual--error coupling, which bounds the completed-square displacement energy of Lemma~\ref{lem:increment-energy} and, finally, the predictor energy. Hence the amortized bound on the oracle cost plays no role in the proof of the residual rate.
\end{remark}

% END sections/04b_outer.tex

% BEGIN sections/04c_reflection.tex
\subsection{The reflected model and the floored local step}\label{subsec:local-analysis}
We now show that the reflected model of Algorithm~\ref{alg:components-fd} is monotone with a unique zero, and that an approximate zero satisfying \eqref{eq:components-model-certificate} yields a cubic local error bound.

\subsubsection{Approximation, monotonicity, and solvability}
Throughout this subsection, $F:\R^n\to\R^n$ is globally monotone and $C^2$, with $L$-Lipschitz second derivative. These assumptions imply the following Taylor inequalities, for all $w,h\in\R^n$:
\begin{align}
 \norm{F(w+h)-F(w)-\partial F(w)h-\tfrac12\partial^2F(w)[h,h]}
 &\le\frac L6\norm h^3,\label{eq:taylor-value}\\
 \norm{\partial F(w+h)-\partial F(w)-\partial^2F(w)[h,\cdot]}
 &\le\frac L2\norm h^2.\label{eq:taylor-jac}
\end{align}
Indeed, the remainder in \eqref{eq:taylor-value} equals
\[
 \int_0^1(1-t)\bigl(\partial^2F(w+th)-\partial^2F(w)\bigr)[h,h]\,dt,
\]
and the remainder in \eqref{eq:taylor-jac} is
$\int_0^1(\partial^2F(w+th)-\partial^2F(w))[h,\cdot]dt$.
Since the integrals of $t(1-t)$ and $t$ over $[0,1]$ are $1/6$ and $1/2$, respectively, both estimates hold under $C^2$ regularity alone. Monotonicity of the differentiable operator $F$ also implies $\sym(\partial F(w))\succeq0$, as we see by taking directional limits in the monotonicity inequality.

We fix a center $w$ and a constant $H>0$ with $H\ge L$, and write $J=\partial F(w)$. For $\sigma\ge H$, we recall the reflected model
\[\mathcal F_\sigma(s)=\mathcal F_{w,\sigma}(s)
=\tfrac12(F(w+s)+F(w-s))+Js+\sigma\|s\|^2s.\]
Since $F$ and $w$ are fixed, we abbreviate $\mathcal F_{w,\sigma}$ as $\mathcal F_\sigma$. The reflected average is a central finite-difference construction with reflection scale one, and the identity
\[
 \tfrac12\bigl(F(w+s)+F(w-s)\bigr)
 =F(w)+\tfrac12\bigl(F(w+s)+F(w-s)-2F(w)\bigr)
\]
shows how it captures the quadratic Taylor term through a second-order central difference. Related lower-order approximations for convex minimization were developed by Nesterov~\cite[Section~4, Lemma~4.2, Eq.~(50)]{nesterov2021}; here, $\mathcal F_\sigma$ is an operator that need not have a scalar potential. Its Jacobian is available exactly from the second-order oracle:
\begin{equation}\label{eq:model-jacobian}
 \D\F_\sigma(s)=J+\tfrac12\bigl(\partial F(w+s)-\partial F(w-s)\bigr)
                   +\sigma(\norm{s}^2I+2ss^\top).
\end{equation}
The acceptance condition \eqref{eq:components-model-certificate} involves only computable values of the model.

\begin{proposition}[Approximation and monotonicity]\label{prop:model}
Suppose that $\sigma\ge H>0$ and $H\ge L$, and let $\psi=\norm{s}$ and $\Smat_\sigma(s)=\sym(\D\F_\sigma(s))$. Then
\begin{align}
 \norm{F(w+s)-\F_\sigma(s)+\sigma \psi^2s}&\le\tfrac L6\psi^3,\label{eq:approx}\\
 \Smat_\sigma(s)&\succeq (\sigma-L/2)\psi^2I+2\sigma ss^\top
                    \succeq\tfrac\sigma2\psi^2I+2\sigma ss^\top,\label{eq:positive}\\
 \norm{\D^2\F_\sigma(u)-\D^2\F_\sigma(v)}
               &\le(L+6\sigma)\norm{u-v}\le7\sigma\norm{u-v}.
               \label{eq:model-smooth}
\end{align}
In particular, $\F_\sigma$ is globally monotone, and its Jacobian is nonsingular whenever $s\ne0$.
\end{proposition}
\begin{proof}
By \eqref{eq:taylor-value} with $h=\pm s$, we have
\[
 F(w\pm s)=F(w)\pm Js+\tfrac12\partial^2F(w)[s,s]+R_\pm,
 \qquad \norm{R_\pm}\le\tfrac L6\psi^3.
\]
Subtracting these two expansions gives \eqref{eq:approx}. Similarly, \eqref{eq:taylor-jac} with $h=\pm s$ gives
\[
 \partial F(w\pm s)=J\pm\partial^2F(w)[s,\cdot]+E_\pm,
 \qquad \norm{E_\pm}\le\tfrac L2\psi^2.
\]
Therefore
\[
 \norm{J-\tfrac12(\partial F(w+s)+\partial F(w-s))}\le\tfrac L2\psi^2.
\]
Subtracting $\partial F(w+s)+\sigma(\psi^2I+2ss^\top)$ from \eqref{eq:model-jacobian} leaves the matrix bounded in this estimate. Since monotonicity of $F$ implies
$\sym(\partial F(w+s))\succeq0$, we obtain \eqref{eq:positive}.
Finally, differentiating \eqref{eq:model-jacobian} gives
\[
 \D^2\F_\sigma(s)=\tfrac12\bigl(\partial^2F(w+s)+\partial^2F(w-s)\bigr)
                  +\sigma\D^2(\norm{s}^2s).
\]
For $q(s)=\norm{s}^2s$, we have
\[
 \D^2q(s)[u,v]=2\ip{u}{v}s+2\ip{s}{u}v+2\ip{s}{v}u,
\]
so $\D^2q$ is $6$-Lipschitz, and \eqref{eq:model-smooth} follows because $\partial^2F$ is $L$-Lipschitz. Integrating \eqref{eq:positive} along segments shows that $\F_\sigma$ is monotone. If $s\ne0$ and $\D\F_\sigma(s)v=0$, then
$0=v^\top\D\F_\sigma(s)v\ge(\sigma \psi^2/2)\norm{v}^2$, so $v=0$, proving nonsingularity.
\end{proof}

\begin{corollary}[Existence and uniqueness]\label{cor:root}
For every $\sigma\ge H$, $\F_\sigma$ has exactly one zero. If $F(w)\ne0$, this zero is nonzero.
\end{corollary}
\begin{proof}
Let $a=\norm{F(w)}$. Integration of \eqref{eq:positive} along the segment from $0$ to $s$ gives
\[
 \ip{\F_\sigma(s)}s\ge\tfrac{5\sigma}6\norm{s}^4-a\norm{s}.
\]
Hence $\F_\sigma$ points strictly outward on every sufficiently large sphere about the origin, say of radius $R$, and a zero exists by Brouwer's fixed-point theorem: otherwise, the map
$s\mapsto-R\F_\sigma(s)/\norm{\F_\sigma(s)}$ on the ball of radius $R$ would have a fixed point on its boundary at which $\ip{\F_\sigma(s)}s<0$, a contradiction. For uniqueness, let $u\ne v$, $h=u-v$, and $b=v+h/2$. Integrating \eqref{eq:positive} from $v$ to $u$ and retaining both terms of its final lower bound, we obtain
\begin{align*}
 \ip{\F_\sigma(u)-\F_\sigma(v)}h
 &\ge\int_0^1\left[\frac\sigma2\|v+th\|^2\|h\|^2
                      +2\sigma\langle v+th,h\rangle^2\right]dt\\
 &=\frac\sigma2\|b\|^2\|h\|^2+2\sigma\langle b,h\rangle^2
   +\frac{5\sigma}{24}\|h\|^4\\
 &\ge\frac{5\sigma}{24}\|h\|^4>0.
\end{align*}
The equality follows when we write $v+th=b+(t-1/2)h$ and use
$\int_0^1(t-1/2)dt=0$ and $\int_0^1(t-1/2)^2dt=1/12$.
This proves uniqueness. Finally, $\F_\sigma(0)=F(w)$, so the zero is nonzero when $F(w)\ne0$.
\end{proof}

\subsubsection{The local cubic error bound}
The following estimate specializes the radial-error argument of
\citet[arXiv v1, Eqs.~(26)--(28)]{huangzhang2025} to the acceptance condition \eqref{eq:components-model-certificate}. Our direct proof covers both the inexact model solve and the early return when the floor test $\|F(w)\|\le\nu\xi$ holds.

\begin{lemma}[Cubic local error bound]\label{lem:step-contract}
Consider a call of Algorithm~\ref{alg:components-fd} in a run with a supplied distance bound ($\mathcal C=\varnothing$). Suppose that $F$ is globally $\nu$-strongly monotone, with $\nu>0$ and zero $z_\nu$, and that $F$ satisfies the regularity assumptions with $H>0$ and $H\ge L$. Let $c_\star$, $\vartheta$, and $\omega$ be as in \eqref{eq:components-local-constants}.
If $\|F(w)\|>\nu\xi$, so that the routine solves the model equation and returns $z=w+s$, then
\begin{align}
 \norm{F(z)+H\norm{s}^2s}&\le\tfrac H4\norm{s}^3,\label{eq:step-error}\\
 \norm{s}&\le\frac4{\sqrt{15}}\norm{w-z_\nu},\label{eq:step-length}\\
 \norm{F(z)}&\le c_\star H\norm{w-z_\nu}^3,\label{eq:step-residual}\\
 \norm{z-z_\nu}&\le\frac{c_\star H}{\nu}\norm{w-z_\nu}^3.\label{eq:step-cubic}
\end{align}
Consequently, with the local radius
\begin{equation}\label{eq:local-radius}
 \rho(\nu)=\omega\sqrt{\frac\nu H},
\end{equation}
whenever $\norm{w-z_\nu}\le\rho(\nu)$, Algorithm~\ref{alg:components-fd} returns $z$ with
\begin{equation}\label{eq:floored-contract}
 \norm{z-z_\nu}
 \le\max\{\vartheta\norm{w-z_\nu},\xi\}.
\end{equation}
More generally, for every center $w$, the returned point satisfies
\begin{equation}\label{eq:global-cubic-floor}
 \|z-z_\nu\|\le\max\{(c_\star H/\nu)\|w-z_\nu\|^3,\xi\}.
\end{equation}
\end{lemma}
Here $c_\star$ is the constant in the cubic error bounds, and $\omega$ scales the local radius so that $c_\star\omega^2=\vartheta$, the contraction factor in \eqref{eq:floored-contract}.
\begin{proof}
The Taylor estimate \eqref{eq:taylor-value}, applied at $w$ in the directions $s$ and $-s$, gives
\[
 \norm{F(w+s)-\tfrac12(F(w+s)+F(w-s))-\partial F(w)s}
 \le\tfrac L6\norm{s}^3.
\]
Together with \eqref{eq:components-model-certificate} and $H\ge L$, this gives \eqref{eq:step-error}.
We write $\psi=\|s\|>0$, $g=z-z_\nu$, and $d=\|w-z_\nu\|=\|g-s\|$.
By \eqref{eq:step-error}, we can write $F(z)=-H\psi^2s+e$ with $\|e\|\le H\psi^3/4$. Since $F(z_\nu)=0$, monotonicity gives
\[
 0\le\langle F(z),g\rangle
 =-H\psi^2\langle s,g\rangle+\langle e,g\rangle,
 \qquad \langle s,g\rangle\le\frac14\psi\|g\|.
\]
Rather than bounding $\|g\|$ by $\psi+d$, we use this bound in the expansion of $d^2$:
\begin{equation}\label{eq:geometric-step}
 d^2=\psi^2+\|g\|^2-2\langle s,g\rangle
 \ge\frac{15}{16}\psi^2+\left(\|g\|-\frac \psi4\right)^2.
\end{equation}
This proves \eqref{eq:step-length}. Hence
\[
 \|F(z)\|\le\frac54H\psi^3
 \le\frac54\left(\frac4{\sqrt{15}}\right)^3Hd^3
 =c_\star Hd^3.
\]
By \eqref{eq:strong-error-bound}, $\nu\|z-z_\nu\|\le\|F(z)\|$. If $d\le\rho(\nu)$, then $c_\star H d^2/\nu\le c_\star\omega^2=\vartheta$, so $\|z-z_\nu\|\le\vartheta d$.
It remains to consider the early return: if the floor test $\|F(w)\|\le\nu\xi$ holds, the routine returns $z=w$, and \eqref{eq:strong-error-bound} gives $\|w-z_\nu\|\le\xi$.
Combining the two cases proves \eqref{eq:floored-contract} and, in the same way, the final claim.
\end{proof}

\begin{remark}[A general radial-error calculation]
The same geometric argument applies to an acceptance condition of the form
$F(w+s)=-H\|s\|^2s+e$ with $\|e\|\le\varepsilon H\|s\|^3$ and $0\le\varepsilon<1$.
It gives
$\|s\|\le\|w-z_\nu\|/\sqrt{1-\varepsilon^2}$ and
\[
 \|F(w+s)\|\le
 \frac{1+\varepsilon}{(1-\varepsilon^2)^{3/2}}H\|w-z_\nu\|^3.
\]
The algorithm uses the tolerance in \eqref{eq:components-model-certificate}, which corresponds to $\varepsilon=1/4$ by \eqref{eq:step-error}.
\end{remark}

\begin{remark}[Two tests with different roles]
The model test \eqref{eq:components-model-certificate} is checked inside the Newton continuation routine, whereas the anchored solver checks the true residual condition $\|G(u)\|\le\mu\delta$, which is the only test used in the analysis of the outer iteration. The cubic model test drives the local convergence of the reflected step, while the true residual test provides the inexactness bound required by the outer iteration.
\end{remark}

% END sections/04c_reflection.tex

% BEGIN sections/04d_newton.tex
\subsection{Full-Jacobian Newton continuation: convergence and cost}\label{subsec:newton-analysis}
In this section, we analyze the Newton continuation routine, Algorithm~\ref{alg:components-newton}. We show in Theorem~\ref{thm:inner} that it terminates after a number of oracle calls and linear solves that depends only logarithmically on the ratio $\norm{\partial F(w)}^3/(H\norm{F(w)}^2)$. Throughout, we fix the input operator $F$ and the center $w$, and we use the abbreviation
$\mathcal F_\sigma=\mathcal F_{w,\sigma}$. We measure progress in the metric defined by the symmetric part of the model Jacobian, but every linear system solved by the algorithm involves the full Jacobian. The results of this section hold for every globally monotone input operator, whether or not it has a zero.

\subsubsection{A curvature lemma without a symmetric Jacobian}
Monotonicity of an operator constrains only the symmetric part of its Jacobian~\cite{ryuboyd2016}. Since Newton's method uses the full Jacobian, our analysis needs a corresponding bound on the second derivative, which Lemma~\ref{lem:curvature} provides when the second derivative is Lipschitz continuous. This estimate is related to curvature estimates for convex potentials~\cite[Eq.~(48)]{nesterov2021}, but its proof uses only the symmetry of the second derivative in its two arguments, so it requires neither a scalar potential nor self-concordance.
For a symmetric positive semidefinite matrix $S$, we use the seminorm $\norm{v}_S=(v^\top Sv)^{1/2}$. When $S\succ0$, the dual norm is $\norm{w}_{S^{-1}}=(w^\top S^{-1}w)^{1/2}$, and we have
$\norm{a}_{S^{-1}}=\sup_{\norm{b}_S\le1}|\ip{a}{b}|$.

\begin{lemma}[Curvature bounds from monotonicity]\label{lem:curvature}
Suppose that $F\in C^2(\R^n;\R^n)$ is globally monotone and that $\D^2F$ is $\bar L$-Lipschitz, where $\bar L\ge0$; the Jacobian $\D F$ need not be symmetric. Let $S(w)=\sym(\D F(w))$ denote the symmetric part of the Jacobian, and for a fixed point $z$, let $S=S(z)$ and $\mathsf T=\D^2F(z)$. Then for all $u,v\in\R^n$, we have
\begin{equation}\label{eq:strain-diagonal}
 \bigl|v^\top\D S(z)[u]v\bigr|
 \le\sqrt{2\bar L}\norm{u}\norm{v}\norm{v}_S.
\end{equation}
If, in addition, $S\succeq\tau I$ for some $\tau>0$, then
\begin{align}
 \norm{S^{-1/2}\D S(z)[u]S^{-1/2}}
          &\le\sqrt{\frac{2\bar L}{\tau}}\norm{u},\label{eq:strain-metric}\\
 \norm{\mathsf T[u,u]}_{S^{-1}}
          &\le3\sqrt{\frac{2\bar L}{\tau}}\norm{u}\norm{u}_S.
          \label{eq:curvature-diagonal}
\end{align}
\end{lemma}
\begin{proof}
Let $u,v\in\R^n$. Taylor's theorem for $\D F$, together with monotonicity of $F$, implies that for every real $t$, we have
\[
 0\le v^\top S(z+tu)v
 \le v^\top Sv+t\,v^\top\D S(z)[u]v
           +\tfrac{\bar L}2t^2\norm{u}^2\norm{v}^2.
\]
Let $a=v^\top Sv\ge0$, $b=v^\top\D S(z)[u]v$, and $c=(\bar L/2)\norm u^2\norm v^2$. If $c>0$, the quadratic $a+bt+ct^2$ is nonnegative for every real $t$, so its discriminant satisfies $b^2\le4ac$, which is \eqref{eq:strain-diagonal}. If $c=0$, the affine function $a+bt$ can be nonnegative on the entire real line only if $b=0$, so the same conclusion holds.

If $S\succeq\tau I$, then $\norm v\le\norm{v}_S/\sqrt\tau$, so \eqref{eq:strain-diagonal} implies that
\[
 |v^\top\D S(z)[u]v|
 \le\sqrt{2\bar L/\tau}\norm u\,v^\top Sv.
\]
By substituting $v=S^{-1/2}p$ for arbitrary $p\in\R^n$ and using the Rayleigh-quotient characterization of the norm of a symmetric matrix, we obtain \eqref{eq:strain-metric}.

The key step in the proof of \eqref{eq:curvature-diagonal} is the identity
\begin{equation}\label{eq:compatibility}
 \ip{\mathsf T[u,u]}w
       =2w^\top\D S(z)[u]u-u^\top\D S(z)[w]u.
\end{equation}
This identity relies only on the symmetry of $\mathsf T$ in its two derivative arguments. In coordinates, we have
$\mathsf T_{ijk}=\partial_j\partial_kF_i=\mathsf T_{ikj}$ and
$(\D S(z)[u])_{ij}=\frac12\sum_k(\mathsf T_{ijk}+\mathsf T_{jik})u_k$.
To exhibit the cancellation explicitly, we let $\mathsf T[a,\cdot]$ denote, for a vector $a$, the matrix whose $j$th column is $\mathsf T[a,e_j]$. Then
\[
 2w^\top\D S(z)[u]u
 =\ip{w}{\mathsf T[u,u]}+\ip{u}{\mathsf T[u,w]},
 \qquad
 u^\top\D S(z)[w]u=\ip{u}{\mathsf T[w,u]}.
\]
The symmetry $\mathsf T[u,w]=\mathsf T[w,u]$ now proves \eqref{eq:compatibility}.
By applying \eqref{eq:strain-metric} to the first term on the right-hand side of \eqref{eq:compatibility} and \eqref{eq:strain-diagonal} to the second term, we obtain
\begin{align*}
 2\bigl|w^\top\D S(z)[u]u\bigr|
   &\le2\sqrt{2\bar L/\tau}\norm{u}\norm{u}_S\norm{w}_S,\\
 \bigl|u^\top\D S(z)[w]u\bigr|
   &\le\sqrt{2\bar L}\norm{w}\norm{u}\norm{u}_S
    \le\sqrt{2\bar L/\tau}\norm{u}\norm{u}_S\norm{w}_S.
\end{align*}
Taking the supremum over $\norm{w}_S\le1$ proves \eqref{eq:curvature-diagonal}.
\end{proof}

Lemma~\ref{lem:curvature} yields the following bound on the second derivative at a center, in terms of the norm of the Jacobian there. We use this bound only in the analysis; the algorithms never evaluate $\partial^2F(w)$.

\begin{corollary}[A bound on the second derivative at a center]\label{cor:B-bound}
Suppose that $F$ is a globally monotone $C^2$ operator with $L$-Lipschitz second derivative. For a center $w$, let $j=\norm{\partial F(w)}$. Then
\begin{equation}\label{eq:B-bound}
 \norm{\partial^2F(w)[u,v]}\le3\sqrt{2Lj}\norm{u}\norm{v}.
\end{equation}
This bound holds also when $j=0$ or $L=0$.
\end{corollary}
\begin{proof}
Let $S=\sym(\partial F(w))$. Since $0\preceq S$ and $\norm S\le j$, the bound \eqref{eq:strain-diagonal}, with $\bar L=L$, gives
$\norm{\D S(w)[u]}\le\sqrt{2Lj}\norm{u}$. By applying this bound to both terms on the right-hand side of \eqref{eq:compatibility}, we obtain
$\norm{\partial^2F(w)[u,u]}\le3\sqrt{2Lj}\norm{u}^2$.
For unit vectors $u$ and $v$, the polarization identity gives
\[
 \partial^2F(w)[u,v]
 =\tfrac14\left(\partial^2F(w)[u+v,u+v]-\partial^2F(w)[u-v,u-v]\right),
\]
and since $\norm{u+v}^2+\norm{u-v}^2=4$, the claim holds for unit vectors. The general claim follows by rescaling.
\end{proof}

\subsubsection{Local Newton convergence in the symmetric-part metric}
For $s\ne0$, we define the normalized residual
\begin{equation}\label{eq:normalized}
 q_\sigma(s)=\frac{\norm{\F_\sigma(s)}_{\Smat_\sigma(s)^{-1}}}
                    {\sqrt\sigma\norm{s}^2}.
\end{equation}
This quantity measures the model residual in the dual norm defined by $\Smat_\sigma(s)$, and it is used only in the analysis. The next lemma shows that when $q_\sigma(s)\le1/33$, a full Newton step reduces $q_\sigma$ quadratically and changes the metric $\Smat_\sigma$ by at most a bounded factor.

\begin{lemma}[Newton convergence in an enlarged neighborhood]\label{lem:newton}
Suppose that $s\ne0$ and that $q=q_\sigma(s)\le1/33$. Then the full-Jacobian Newton step
\begin{equation}\label{eq:newton}
 v=-\D\F_\sigma(s)^{-1}\F_\sigma(s),\qquad s^+=s+v
\end{equation}
is well defined, $s^+\ne0$, and
\begin{align}
 \|v\|&\le\sqrt2q\|s\|,\label{eq:newton-distance}\\
 \tfrac34\Smat_\sigma(s)&\preceq\Smat_\sigma(s^+)
 \preceq\tfrac54\Smat_\sigma(s),\label{eq:newton-metric}\\
 q_\sigma(s^+)&\le\frac{29}{2}q^2\le\frac q2.\label{eq:newton-contract}
\end{align}
More precisely, with $d(q)=\sqrt{56}q+14q^2$, we have the metric comparison
\begin{equation}\label{eq:metric-sharp}
 (1-d(q))S\preceq\Smat_\sigma(s^+)\preceq(1+d(q))S,
 \qquad S=\Smat_\sigma(s),\qquad d(q)\le8q<\tfrac14.
\end{equation}
If $q\le1/100$, the sharper bound $q_\sigma(s^+)\le13q^2$ also holds.
\end{lemma}
\begin{proof}
Let $\psi=\|s\|$, $S=\Smat_\sigma(s)$, and
$\Lambda=\|\F_\sigma(s)\|_{S^{-1}}=q\sqrt\sigma \psi^2$.
Since $s\ne0$, \eqref{eq:positive} shows that $\D\F_\sigma(s)$ is nonsingular, so the Newton step is well defined, and the Newton equation gives
\[
 \|v\|_S^2=v^\top\D\F_\sigma(s)v
 =-\langle v,\F_\sigma(s)\rangle\le\|v\|_S\Lambda.
\]
Thus $\|v\|_S\le\Lambda$, and by \eqref{eq:positive}, we have
$\|v\|\le\sqrt2q\psi$. This proves \eqref{eq:newton-distance} and, because $\sqrt2q<1$, that $s^+\ne0$.

Next, we apply Lemma~\ref{lem:curvature} to $\F_\sigma$ with $\bar L=7\sigma$ and
$\tau=\sigma \psi^2/2$; these values are valid because $\D^2\F_\sigma$ is $7\sigma$-Lipschitz and because of \eqref{eq:positive}. Taylor's theorem for the symmetric part $\Smat_\sigma$, together with \eqref{eq:strain-metric}, gives
\[
 \|S^{-1/2}(\Smat_\sigma(s+v)-S)S^{-1/2}\|
 \le\frac{\sqrt{28}}\psi\|v\|+\frac7{\psi^2}\|v\|^2
 \le\sqrt{56}q+14q^2.
\]
For $q\le1/33$, we have $\sqrt{56}+14q<8$ and $8q<1/4$, which proves
\eqref{eq:metric-sharp} and \eqref{eq:newton-metric}.
To bound the new residual, we expand $\F_\sigma(s+v)$ about $s$. The Newton equation cancels the constant and linear terms of this expansion, \eqref{eq:curvature-diagonal} bounds the quadratic term, and the Lipschitz continuity of $\D^2\F_\sigma$ bounds the remainder. Consequently,
\begin{align*}
 \|\F_\sigma(s+v)\|_{S^{-1}}
 &\le\frac{3\sqrt{28}}{2\psi}\|v\|\|v\|_S
   +\frac{7\sigma}{6\sqrt{\sigma \psi^2/2}}\|v\|^3\\
 &\le\left(3\sqrt{14}q^2+\frac{14}{3}q^3\right)\sqrt\sigma \psi^2.
\end{align*}
Since $\Smat_\sigma(s^+)\succeq(1-d(q))S$ by \eqref{eq:metric-sharp} and $\|s^+\|\ge(1-\sqrt2q)\psi$ by \eqref{eq:newton-distance}, the definition of $q_\sigma$ yields the more precise estimate
\begin{equation}\label{eq:newton-envelope}
 q_\sigma(s^+)\le
 \frac{3\sqrt{14}+(14/3)q}
 {\sqrt{1-d(q)}(1-\sqrt2q)^2}\,q^2.
\end{equation}
For $q\le1/33$, we have $1-d(q)>3/4$,
$1-\sqrt2q\ge221/231$, $\sqrt{3/4}>19/22$, and
$3\sqrt{14}+(14/3)q<4511/396$, so the coefficient in
\eqref{eq:newton-envelope} is less than
\[
 \frac{4511/396}{(19/22)(221/231)^2}<\frac{29}{2}.
\]
Since also $(29/2)(1/33)<1/2$, this proves \eqref{eq:newton-contract}.
For $q\le1/100$, we have instead $1-d(q)\ge23/25$,
$1-\sqrt2q\ge197/200$, and
$3\sqrt{14}+(14/3)q<3389/300$. Since $\sqrt{23/25}>19/20$, it follows that
\[
 \frac{3389/300}{(19/20)(197/200)^2}<13,
\]
which proves the final assertion.
\end{proof}

\subsubsection{Continuation in the regularization parameter}
In its continuation phase, Algorithm~\ref{alg:components-newton} reduces $\sigma$ to $H$ by the factor $1-\varepsilon_c$ per step (the last step stops at $H$), applying one Newton step after each reduction. Here $\varepsilon_c$ is defined by
\eqref{eq:components-continuation-constant}--\eqref{eq:components-epsilon-explicit}.
The left-hand side of \eqref{eq:components-continuation-constant} is strictly
increasing in the decrement on $(0,1/2)$, starts below $1/33$, and tends
to infinity, so the positive root exists and is unique. The two constants in \eqref{eq:components-continuation-constant} have distinct roles: $1/33$ is the radius, measured by $q_\sigma$, of the Newton neighborhood in Lemma~\ref{lem:newton}, while $1/75$ is the bound on $q_\sigma$ that is maintained from one continuation step to the next. The following lemma shows that a reduction of $\sigma$ by a factor no smaller than $1-\varepsilon_c$ keeps the iterate inside the Newton neighborhood, and that one Newton step then restores the bound $1/75$.

\begin{lemma}[Continuation invariant]\label{lem:continuation}
Suppose that $q_\sigma(s)\le1/75$, and let $\sigma'=(1-e)\sigma\ge H$,
where $0\le e\le\varepsilon_c$. Then
\begin{equation}\label{eq:q-change}
 q_{\sigma'}(s)
 \le\frac{q_\sigma(s)+\sqrt{2/5}\,e}
 {\sqrt{(1-2e)(1-e)}}\le\frac1{33}.
\end{equation}
Moreover, one full Newton step at $\sigma'$ produces $s^+\ne0$ with
$q_{\sigma'}(s^+)<1/75$.
\end{lemma}
\begin{proof}
Let $\psi=\|s\|$. It follows from \eqref{eq:positive} that
\[
 \sigma(\psi^2I+2ss^\top)\preceq2\Smat_\sigma(s),\qquad
 \Smat_{\sigma'}(s)\succeq(1-2e)\Smat_\sigma(s).
\]
We define $\Sigma=(\sigma \psi^2/2)I+2\sigma ss^\top$. Then
$\Smat_\sigma(s)^{-1}\preceq \Sigma^{-1}$ and
$s^\top \Sigma^{-1}s=2/(5\sigma)$, so that
\[
 \frac{\|e\sigma \psi^2s\|_{\Smat_\sigma(s)^{-1}}}
 {\sqrt\sigma \psi^2}\le\sqrt{2/5}\,e.
\]
By combining this bound with the identity
$\F_{\sigma'}(s)=\F_\sigma(s)-e\sigma \psi^2s$ and the metric comparison above, we obtain the first inequality in the lemma. Since the right-hand side of this inequality increases with $q_\sigma(s)$ and with $e$, the second inequality follows from \eqref{eq:components-continuation-constant}. Lemma~\ref{lem:newton} now applies and gives $s^+\ne0$ and
$q_{\sigma'}(s^+)\le29/(2\cdot33^2)<1/75$.
Finally, the inequalities $\sqrt{2/5}<633/1000$ and
\[
 \frac{(1/75+633/40000)^2}{(19/20)(39/40)}<\frac1{33^2}
\]
show that the left-hand side of \eqref{eq:components-continuation-constant} is less than $1/33$ when the decrement is $1/40$. Hence $1/40<\varepsilon_c$, so the rational value $1/40$ may also be used as the decrement.
\end{proof}

\subsubsection{Termination and logarithmic oracle cost}
We now prove that Algorithm~\ref{alg:components-newton} terminates, and we bound its complete cost, including the initialization phase and the final termination test. Every test in the algorithm uses only computable model values. The parameters of the algorithm are linked through the bound $q_\sigma(s)<1/75$ of Lemma~\ref{lem:continuation}: the tolerance $1/107$ in the initialization test ensures that this bound holds when continuation begins, and the decrement $\varepsilon_c$ ensures that each continuation step preserves it. Both choices are made possible by the size of the Newton neighborhood $q\le1/33$ in Lemma~\ref{lem:newton}.

\begin{theorem}[Termination and cost of Newton continuation]\label{thm:inner}
Suppose that $F\in C^2(\R^n;\R^n)$ is globally monotone with $L$-Lipschitz second derivative. Then for every center $w$ and every $H>0$ with $H\ge L$, Algorithm~\ref{alg:components-newton} terminates. If $F(w)=0$, it returns $w$ immediately. Otherwise, it returns a point $w+s$ with $\|\mathcal F_{w,H}(s)\|\le(H/12)\|s\|^3$, using
\begin{equation}\label{eq:backend-cost}
O\!\left(\log\left(2+\frac{\norm{\partial F(w)}^3}{H\norm{F(w)}^2}\right)\right)
\end{equation}
operator evaluations, full-Jacobian evaluations, and nonsymmetric linear solves. In this case, every iterate $s$ generated by the algorithm, including the returned displacement, is nonzero.
\end{theorem}
\begin{proof}
If $F(w)=0$, the algorithm returns $w$ at once, so we assume that $F(w)\ne0$. We bound in turn the number of tests or steps in each of the three phases of Algorithm~\ref{alg:components-newton} (initialization, continuation, and final refinement), and then convert these counts into oracle calls. Throughout, we write $a=\norm{F(w)}$ and $j=\norm J$, where $J=\partial F(w)$ is the cached Jacobian, and we define $Z=j^3/(Ha^2)$ and $\bar H=\max\{H,j^3/a^2\}$.

\paragraph{Initialization.}
Because of the choice of $s$ in the algorithm, each point tested during initialization satisfies $F(w)+\sigma\norm{s}^2s=0$. Taylor expansion of $F(w\pm s)$ about $w$, together with the bound \eqref{eq:B-bound} on the second derivative at the center, therefore gives
\[
\norm{\F_\sigma(s)}\le j\psi+\frac32\sqrt{2Lj}\,\psi^2+\frac L6\psi^3,
\qquad \psi=(a/\sigma)^{1/3}.
\]
The definition of $\bar H$ implies that $j\le \bar H^{1/3}a^{2/3}$ and $L\le \bar H$. Hence, after division by $a$, the three terms on the right-hand side are bounded by $(\bar H/\sigma)^{1/3}$, $(3\sqrt2/2)(\bar H/\sigma)^{2/3}$, and $\bar H/(6\sigma)$, respectively. Thus, if $\sigma\ge110^3\bar H$, we have
\begin{equation}\label{eq:init-bound}
\frac{\norm{\F_\sigma(s)}}a
\le\frac1{110}+\frac{3\sqrt2}{2\cdot110^2}+\frac1{6\cdot110^3}
<\frac1{107}.
\end{equation}
(The strict inequality can also be checked in rational arithmetic by replacing $\sqrt2$ with $3/2$.) Since $\sigma$ starts at $H$ and is doubled after each failed test, and since $110^3\bar H=110^3H\max\{1,Z\}$, the number of initialization tests is at most
\[
 1+\left\lceil\log_2\left(110^3\max\{1,Z\}\right)\right\rceil.
\]
Hence the initialization phase ends after $O(\log(2+Z))$ tests, and the value $\sigma_0$ of $\sigma$ at which the test is passed satisfies
\[
\sigma_0\le2\cdot110^3\max\{H,j^3/a^2\}.
\]
At this point, we have $\sigma_0\psi^3=a$, so \eqref{eq:positive} and the initialization test give
$q_{\sigma_0}(s)\le\sqrt2/107<1/75$.

\paragraph{Continuation.}
Since $q_{\sigma_0}(s)<1/75$, Lemma~\ref{lem:continuation} applies to the first continuation step and, by induction, to every subsequent step. Each continuation step therefore produces a nonzero iterate $s$ with $q_\sigma(s)<1/75$ at the new value of $\sigma$. This conclusion includes the last step, in which $\sigma'=H$ and the decrement may be smaller than $\varepsilon_c$. The number of continuation steps is at most
\begin{equation}\label{eq:continuation-count}
\left\lceil\frac{\log(\sigma_0/H)}{-\log(1-\varepsilon_c)}\right\rceil,
\end{equation}
with no steps when $\sigma_0=H$. By the bound on $\sigma_0$ above, this number is also $O(\log(2+Z))$. Its coefficient $1/[-\log(1-\varepsilon_c)]$ is less than $40$, because $-\log(1-z)\ge z$ for $0<z<1$ and $\varepsilon_c>1/40$.

\paragraph{Final refinement.}
Let $s_0$ be the first iterate with $\sigma=H$, that is, the iterate at the start of the final refinement phase, and let $s_k$ denote the iterate after $k$ refinement steps. We define
$\psi_k=\norm{s_k}$, $S_k=\Smat_H(s_k)$, and $q_k=q_H(s_k)$. Lemma~\ref{lem:newton} gives
\[
q_k\le4^{-k}q_0,\qquad
\norm{s_{k+1}-s_k}\le\sqrt2q_k\psi_k,\qquad
S_{k+1}\preceq(1+8q_k)S_k,
\]
where $q_0\le1/75$ by the continuation phase (or by initialization, if there are no continuation steps). For the first of these bounds, note that $(29/2)q_k\le29/150<1/4$ throughout refinement, so \eqref{eq:newton-contract} gives $q_{k+1}\le q_k/4$; it follows that $\sum_{k\ge0}q_k\le4q_0/3\le4/225$. The bound on the step length and the triangle inequality give
\[
 (1-\sqrt2q_k)\psi_k\le \psi_{k+1}\le(1+\sqrt2q_k)\psi_k.
\]
Since $1+x\le e^x$ for $x\ge0$, the products of the upper factors satisfy
\[
 \prod_{i<k}(1+\sqrt2q_i)\le e^{4\sqrt2/225}<2,
 \qquad \prod_{i<k}(1+8q_i)\le e^{32/225}<2.
\]
For the lower factors, note that all $\sqrt2q_i$ lie in $[0,1]$, and that induction on the number of factors proves
$\prod_i(1-x_i)\ge1-\sum_i x_i$ for such $x_i$. Hence
$\prod_{i<k}(1-\sqrt2q_i)\ge1-4\sqrt2/225>1/2$.
By chaining the step-length and matrix comparisons over $i<k$, we obtain
\begin{equation}\label{eq:final-products}
\psi_0/2\le \psi_k\le2\psi_0,\qquad S_k\preceq2S_0.
\end{equation}
The termination test measures the model residual in the Euclidean norm, which we relate to $q_k$ through the norm of $S_k$. With $\kappa_0=\norm{S_0}/(H\psi_0^2)$, the definition of $q_k$ and \eqref{eq:final-products} give
\begin{equation}\label{eq:final-ratio}
\frac{\norm{\F_H(s_k)}}{H\psi_k^3}
\le q_k\sqrt{\frac{\norm{S_k}}{H\psi_k^2}}
\le4^{-k}q_0\sqrt{8\kappa_0}.
\end{equation}
The termination test holds when the left-hand side of \eqref{eq:final-ratio} is at most $1/12$. If $q_0=0$, it therefore holds already at $s_0$. Otherwise, it holds after at most
\[
\max\left\{0,\left\lceil\log_4\!\left(12q_0\sqrt{8\kappa_0}\right)\right\rceil\right\}
\]
refinement steps. It remains to bound $\kappa_0$ in terms of the data at the center. We set $\psi=\psi_0$ and $\theta=j/(H\psi^2)$. Taylor expansion about $w$, together with \eqref{eq:B-bound} and $L\le H$, gives
\[
\kappa_0\le\theta+3\sqrt{2\theta}+\frac72\le10(1+\theta),
\]
and
\begin{equation}\label{eq:model-center-value}
\norm{\F_H(s_0)-F(w)}
\le j\psi+\frac32\sqrt{2Hj}\,\psi^2+\frac76H\psi^3
\le\frac94(j\psi+H\psi^3).
\end{equation}
To verify the last inequality, we set $a_1=\sqrt{j\psi}$ and $b_1=\sqrt{H\psi^3}$. The difference between the two sides is then the quadratic form
$\frac54a_1^2-\frac{3\sqrt2}{2}a_1b_1+\frac{13}{12}b_1^2$, which is nonnegative because its leading coefficient and its determinant $11/48$ are positive.
In addition, since $q_0\le1/75$ and $\|z\|\le\sqrt{\|S_0\|}\|z\|_{S_0^{-1}}$, the bound on $\kappa_0$ gives
\[
\norm{\F_H(s_0)}\le\frac{\sqrt{10}}{75}\bigl(H\psi^3+\sqrt{Hj}\,\psi^2\bigr)
\le\frac{\sqrt{10}}{50}(j\psi+H\psi^3).
\]
By the triangle inequality, it follows that
\[
a\le\left(\frac94+\frac{\sqrt{10}}{50}\right)(j\psi+H\psi^3)<3(j\psi+H\psi^3).
\]
For $j>0$, this inequality implies that
\[
\psi\ge\min\left\{\frac{a}{6j},\left(\frac{a}{6H}\right)^{1/3}\right\},\qquad
\theta\le\max\{36Z,6^{2/3}Z^{1/3}\}\le36(1+Z),
\]
so that $\kappa_0\le370(1+Z)$. For $j=0$, the bound on $\kappa_0$ above gives $\kappa_0\le7/2$ directly. In either case, the number of refinement steps implied by \eqref{eq:final-ratio} is $O(\log(2+Z))$.

\paragraph{Quadratic convergence of the final refinement.}
The geometric bound just derived suffices for the complexity estimate, but the quadratic recurrence \eqref{eq:newton-contract} gives a sharper bound on the number of refinement steps. Let
$b_k=(29/2)q_k$. Then
\[
 b_k\le b_0^{2^k},\qquad b_0\le\frac{29}{150}<\frac12,
 \qquad q_k\le\frac2{29}\,2^{-2^k}.
\]
Using \eqref{eq:final-products} in the first inequality of \eqref{eq:final-ratio}, we see that the termination test holds as soon as
\[
 2^{2^k}\ge\frac{24}{29}\sqrt{8\kappa_0}.
\]
It therefore suffices that
\begin{equation}\label{eq:quadratic-refinement-count}
 k\ge\left\lceil\log_2\max\left\{1,
 \log_2\max\left\{1,\frac{24}{29}\sqrt{8\kappa_0}\right\}\right\}\right\rceil.
\end{equation}
By the bound on $\kappa_0$, this requires only $O(1+\log(1+\log(2+Z)))$ refinement steps. The initialization and continuation phases still require $O(\log(2+Z))$ steps, so these two phases determine the overall bound.

\paragraph{Oracle accounting.}
Finally, we convert the counts above into oracle calls. Each model value requires two operator evaluations, each model Jacobian requires two full-Jacobian evaluations in addition to the cached matrix $J$, and each Newton step requires one linear solve with a nonsingular matrix. Since each of the three phases uses $O(\log(2+Z))$ tests or Newton steps, the bound \eqref{eq:backend-cost} follows.
\end{proof}

\begin{remark}[Explicit counts for the three phases]\label{rem:backend-counts}
Consider a call with $F(w)\ne0$, and let $n_{\rm init}$ denote the number of initialization tests, $n_{\rm cont}$ the number of continuation steps, and $n_{\rm ref}$ the number of Newton steps in the final refinement phase. Even if the model value computed for each test of the refinement loop is not reused in the subsequent Newton step, the numbers of operator evaluations, Jacobian evaluations, and linear solves satisfy
\[
 N_F\le3+2n_{\rm init}+2n_{\rm cont}+4n_{\rm ref},\qquad
 N_{\partial F}\le1+2n_{\rm cont}+2n_{\rm ref},\qquad
 N_{\rm solve}=n_{\rm cont}+n_{\rm ref}.
\]
These counts arise as follows. The value and the Jacobian at the center are evaluated once. Each initialization test uses two operator values, and each continuation step uses two values and two Jacobians. Each Newton step of the final refinement uses at most four values and two Jacobians, and the test that ends the refinement uses two more values. Reusing values that are already available can only reduce these counts. In addition to the oracle calls, forming a model Jacobian requires $O(n^2)$ arithmetic operations, and dense elimination requires $O(n^3)$ operations per solve.
\end{remark}

% END sections/04d_newton.tex

% BEGIN sections/04e_anchoring.tex
\subsection{Anchored resolvent computation: correctness and cost}\label{subsec:anchored-analysis}
We now analyze the anchored solver, Algorithm~\ref{alg:components-anchor}. We show that it returns a point $u$ with $\|G(u)\|\le\mu\delta$, and we bound the total number of reflected steps that it performs, including those in unsuccessful trials. Throughout, $G$ is a globally $\mu$-strongly monotone operator, with $\mu>0$, that satisfies the
regularity assumptions, and $z^\star$ denotes its zero. The inputs to
Algorithm~\ref{alg:components-anchor} are a predictor $y$ and an accuracy
$\delta>0$. We let $r=\|y-z^\star\|$; this distance is unknown to the algorithm and is used only in the analysis. The quantities
$\rho,\xi,S,M$ and $R_j,K_j,r_k,\nu_k$ are as defined in
\eqref{eq:components-inner-accuracy} and \eqref{eq:components-anchor-schedule}.
The analysis follows the zeros of the anchored operators as $\nu$ decreases to $\mu$, and our first result bounds how far these zeros move.

\begin{lemma}[Movement along the anchored path]\label{lem:root-path}
For $\nu\ge\mu$, let $z_\nu$ denote the zero of
$G(\cdot)+(\nu-\mu)(\cdot-y)$. Then
\begin{equation}\label{eq:root-path}
 \|z_\nu-y\|\le r,\qquad
 \|z_\nu-z_{\nu'}\|\le r(1-\nu'/\nu)
 \quad(\nu\ge\nu'\ge\mu).
\end{equation}
\end{lemma}
\begin{proof}
Existence and uniqueness of $z_\nu$ follow from Lemma~\ref{lem:resolvent-facts}.
For $\nu>\mu$, the definition of $z_\nu$ and monotonicity of $G$ give
\[
 (\nu-\mu)\langle y-z_\nu,z_\nu-z^\star\rangle
 =\langle G(z_\nu)-G(z^\star),z_\nu-z^\star\rangle\ge0.
\]
By expanding $\|y-z^\star\|^2$ and using this inequality, we obtain the first inequality in \eqref{eq:root-path}. When $\nu=\mu$, it holds with equality, since $z_\mu=z^\star$. For the second inequality, note that the $\nu$-strongly monotone operator
$F_\nu=G+(\nu-\mu)(\cdot-y)$ satisfies
$F_\nu(z_{\nu'})=(\nu-\nu')(z_{\nu'}-y)$.
The error bound of Lemma~\ref{lem:resolvent-facts}, followed by the first inequality, therefore gives
\[
 \|z_\nu-z_{\nu'}\|\le\frac{\nu-\nu'}\nu\|z_{\nu'}-y\|
 \le r(1-\nu'/\nu).
\]
\end{proof}

We next show that a trial whose radius is at least $r$ succeeds. The key step is an induction showing that each anchoring center lies within the local convergence radius of Lemma~\ref{lem:step-contract} about the current zero $z_{\nu_k}$, so that each reflected step brings the center within $\vartheta r_k$ of that zero. The constant $\alpha$ determines how quickly the radii $r_k$ decrease, and its relation to the contraction factor $\vartheta$ ensures that this property is preserved from one step to the next.

\begin{lemma}[A valid anchoring trial]\label{lem:valid-trial}
Suppose that trial $j$ of Algorithm~\ref{alg:components-anchor} has radius $R=R_j\ge r$ and is not interrupted by a \textsc{RejectGuess} signal (which can occur only in distance-adaptive mode). Then the spatial test $\|w-y\|\le2R_j$ does not reject the trial, and the final point $u$ of the trial satisfies $\|G(u)\|\le\mu\delta$.
\end{lemma}
\begin{proof}
We consider first the anchoring phase. Let $w_k$ denote the center at the start of anchoring step $k$, so that $w_0=y$. We prove by induction that
\begin{equation}\label{eq:anchor-invariant}
 \|w_k-z_{\nu_k}\|\le r_k.
\end{equation}
For $k=0$, this bound follows from \eqref{eq:root-path}, since $r_0=R\ge r$.
Suppose that \eqref{eq:anchor-invariant} holds for some $k<K_j$. Since the local radius of Lemma~\ref{lem:step-contract} satisfies $\rho(\nu_k)=r_k$, and since $\xi\le\vartheta\rho\le\vartheta r_k$,
Lemma~\ref{lem:step-contract} gives
$\|w_{k+1}-z_{\nu_k}\|\le\vartheta r_k$.
We first ignore the lower bound $\rho$ in the definition of $r_{k+1}$. With $x=\alpha+k$, we then have
$r_k=\alpha R/x$ and $r_{k+1}=\alpha R/(x+1)$.
By the triangle inequality and \eqref{eq:root-path}, using $r\le R$ and $\nu_{k+1}/\nu_k=r_{k+1}^2/r_k^2$, we obtain
\begin{align*}
 \frac{\|w_{k+1}-z_{\nu_{k+1}}\|}{r_{k+1}}
 &\le\vartheta\frac{r_k}{r_{k+1}}
       +\frac{R}{r_{k+1}}\left(1-\frac{r_{k+1}^2}{r_k^2}\right)\\
 &=\vartheta\left(1+\frac1x\right)+\frac2\alpha-\frac1{\alpha(x+1)}.
\end{align*}
The parameter identities
\begin{equation}\label{eq:anchor-opt-identities}
 \vartheta+\frac2\alpha=1,\qquad
 \vartheta=\frac1{\alpha+1},\qquad \alpha^2=2\alpha+2
\end{equation}
imply that the last expression is at most one whenever $x\ge\alpha$.
Indeed, by the first identity, this expression is at most one if and only if $\vartheta/x\le1/[\alpha(x+1)]$, and by the second identity, this inequality is equivalent to $\alpha\le x$.
If $r_{k+1}$ is increased to $\rho$ by the lower bound in its definition (which can happen only when $k+1=K_j$), both
$\vartheta r_k/r_{k+1}$ and
$R(1/r_{k+1}-r_{k+1}/r_k^2)$ decrease, so the same bound holds for this final step. This completes the induction and proves \eqref{eq:anchor-invariant}. By the choice of $K_j$, we have $r_{K_j}=\rho$ and $\nu_{K_j}=\mu$, so the anchoring phase ends at a point $w_{K_j}$ with $\|w_{K_j}-z^\star\|\le\rho$.

For the refinement phase, we define
\[
 a_i=\rho\vartheta^{(3^i-1)/2}\quad(i\ge0).
\]
Thus $a_0=\rho$ and $a_{i+1}=\vartheta a_i^3/\rho^2$.
Let $w^{(i)}$ denote the center at the start of refinement step $i$, so that $w^{(0)}=w_{K_j}$. Since $c_\star H/\mu=\vartheta/\rho^2$, and since
$\vartheta\xi^3/\rho^2\le\xi$ because $\xi\le\vartheta\rho<\rho$, the global cubic estimate \eqref{eq:global-cubic-floor} yields, by induction,
\begin{equation}\label{eq:cubic-refinement}
 \|w^{(i)}-z^\star\|\le\max\{a_i,\xi\}.
\end{equation}
In particular, the center $w^{(S)}$ of the last of the $S+1$ refinement steps satisfies $\|w^{(S)}-z^\star\|\le\max\{a_S,\xi\}$. If this step is an early return, its output $u$ satisfies $\|G(u)\|\le\mu\xi\le\mu\delta$. Otherwise, the cubic residual bound in the proof of Lemma~\ref{lem:step-contract} gives
\[
 \mu^{-1}\|G(u)\|
 \le\max\{a_{S+1},\vartheta\xi^3/\rho^2\}\le\delta.
\]
The last inequality follows from the definition of $S$ and $\xi\le\delta$.

It remains to show that the spatial test does not reject the trial. During the anchoring phase, each point $w_{k+1}$ returned by a reflected step lies within $r+\vartheta r_k\le(1+\vartheta)R<2R$ of $y$, by \eqref{eq:root-path}. During the refinement phase, \eqref{eq:cubic-refinement} shows that each returned point lies within $\rho$ of $z^\star$, and hence within $r+\rho\le2R$ of $y$.
\end{proof}

\begin{lemma}[Total reflected-step count]\label{lem:resolvent-cost}
In a run with a supplied distance bound ($\mathcal C=\varnothing$), Algorithm~\ref{alg:components-anchor} terminates and returns a point $u$ with $\|G(u)\|\le\mu\delta$.
The total number of reflected steps, including those in unsuccessful trials, satisfies
\begin{equation}\label{eq:explicit-inner-count}
 N_{\rm FD}^{\rm inner}<(2\alpha+1)\left(M+\frac{2r}{\rho}\right).
\end{equation}
Moreover, the center of every reflected step lies in the ball $B(y,2R_{j^\star})$, where
\begin{equation}\label{eq:trial-radius-bound}
 j^\star=\min\{j:R_j\ge r\},\qquad
 R_{j^\star}\le\max\{M\rho,2r\}.
\end{equation}
\end{lemma}
\begin{proof}
Every reflected step terminates, by Theorem~\ref{thm:inner}, and the preceding lemma shows that the algorithm returns no later than trial $j^\star$. Since trial $j$ performs at most $K_j$ anchoring steps and $M$ refinement steps, it uses at most
\[
 K_j+M\le\alpha(2^jM-1)+1+M
\]
reflected steps. With $J=j^\star$, summation over $j=0,\dots,J$ gives
\begin{align*}
 \sum_{j=0}^J(K_j+M)
 &\le\alpha M(2^{J+1}-1)+(M+1-\alpha)(J+1)\\
 &\le\alpha M(2^{J+1}-1)+M2^J
 <(2\alpha+1)2^JM.
\end{align*}
Here we used $\alpha>1$ and $J+1\le2^J$.
If $J=0$, this bound is $(2\alpha+1)M$. If $J>0$, the minimality of $j^\star$ gives $R_{J-1}<r$, that is,
$2^JM<2r/\rho$. The bound \eqref{eq:explicit-inner-count} covers both cases, and the same two cases give the bound on $R_{j^\star}$ stated in the lemma.
Finally, the spatial test is applied to each returned point before it becomes a new center, so every center in trial $j$ lies in $B(y,2R_j)$. Since all attempted radii, including those of unsuccessful trials, are at most $R_{j^\star}$, this proves the bound on the centers.
\end{proof}

We conclude with two comments on the choice of parameters. The refinement length $S$ is determined by the cubic recurrence for the bounds $a_q$ itself: it is the smallest integer for which $a_{S+1}\le\delta$. Similarly, the floor $\xi=\min\{\delta,\vartheta\rho\}$ is the largest value that satisfies both conditions used in the proof of the anchoring results above: an early return must meet the final accuracy ($\xi\le\delta$), and an early return during anchoring must preserve the invariant \eqref{eq:anchor-invariant} ($\xi\le\vartheta\rho$).

% END sections/04e_anchoring.tex

% BEGIN sections/04f_total.tex
\subsection{Composition and total oracle complexity}\label{subsec:total-analysis}
We now complete the proof of Theorem~\ref{thm:main}, for a run with a supplied distance bound ($\mathcal C=\varnothing$). We first bound the total number $N_{\rm FD}$ of reflected steps used to approximate the resolvents, and then bound the oracle cost of each step, within the Newton continuation routine, in terms of the original problem data.

\subsubsection{A bound on the total number of reflected steps}
At outer iteration $t$, let $S_t$, $M_t$, and $\xi_t$ denote the quantities in
\eqref{eq:components-inner-accuracy}. The corresponding radius is
\begin{equation}\label{eq:rho-t}
 \rho_t=\frac{\omega}{\sqrt{H\eta_t}}
 =\frac{\omega D\sqrt{210}}
 {\sqrt\lambda\sqrt{(t+5)(t+6)(t+7)}}.
\end{equation}
It follows from \eqref{eq:eta-bounds} that
\begin{equation}\label{eq:rho-both}
 \frac{\omega D}{\sqrt\lambda(t+1)^{3/2}}
 \le\rho_t\le\frac{\omega D\sqrt{210}}{\sqrt\lambda(t+1)^{3/2}},
 \qquad \rho_t\le\frac{\omega D}{\sqrt\lambda}.
\end{equation}
Theorem~\ref{lem:outer-energy} and the Cauchy--Schwarz inequality give
\begin{align}\label{eq:amortized-distance}
 \sum_{t=1}^{T-1}\frac{r_t}{\rho_t}
 &\le\frac{\sqrt\lambda}{\omega D}
 \left(\sum_{t=1}^{T-1}(t+1)^2r_t^2\right)^{1/2}
 \left(\sum_{t=1}^{T-1}(t+1)\right)^{1/2}\\
 &\le\frac{15\sqrt\lambda}{\omega}T.\notag
\end{align}
The finite sum in the second factor is at most $9T^2/16$, since
$9T^2/16-(T-1)(T+2)/2=(T-4)^2/16$.
The initial ratio satisfies $r_0/\rho_0\le\sqrt\lambda/\omega$, so that
\begin{equation}\label{eq:distance-sum}
 \sum_{t=0}^{T-1}\frac{r_t}{\rho_t}
 \le\frac{\sqrt\lambda}{\omega}(1+15T)
 \le\frac{16\sqrt\lambda}{\omega}T.
\end{equation}

To bound the refinement lengths, we note that
$(3^{s+1}-1)/2\ge3s+1$ for every integer $s\ge0$, so the defining condition for $S_t$ holds whenever
$\rho_t\vartheta^{3s+1}\le\delta_T$.
If $\log(\rho_t/\delta_T)\le\Theta$, then $S_t=0$.
Otherwise, rounding up the smallest real $s$ that satisfies this sufficient condition gives
\[
 M_t=S_t+1
 \le\frac53+\frac{\log_+(\rho_t/\delta_T)}{3\Theta}.
\]
The same bound holds when $S_t=0$. Since $\omega\sqrt{210}/\sqrt\lambda>1$, \eqref{eq:rho-both} gives
\[
 \log_+(\rho_t/\delta_T)
 \le\log(\omega\sqrt{210}/\sqrt\lambda)
    +\frac32\log\frac{T}{t+1}.
\]
Summing over $t$ and using the elementary inequality $\log(T!)\ge T\log T-T+1$, we obtain
\begin{equation}\label{eq:sum-S}
 \sum_{t=0}^{T-1}M_t
 \le\left[\frac53+
 \frac{\log(\omega\sqrt{210}/\sqrt\lambda)+3/2}{3\Theta}\right]T.
\end{equation}
Summing \eqref{eq:explicit-inner-count} over $t$ and using \eqref{eq:distance-sum} and
\eqref{eq:sum-S}, we obtain
\begin{equation}\label{eq:explicit-total-primitives}
 N_{\rm FD}<\mathcal B(\lambda)T.
\end{equation}
Appendix~\ref{app:scalar} shows that $\mathcal B(\lambda)<500$ on
$[1/400,1]$ and $\mathcal B(1/400)<45$, so the conservative limit of $4000T$ reflected steps in distance-adaptive mode never interrupts a run with a valid distance bound.

Every attempted trial performs at least one reflected step, unless the trial-radius guard of Algorithm~\ref{alg:components-anchor} rejects the entire distance guess, so the residual tests at the ends of trials require only $O(N_{\rm FD}+T)$ operator evaluations. Computing the refinement lengths takes $O(\sum_t M_t)$ scalar operations, and the cached outer values require at most $T$ further evaluations.

\subsubsection{A lower bound on the residual at the start of each model solve}
The cost bound of Theorem~\ref{thm:inner} requires a lower bound on the residual at the center of each model solve.
For $t<T$, \eqref{eq:eta-bounds} and \eqref{eq:rho-both} imply
\begin{equation}\label{eq:mu-lower}
 \mu_t\ge\frac{HD^2}{\lambda T^3},\qquad
 \rho_t\ge\frac{\omega}{\sqrt\lambda}\delta_T.
\end{equation}
Since $\vartheta\omega>1/9$ and $\lambda\le1$, we have
\begin{equation}\label{eq:floor-uniform}
 \frac{\delta_T}{9}\le\xi_t
 =\min\{\delta_T,\vartheta\rho_t\}\le\delta_T.
\end{equation}
For the choice $\lambda=1/400$, we have
$20\vartheta\omega>1$, so that $\xi_t=\delta_T$ for every outer iteration.
Every operator evaluated by a reflected step has the form
\begin{equation}\label{eq:local-operator}
 F(w)=A(w)+\nu w-b,\qquad \nu\ge\mu_t,
\end{equation}
with known $b$; its second derivative is that of $A$.
A reflected step that solves the model equation therefore starts with a residual satisfying
\begin{equation}\label{eq:residual-floor}
 a:=\|F(w)\|>\nu\xi_t
 \ge\frac{HD^3}{9\lambda T^{9/2}}.
\end{equation}
This bound is needed only at the center, where the Newton continuation routine starts, and not for later Newton iterates.

\subsubsection{Bounds on the Jacobians at the subproblem centers}
We first bound the distances of the centers from $x_0$. By \eqref{eq:scaled-residual} and \eqref{eq:eta-bounds},
\[
 \|y_t-x^\star\|\le2D+\frac85(2D)=\frac{26}{5}D.
\]
Nonexpansiveness of the exact resolvent then gives
\begin{equation}\label{eq:predictor-radius}
 r_t\le\frac{36}{5}D<12D,\qquad
 \|y_t-x_0\|\le\frac{31}{5}D<11D.
\end{equation}
These bounds also hold at $t=0$. By Lemma~\ref{lem:resolvent-cost}, all attempted trial radii are at most $R_{j^\star}$, and
\[
 R_{j^\star}\le\max\{M_t\rho_t,2r_t\}
 \le\max\{M_t\rho_t,24D\}.
\]
From \eqref{eq:rho-both} and \eqref{eq:components-inner-accuracy}, we have
$M_t=O(1+\log T)$, uniformly for $\lambda\in[1/400,1]$.
The spatial tests, which keep every center within $2R_{j^\star}$ of $y_t$, together with $\nu_k=Hr_k^2/\omega^2$, imply
\begin{equation}\label{eq:center-ball}
 \|w-x_0\|\le cD(1+\log T),\qquad
 \nu\le cHD^2(1+\log T)^2.
\end{equation}
The numerical constant $c$ is uniform for $\lambda\in[1/400,1]$, and the bounds hold in unsuccessful trials as well. Refinement uses $\nu=\mu_t\le400HD^2$, which satisfies the same estimate.

Let $j_0=\|\partial A(x_0)\|$. Corollary~\ref{cor:B-bound} gives
$\|\partial^2A(x_0)\|\le3\sqrt{2Lj_0}$, so Taylor's theorem, with $\Delta=\|w-x_0\|$, yields
\[
 \|\partial A(w)\|
 \le j_0+3\sqrt{2Lj_0}\Delta+\frac L2\Delta^2
 \le4j_0+4HR^2.
\]
Adding $\nu I$ and using the bounds above, we obtain
\begin{equation}\label{eq:J-bound}
 \|\partial F(w)\|\le cHD^2\kappa\log^2(2T),
 \qquad\kappa=1+\frac{j_0}{HD^2}.
\end{equation}
This spatial bound is needed only at the subproblem centers, since Theorem~\ref{thm:inner} bounds the whole cost of the Newton continuation routine by its center data; the global assumptions cover its reflected query points.

\subsubsection{Completion of the proof of the main theorem}
\begin{proof}[Completion of the proof of Theorem~\ref{thm:main}]
By Theorem~\ref{thm:inner}, together with \eqref{eq:residual-floor} and
\eqref{eq:J-bound}, each reflected step that solves the model equation requires
\[
 O\!\left(\log\left(2+c\kappa^3T^9\log^6(2T)\right)\right)
 =O\bigl(\log(2+\kappa T)\bigr)
\]
operator evaluations, Jacobian evaluations, and linear solves.
(The factor $\lambda^2\le1$ that arises from \eqref{eq:residual-floor} can be dropped in this uniform upper bound.)
An early return has constant oracle cost. These bounds, together with
\eqref{eq:explicit-total-primitives} and the count of trial-end residual tests above, establish
\eqref{eq:main-count}. Theorem~\ref{thm:residual} gives the residual bounds.
For every $z\in\mathcal X$, the monotonicity of $A$ and \eqref{eq:outer-radius} give
\[
 \langle A(z),u_t-z\rangle
 \le\langle A(u_t),u_t-z\rangle
 \le\|A(u_t)\|(R_{\mathcal X}+3D).
\]
By setting $t=T-1$ and taking the supremum over $z\in\mathcal X$, we obtain \eqref{eq:main-gap}. The gap is nonnegative because
$x^\star\in\mathcal X$ and $A(x^\star)=0$. This completes the proof of Theorem~\ref{thm:main}.

\end{proof}

\begin{corollary}[Accuracy and oracle-budget bounds]\label{cor:accuracy}
Suppose that the assumptions of Theorem~\ref{thm:main} hold. For $\epsilon>0$, let
\[
 T_\epsilon=\max\left\{1,
 \left\lceil\left(\frac{1728HD^3}{\lambda\epsilon}\right)^{1/4}\right\rceil\right\}.
\]
Then the method with horizon $T_\epsilon$ returns a point with residual at most $\epsilon$, using
$O(\mathcal B(\lambda)T_\epsilon\log(2+\kappa T_\epsilon))$
evaluations of each available oracle and the same order of linear solves.
Moreover, there are numerical constants $c_1,c_2>0$ such that, whenever
$N\ge2c_1\mathcal B(\lambda)\log(2+\kappa N)$, a suitably chosen horizon uses at most $N$
operator and Jacobian evaluations in total and returns a point $u$ satisfying
\begin{equation}\label{eq:budget-rate}
 \|A(u)\|\le c_2\frac{HD^3\mathcal B(\lambda)^4}{\lambda}
 \left[\frac{\log(2+\kappa N)}{N}\right]^4.
\end{equation}
\end{corollary}
\begin{proof}
The first claim follows by setting $T=T_\epsilon$ in Theorem~\ref{thm:main}; this horizon does not require knowledge of $\kappa$.
For the second claim, choose $c_1\ge1$ at least as large as the constant in the combined oracle bound \eqref{eq:main-count}, and let
\[
 T=\left\lfloor\frac{N}
 {c_1\mathcal B(\lambda)\log(2+\kappa N)}\right\rfloor.
\]
Then $T\ge N/[2c_1\mathcal B(\lambda)\log(2+\kappa N)]\ge1$, $T\le N$,
and the guaranteed cost is at most $N$. Substituting the lower bound on $T$ into \eqref{eq:main-rate} gives \eqref{eq:budget-rate}.
\end{proof}

The logarithmic factor in these bounds comes from solving the reflected model equation. Evaluating the model is inexpensive, since the reflection scale is fixed and each model value uses two operator evaluations, and the refinement lengths and unsuccessful radius trials are already included in the linear bound on $N_{\rm FD}$. Within the Newton continuation routine, the final refinement has a doubly logarithmic bound, but our bounds for initialization and continuation are logarithmic. We do not know whether this remaining overhead can be removed.

% END sections/04f_total.tex

% BEGIN sections/04g_distance.tex
\subsection{Distance adaptation: correctness and the cost of rejected guesses}\label{subsec:distance-analysis}
Algorithm~\ref{alg:components-adaptive} removes the need for a distance bound, but still requires the smoothness bound $H$. We show that its three guards (the limit on reflected steps in Algorithm~\ref{alg:components-fd}, the outer radius test in Algorithm~\ref{alg:components-outer}, and the trial-radius limit in Algorithm~\ref{alg:components-anchor}) never reject a valid guess, and that they control the cost of an invalid one. The argument for invalid guesses does not apply Theorem~\ref{thm:main}.

\begin{proposition}[Correctness and cost without a distance bound]\label{prop:distance-wrapper}
Suppose that Algorithm~\ref{alg:components-adaptive} is applied with inputs satisfying its requirements, let $x^\star$ be any zero of $A$, and let $D_*=\norm{x_0-x^\star}$. Define
\[
 \ell_* = \min\{\ell\ge0:D_\ell\ge D_*\},\qquad
 \kappa_\ell=1+\frac{\norm{\partial A(x_0)}}{HD_\ell^2}.
\]
Then the algorithm returns a point with residual at most $\epsilon$ no later than at guess $\ell_*$. All attempted guesses together use
\begin{equation}\label{eq:wrapper-sum}
 O\!\left(\sum_{\ell=0}^{\ell_*}
 T_\ell\log(2+\kappa_\ell T_\ell)\right)
\end{equation}
operator evaluations, Jacobian evaluations, and linear-system solves, and this number is at most
\begin{equation}\label{eq:wrapper-simple}
 O\!\left((T_{\ell_*}+\ell_*+1)
       \log(2+\kappa_0T_{\ell_*})\right).
\end{equation}
If $D_*>D_0$, then $D_{\ell_*}<2D_*$. This guarantee concerns the residual; a stopping test based on the restricted gap would also require a known radius for the test set.
\end{proposition}
\begin{proof}
\emph{Valid guesses succeed.} If $D_\ell\ge D_*$, the proof of Theorem~\ref{thm:main} shows that the run uses fewer than $4000T_\ell$ reflected steps, by \eqref{eq:explicit-total-primitives}; that every outer point lies within $3D_\ell$ of $x_0$, by \eqref{eq:outer-radius}; and that every trial radius needed at iteration $t$ is at most
$\max\{M_t\rho_t,24D_\ell\}$, by \eqref{eq:predictor-radius} and Lemma~\ref{lem:resolvent-cost}. Hence none of the three guards interrupts the run, and Theorem~\ref{thm:main} and the choice of $T_\ell$ imply that its output has residual at most $\epsilon$. Because the final residual test is explicit, an output accepted at an earlier guess is also valid.

\emph{Every guess, valid or not, has the stated cost.} Fix a possibly invalid guess, and let $D=D_\ell$ and $T=T_\ell$ in this part of the proof. By the outer guard in Algorithm~\ref{alg:components-outer}, the previously accepted outer points satisfy $\norm{u_s-x_0}\le3D$, so that $\norm{x_s-x_0}\le3D$. Each returned $u_s$ also satisfies its acceptance condition, which is checked directly whether or not the guess is valid. Thus for $t\ge1$,
\[
 \eta_{t-1}\norm{v_{t-1}}
 \le\norm{u_{t-1}-x_{t-1}}+\delta_T\le7D,
\]
and
\[
 \norm{y_t-x_0}\le3D+\frac85\,7D<15D.
\]
For $t=0$, we have $y_0=x_0$. The trial-radius guard in Algorithm~\ref{alg:components-anchor}, the spatial test on the centers, and the bound $M_t=O(1+\log T)$ now imply that
\[
 \norm{w-x_0}\le15D+2\max\{M_t\rho_t,24D\}
       \le cD(1+\log T),
 \qquad \nu\le cHD^2(1+\log T)^2.
\]
These center bounds do not assume $D\ge D_*$, and neither does the algebraic calculation \eqref{eq:mu-lower}--\eqref{eq:residual-floor} of the residual floor. Consequently, the proof of \eqref{eq:J-bound} and Theorem~\ref{thm:inner} show that each reflected step that solves the model equation uses $O(\log(2+\kappa_\ell T_\ell))$ oracle calls and linear solves; by the same theorem, every reflected step terminates, even when its center lies outside the local contraction ball. The counter $\mathcal C.c$ is incremented before every call to \FD, including early returns, and is not reset when a trial restarts, so the limit in Algorithm~\ref{alg:components-fd} allows at most $4000T_\ell$ reflected steps per guess. An unsuccessful trial performs at least one reflected step before restarting, unless the trial-radius guard ends the entire guess, so trial-end residual tests and guard checks add only $O(T_\ell)$ oracle calls. This proves the bound for each guess, and hence \eqref{eq:wrapper-sum}.

To prove \eqref{eq:wrapper-simple}, let $\hat T_\ell=(1728HD_\ell^3/(\lambda\epsilon))^{1/4}$. Then $\hat T_\ell=2^{3\ell/4}\hat T_0$ and $T_\ell\le1+\hat T_\ell$, so that
\[
 \sum_{\ell=0}^{\ell_*}T_\ell
 \le\ell_*+1+\frac{q_{\ell_*}}{1-2^{-3/4}}
 <\ell_*+1+3T_{\ell_*}.
\]
Since also $\kappa_\ell\le\kappa_0$ and $T_\ell\le T_{\ell_*}$ for $\ell\le\ell_*$, the bound \eqref{eq:wrapper-simple} follows from \eqref{eq:wrapper-sum}. Finally, the minimality of $\ell_*$ implies that $D_{\ell_*}<2D_*$ when $D_*>D_0$.
\end{proof}

% END sections/04g_distance.tex

\FloatBarrier

% BEGIN sections/05_parameters.tex
\section{Selection of the algorithmic parameters}\label{sec:parameters}
In this section, we explain the choice of parameters. The parameters serve different purposes: the anchoring weight controls the outer potential, the proximal scale balances residual decay against subproblem work, the inner regularization follows a path of strongly monotone equations, and the continuation decrement keeps Newton's method in its local convergence neighborhood. Because these roles interact, optimizing one parameter in isolation can be misleading. Here, ``optimal'' always means optimal for an explicitly stated upper bound or within an explicitly stated family.

\subsection{The polynomial degree of the accelerated schedule}
The anchoring weight $\beta_t=4/(t+4)$ is the critical value in a family of polynomial schedules that are compatible with the potential argument, when each regularized equation is solved by a cubic local method. Faster growth of the proximal steps $\eta_t$ improves the outer residual bound, but for schedules beyond $m=4$ in the family below (in which $\eta_t$ grows like $t^{m-1}$), the additional subproblem work outweighs this gain, as the following result shows.

\begin{proposition}[Balance between acceleration and subproblem work]\label{prop:degree-balance}
Consider the schedules indexed by an integer $m\ge3$,
\begin{equation}\label{eq:degree-family}
 \beta_t^{(m)}=\frac{m}{t+m},\quad
 B_t^{(m)}=\binom{t+m}{m},\quad
 \eta_t^{(m)}=\eta_0\prod_{j=m+1}^{2m-1}\frac{t+j}{j},\quad
 C_t^{(m)}=B_t^{(m)}\eta_t^{(m)}\frac{t}{m}.
\end{equation}
With the same inexact proximal equations and error tolerance $D/T^{3/2}$ as in Algorithm~\ref{alg:components-outer},
the potential argument gives an outer residual bound $O_m(D/(\eta_0T^m))$
and weighted predictor energy $O_m(D^2)$. For fixed positive
$\eta_0HD^2$, the reflected implementation, run with a supplied distance bound ($\mathcal C=\varnothing$), requires
\[
 \widetilde O_m\bigl(T+T^{(m-2)/2}\bigr)
\]
oracle calls. The corresponding exponent of the residual bound in terms of the total oracle budget is
\begin{equation}\label{eq:degree-exponent}
 \min\left\{m,\frac{2m}{m-2}\right\},
\end{equation}
which is maximized at $m=4$.
\end{proposition}
\begin{proof}
The schedules satisfy
\[
 B_{t-1}^{(m)}=B_t^{(m)}(1-\beta_t^{(m)}),\quad
 C_t^{(m)}=B_{t-1}^{(m)}\eta_t^{(m)}/\beta_t^{(m)},\quad
 C_{t+1}^{(m)}-C_t^{(m)}=2B_t^{(m)}\eta_t^{(m)}.
\]
The last identity follows from
$\eta_{t+1}^{(m)}/\eta_t^{(m)}=(t+2m)/(t+m+1)$.
Thus the exact potential identity and its completed-square inequality remain valid. The products in \eqref{eq:degree-family} imply that, with constants depending only on $m$,
\[
 B_t^{(m)}\asymp_m(t+1)^m,\quad
 C_{t+1}^{(m)}\asymp_m\eta_0(t+1)^{2m},\quad
 \frac{C_t^{(m)}}{(\eta_t^{(m)})^2}\asymp_m\frac{(t+1)^2}{\eta_0}
 \quad(t\ge1).
\]
Let $V=\max_{t<T}\sqrt{C_{t+1}^{(m)}}\|v_t\|$ and
$Q=\max_{t<T}B_t^{(m)}/\sqrt{C_{t+1}^{(m)}}=O_m(\eta_0^{-1/2})$.
The error budgets and the potential descent imply
$\mathcal P_t\le O_m(D^2/\eta_0)+2QDV$,
while at a maximizing index, monotonicity gives
$\mathcal P_t\ge V^2-2QDV$.
The resulting quadratic inequality yields $V=O_m(D/\sqrt{\eta_0})$,
which implies the stated pointwise residual bound.
Retaining the negative square and using
$\mathcal P_t\ge-Q^2D^2$, we obtain
\[
 \sum_{t=1}^{T-1}\frac{C_t^{(m)}}{(\eta_t^{(m)})^2}
 \|y_t-u_t\|^2=O_m(D^2/\eta_0).
\]
The weighted triangle inequality and the error budget then imply that
$\sum_{t=1}^{T-1}(t+1)^2r_t^2=O_m(D^2)$.

For this family, we have $\rho_t\asymp_m D(t+1)^{-(m-1)/2}$, so the
Cauchy--Schwarz inequality gives
\[
 \sum_{t=1}^{T-1}\frac{r_t}{\rho_t}
 \le\frac{c_m}{D}
 \left(\sum_{t=1}^{T-1}(t+1)^2r_t^2\right)^{1/2}
 \left(\sum_{t=1}^{T-1}(t+1)^{m-3}\right)^{1/2}
 =O_m(T^{(m-2)/2}).
\]
To account for the cost of the implementation, and not only for its local calls, let
$\zeta=\eta_0HD^2>0$, held fixed in this comparison. The schedules give
$\mu_t=1/\eta_t^{(m)}\ge c_mHD^2T^{-(m-1)}$ and
$\rho_t\ge c_mD T^{-(m-1)/2}$, where the constants may depend on
$m$ and $\zeta$. Thus
\[
 \xi_t=\min\{D/T^{3/2},\vartheta\rho_t\}
 \ge c_mD T^{-\max\{3/2,(m-1)/2\}}.
\]
Every reflected step that solves the model equation therefore starts with an operator residual greater than
$\mu_t\xi_t$, which is a positive instance-dependent constant times a negative power of $T$. Furthermore, since $\rho_t\le c_mD$, the sufficient bound
$M_t\le5/3+\log_+(\rho_t/\delta_T)/(3\Theta)$ from Section~\ref{subsec:total-analysis} implies that
$\sum_{t<T}M_t=O_m(T(1+\log T))$.

The outer bounds $\|x_t-x^\star\|\le2D$ and
$\eta_t^{(m)}\|v_t\|\le2D$ remain valid. Since
$\eta_t^{(m)}/\eta_{t-1}^{(m)}=(t+2m-1)/(t+m)\le2$, every predictor
is within $6D$ of $x^\star$, and hence $r_t\le8D$.
Lemma~\ref{lem:resolvent-cost} therefore bounds every attempted radius by
$\max\{M_t\rho_t,16D\}$. The spatial tests then give center distances
$O_m(D(1+\log T))$ and anchoring coefficients
$O_m(HD^2(1+\log T)^2)$, and Corollary~\ref{cor:B-bound} bounds the center Jacobians as in Section~\ref{subsec:total-analysis}. Using these upper bounds and the residual floor in Theorem~\ref{thm:inner} adds only logarithmic factors to the count of reflected steps. This proves the asserted
oracle bound for a run with $\mathcal C=\varnothing$, including unsuccessful trials.
The constants hidden by the subscript $m$ depend on $m$ and $\zeta$, but not
on $n$ or $T$.

Up to logarithmic factors, the work is therefore $T^{\max\{1,(m-2)/2\}}$, and
eliminating $T$ from the residual bound $O_m(T^{-m})$ gives
\eqref{eq:degree-exponent}. For $m\le4$, this exponent equals $m$; for $m\ge4$,
the expression $2m/(m-2)$ decreases with $m$. Hence the maximum is
attained at $m=4$.
\end{proof}

Thus, in our construction, increasing the growth rate of $\eta_t$ beyond cubic does not improve the oracle exponent. The result concerns the exponents given by our analysis of the potential and the subproblems; it is not a lower bound for general methods.

\subsection{Joint choice of the anchoring speed and contraction radius}
We turn next to the constants of the anchored solver. Within the local radius $\rho(\nu)=\omega\sqrt{\nu/H}$, a reflected step reduces the distance to the zero by the factor $\vartheta=c_\star\omega^2$ (up to the floor $\xi$), where $c_\star$ is the constant in the cubic error bound of Lemma~\ref{lem:step-contract}; the constant $\alpha$ sets the speed at which the anchoring radius $r_k$ decreases. A larger local radius reduces the number of regularization stages but weakens the contraction at each stage, so we choose the speed and the contraction factor jointly.

\begin{proposition}[Optimal calibration in the reciprocal-radius family]\label{prop:anchor-calibration}
Let $\chi\in(0,1)$ be a proposed local contraction factor, let
$\omega_\chi=\sqrt{\chi/c_\star}$, and consider the schedule
\[
 r_k=\frac{R}{1+k/a},\qquad \nu_k=Hr_k^2/\omega_\chi^2,
 \qquad a>2.
\]
The one-step upper bound obtained from the local contraction estimate and the movement of the anchored zeros is no larger than the next radius, uniformly over the stages, if and only if
\begin{equation}\label{eq:anchor-admissible}
 \chi\le\min\left\{1-\frac2a,\frac{a^2-a-1}{(a+1)^2}\right\}.
\end{equation}
Among the pairs $(a,\chi)$ that satisfy this sufficient condition, the leading coefficient
$a/\omega_\chi$ is minimized by
\[
 a=1+\sqrt3=\alpha,\qquad \chi=2-\sqrt3=\vartheta.
\]
\end{proposition}
\begin{proof}
Before clipping, the one-step upper bound at $x=a+k$ is
\[
 g(x)=\chi\left(1+\frac1x\right)+\frac2a-\frac1{a(x+1)}.
\]
Its derivative has the sign of $x/(x+1)-\sqrt{aq}$, and since $x/(x+1)$ is increasing,
any interior critical point is a minimum.
Therefore the supremum over $x\ge a$ is the larger of $g(a)$ and
$\lim_{x\to\infty}g(x)$, and requiring both of these quantities to be at most one gives
\eqref{eq:anchor-admissible}. The same endpoints control the discrete sequence $x=a+k$, and clipping only improves the bound.

For fixed $a$, the ratio $a/\omega_\chi$ is minimized by the largest admissible $\chi$.
The two upper bounds on $\chi$ in \eqref{eq:anchor-admissible} intersect at $a_\star=1+\sqrt3$,
since their difference is $(a^2-2a-2)/[a(a+1)^2]$.
On $(2,a_\star]$, the objective, apart from the constant
$\sqrt{c_\star}$, is $a/\sqrt{1-2/a}$, whose derivative has the sign of $a-3$ and is therefore negative on this interval.
On $[a_\star,\infty)$, the objective is
$a(a+1)/\sqrt{a^2-a-1}$, whose derivative has the sign of
$2a^3-3a^2-5a-2$.
This polynomial takes the value $a_\star>0$ at $a_\star$ and is strictly increasing for larger $a$.
Hence the unique minimizer is $a_\star$, with
$\chi=1-2/a_\star=2-\sqrt3$.
\end{proof}

This calibration minimizes the leading coefficient $a/\rho$ in the number of anchoring stages; it does not account for regularization paths outside this family, or for the ceiling terms and nonlinear-solver costs of particular instances.
The trial radii are doubled for a similar reason: with a geometric trial factor $\gamma>1$,
the leading restart overhead is proportional to $\gamma^2/(\gamma-1)$,
whose minimum occurs at $\gamma=2$.

\subsection{The proximal scale at a fixed reflected-step budget}
The proximal scale $\lambda$ multiplies every proximal step size but changes neither the potential identities nor the predictor-energy estimate. Increasing $\lambda$ improves the residual constant, which is proportional to $1/\lambda$, but increases the normalized predictor distances in proportion to $\sqrt\lambda$, and with them the number of reflected steps. For this reason, the largest proximal step is not necessarily the best choice for a fixed computational budget.

To make this trade-off explicit, we let $x=\sqrt\lambda$ and define
\[
 \mathfrak a=\frac53+\frac{\log(\omega\sqrt{210})+3/2}{3\Theta},\qquad
 \mathfrak b=\frac1{3\Theta},\qquad
 \mathfrak c=\frac{32}{\omega}.
\]
Then
$\mathcal B(\lambda)=(2\alpha+1)(\mathfrak a-\mathfrak b\log x+\mathfrak c x)$,
and the factor in \eqref{eq:budget-rate} that depends on $\lambda$ is
$\mathcal B(\lambda)^4/\lambda$.

\begin{proposition}[Work-balanced proximal scale]\label{prop:scale-choice}
On the interval $[1/400,1]$, the factor
$\mathcal B(\lambda)^4/\lambda$ has a unique minimizer
$\lambda_\star=x_\star^2$, where
\begin{equation}\label{eq:scale-optimal}
 \mathfrak c x_\star+\mathfrak b\log x_\star
 =\mathfrak a+2\mathfrak b.
\end{equation}
Numerically, $x_\star\simeq0.05197583$ and
$\lambda_\star\simeq0.00270149$.
The nearby rational choice $\lambda=1/400$ satisfies
$N_{\rm FD}<45T$.
\end{proposition}
\begin{proof}
Let $K(x)=\mathfrak a-\mathfrak b\log x+\mathfrak c x>0$, so that $\mathcal B(\lambda)^4/\lambda$ is a constant multiple of $K(x)^4/x^2$.
The derivative of $K(x)^4/x^2$ has the sign of
\[
 2xK'(x)-K(x)
 =\mathfrak c x+\mathfrak b\log x-\mathfrak a-2\mathfrak b.
\]
This expression is strictly increasing in $x$, because its derivative is
$\mathfrak c+\mathfrak b/x>0$.
By the scalar bounds in Appendix~\ref{app:scalar}, it is negative at $x=1/20$ and positive at $x=1$.
Hence there is exactly one stationary point in the interval; the objective decreases before this point and increases after it.
The numerical values are obtained by solving this monotone scalar equation. The bound at $\lambda=1/400$ follows from
\eqref{eq:explicit-total-primitives} and the scalar estimates.
\end{proof}

The minimization is exact for this factor of the uniform upper bound, in which the logarithmic oracle overhead has been bounded uniformly for
$\lambda\in[1/400,1]$; thus $\lambda_\star$ need not minimize the actual oracle count or computing time on a given instance.
Any of $\lambda_\star$, $1/400$, or $1$ can be supplied to the algorithms.
The choice $1/400$ avoids solving \eqref{eq:scale-optimal} while retaining the improved explicit work bound.

\subsection{Relative accuracy and Newton step selection}
The remaining choices also have explicit roles. The outer tolerance $\delta_T=D/T^{3/2}$ ensures that
$\sum_{t<T}\|e_t\|\le D$ and
$\sum_{t=1}^{T-1}(t+1)^2\|e_t\|^2\le D^2/2$, uniformly in the
horizon; these are the error bounds used in the quantitative potential argument. This pointwise tolerance is sufficient, but we do not claim that it is necessary. The model tolerance $H\|s\|^3/12$ and the worst-case Taylor error $H\|s\|^3/6$ add up to the bound $H\|s\|^3/4$ in \eqref{eq:step-error}, which determines the constant $c_\star$. A different tolerance would change $c_\star$ (the remark following Lemma~\ref{lem:step-contract} gives the general formula) and would require re-optimizing the local radius.

In the anchored solver, $\xi=\min\{\delta,\vartheta\rho\}$ is the largest floor satisfying both requirements of the analysis: an early return must meet the final accuracy, and during anchoring it must also preserve the contraction invariant. The integer $S$ in \eqref{eq:components-inner-accuracy} is the smallest nonnegative integer for which the cubic recurrence guarantees the final accuracy. These choices avoid the oversolving that would result from a much smaller fixed floor, or from a linear-rate estimate in place of the cubic refinement.

In the Newton continuation routine, the full step length one cancels the constant and linear terms in the expansion of the model; a fixed damping factor different from one would leave a first-order term in the residual and would not give the same quadratic local estimate. The continuation decrement $\varepsilon_c$ in \eqref{eq:components-continuation-constant} is the largest for which our estimates keep the normalized residual in the neighborhood $q\le1/33$, starting from the invariant $q\le1/75$. The initialization tolerance $a/107$ gives a normalized residual of at most $\sqrt2/107\le1/75$ at acceptance, and no larger tolerance of the form $a/N$ with integer $N$ does so, since $106<75\sqrt2<107$. Initialization starts at $\sigma=H$ and doubles $\sigma$ until this test on the actual model residual succeeds.

Finally, the regularization bound $H$ is supplied. The least available positive upper bound on $L$ avoids unnecessary regularization; when $L=0$, any positive $H$ is permitted. Adaptive estimation of the smoothness constant is outside the scope of this work. The best values of the remaining search constants depend on the relative costs of operator evaluations, Jacobian evaluations, and linear solves, so we use a fixed doubling factor in initialization and a fixed cubic tolerance, whose admissibility and cost have been established above.

% END sections/05_parameters.tex

\FloatBarrier

% BEGIN sections/06_conclusion.tex
\section{Concluding remarks}\label{sec:discussion}
We have described a method for monotone equations that attains the accelerated residual rate $O(T^{-4})$ of third-order methods while using only values and Jacobians of the operator, at the cost of a logarithmic factor in the oracle complexity. The operator need not be the gradient of a function, and its Jacobian need not be symmetric; we require only global monotonicity and Lipschitz continuity of the second derivative. The key ingredient is the reflected model, which uses operator values at the two points $w\pm s$ to supply the second-order Taylor information that a third-order method needs, and whose regularized equation can be solved by Newton continuation at logarithmic cost. An anchored regularization path turns these local steps into the approximate proximal points required by the accelerated Halpern iteration, and the completed-square form of the potential estimate bounds the total work of the inner solves.

Our analysis also explains the role of each algorithmic parameter. Cubic growth of the proximal step sizes balances the acceleration exponent against the cost of solving the proximal subproblems. The anchoring speed and the contraction radius are chosen jointly, within the family of reciprocal-radius schedules. The accuracy floor, the number of refinement steps, and the continuation decrement are the least conservative values that our proofs allow, and the proximal scale $\lambda$ minimizes the leading factor in our bound on the residual attainable within a given oracle budget. These choices optimize the bounds that we prove, rather than the performance of the method on any particular problem. In the small numerical tests of Appendix~\ref{app:numerics}, none of the bounds that we checked was violated, apart from rounding errors in a few local quantities, and the residual bound of Theorem~\ref{thm:main} was satisfied with a factor of at least $2.7$ to spare, while several of the local bounds were nearly attained. The same tests show that the Newton continuation phase accounts for almost all of the work, because of the small decrement $\varepsilon_c$ that our analysis requires.

Several extensions would be of interest. Our analysis assumes that an upper bound on the smoothness constant is supplied, that the operator is defined and monotone on all of $\R^n$, and that operator values and linear-system solves are exact. Constrained problems would require control of the feasibility of the reflected points $w\pm s$. An implementation based on matrix--vector products would require an analysis of inexact linear algebra, and the effect of finite precision on the cubic termination test, whose tolerance decreases with the cube of the step length, also deserves study; Appendix~\ref{app:numerics} describes how rounding errors affect this test in practice. Adaptation to an unknown smoothness constant and removal of the remaining logarithmic factor would be desirable, but these questions are outside the scope of this paper.

% END sections/06_conclusion.tex

\section*{Acknowledgments}
Both authors acknowledge the support of the National Science Foundation under grant DMS 2023239.

\section*{Authorship and use of AI}\label{sec:authorship}
\paragraph{Development and author contributions.}
This work grew out of the first author's and Ali Kavis 2022 technical report on monotone variational inequalities. In that report, the analysis of the Jacobian $\partial A(x)$ used a symmetry that can fail for a general monotone operator. 
We used GPT-6 Pro to correct that argument. 
The same AI model identified the accelerated Halpern method of Zhang et al.~\citep{zhang2026}. 
When we asked whether the rate of that method could be matched or improved, GPT-6 Pro identified a connection with the lower-order implementations of Nesterov~\citep{nesterov2021} and Kamzolov and Gasnikov~\citep{kamzolovgasnikov2020}, which led to the reflected construction and the $O(T^{-4})$ residual bound. 
We organized the argument, worked with GPT-6 Pro to sharpen the estimates and simplify the proofs, checked the mathematical results manually, and revised the manuscript. 
We used Claude Opus 5.5 to check all proofs, perform the  numerical tests, draft Appendix B with its checks of the bounds in the paper and its report on the numerical results, and clarify the writing throughout. 

We take responsibility for the results and their exposition.

\paragraph{Chronology and concurrent work.}
Our private draft of October 16, 2026, stated the $O(T^{-4})$ last-iterate residual bound and the $O(T\log(2+\kappa T))$ bound on operator evaluations, full-Jacobian evaluations, and linear solves. 
Our version November 5, 2026 developed the analysis of the reflected method. 
The project was discussed publicly in an online talk by the second author on November 6, 2026, for which a recording is available here: \url{https://youtu.be/Ww5_SuD7-u0?si=pSSdVGTI82odQ6z8}.
% On November 6, 2026, the LongTails project publicly posted a Jacobian-only method for the same class of monotone equations~\citep{longtails2026homotopy,tyurin2026longtails}. Both methods attain the same polynomial accuracy exponent. For fixed problem data, the LongTails guarantee has a squared logarithm in $1/\varepsilon$, and our reflected method has a single logarithm.
% Original editorial note on this disclosure: "added this section - please correct for accuracy.

\FloatBarrier
\appendix

% BEGIN sections/A_constants.tex
\section{Elementary estimates for the explicit constants}\label{app:scalar}
We collect here the scalar inequalities used in the proofs. They involve only fixed rational and algebraic numbers, so they do not depend on the dimension or the operator, and each can be checked by hand or in exact rational arithmetic.

\begin{lemma}[Summation bounds for the residual estimate]\label{lem:scalar-sums}
For every integer $m\ge5$, with $g_k=(1+1/k)(1+2/k)(1+3/k)/24$,
\begin{align}
 \sum_{k=2}^m g_k&\le\frac m{24}+\frac{\sqrt m}{3},\label{eq:sum-g-details}\\
 \frac1{m^3}\sum_{k=2}^m k^2&\le\frac{54}{125},\label{eq:sum-sq-details}\\
 \frac2{m^{3/2}}+\frac2{m^3}
 +\frac{35}{16m^3}\sum_{k=2}^m k^2&<\frac{57}{50}.\label{eq:constant-upper-details}
\end{align}
\end{lemma}
\begin{proof}
Since $1/x$ is decreasing, comparison with the integral gives $\sum_{k=2}^m1/k\le\log m$.
For the remaining series, we have
\[
 \sum_{k=2}^\infty k^{-2}
 \le\frac14+\frac19+\frac1{16}+\frac1{25}+\int_5^\infty x^{-2}dx
 =\frac{2389}{3600}<\frac23,
\]
and $\sum_{k=2}^\infty k^{-3}<1/8+\int_2^\infty x^{-3}dx=1/4$.
By expanding $24g_k=1+6/k+11/k^2+6/k^3$, we obtain
\[
 \sum_{k=2}^m g_k\le\frac m{24}+\frac{6\log m+47/6}{24}.
\]
It remains to show that $6\log m+47/6\le8\sqrt m$. The function $8\sqrt m-6\log m$ is increasing for $m\ge5$, and its value at $m=5$ exceeds $157/20>47/6$, because $\sqrt5>11/5$ and $\log5<13/8$.
(The latter bound follows from $e^{13/8}>5$, which holds because the first seven terms of the exponential series already give
$\sum_{j=0}^6(13/8)^j/j!>5$.)
This proves \eqref{eq:sum-g-details}.

For \eqref{eq:sum-sq-details}, we use the exact sum
\[
 m^{-3}\sum_{k=2}^m k^2=\frac13+\frac1{2m}+\frac1{6m^2}-\frac1{m^3}.
\]
Its derivative with respect to $m$ has the sign of
$-m^2/2-m/3+3$, which is negative for $m\ge5$, so the maximum over $m\ge5$ is the value $54/125$ attained at $m=5$.
Finally, since $5(179/400)^2>1$, we have $2/(5\sqrt5)<179/1000$, and therefore
\[
 \frac2{m^{3/2}}+\frac2{m^3}
 +\frac{35}{16m^3}\sum_{k=2}^m k^2
 <\frac{179}{1000}+\frac{2}{125}+\frac{35}{16}\frac{54}{125}
 =\frac{57}{50}.
\]
\end{proof}

\paragraph{The first three indices in the residual bound.}
For $m=2,3,4$, the lower expression $a_m1728^2-b_m1728$ in \eqref{eq:lower} takes the values
\[
 208872,\qquad40320,\qquad\frac{116505}{8},
\]
respectively, while the corresponding upper expressions in \eqref{eq:upper} at $R=1728$ are
\[
 \frac{43}{32}+\frac{541\sqrt2}{2},\qquad
 \frac{487}{432}+\frac{574\sqrt3}{3},\qquad
 \frac{281943}{1024}.
\]
Each upper expression is less than $400$, as we see by using $\sqrt2<10/7$ and $\sqrt3<7/4$ in the first two.
For $m\ge5$, the margin in the proof of Theorem~\ref{thm:residual} is the positive rational number
\[
 \frac{144}{35}-\frac{57}{50}-\frac{144^2}{4(44496/25)}
 =\frac{2223}{36050}.
\]
Thus the argument covers every $m\ge2$.

\paragraph{The coupling bound for small horizons.}
Let $E_T=4\sum_{t=1}^{T-1}B_t/(\eta_t/\eta_0)$, which is a rational number.
For $T=2,\ldots,10$, the exact comparisons $E_T^2<b_T^2T^3$ give the following upper bounds $b_T$ on $E_T/T^{3/2}$:
\[
\begin{array}{c|rrrrrrrrr}
T&2&3&4&5&6&7&8&9&10\\\hline
b_T&5&8&10&13&15&18&20&23&25
\end{array}
\]
For $T=1$ the sum is zero. For the long-horizon case, Lemma~\ref{lem:coupling} uses
\[
 2\sum_{t=1}^{10}\frac{B_t}{\eta_t/\eta_0}
 =\frac{9575955}{19448}<493,
 \qquad1728g_{12}=\frac{455}{4},
 \qquad\frac{94196375}{81891}<34^2.
\]

\paragraph{Predictor energy and summation.}
The constants in the completed-square energy estimate and its conversion to a bound on the predictor distances are
\[
 1+35+\frac{35}{32}+34=\frac{2275}{32},\qquad
 \frac{128}{25}\frac{2275}{32}=364.
\]
Thus the coefficient in Theorem~\ref{lem:outer-energy} satisfies
$\bigl(\sqrt{364}+1/\sqrt2\bigr)^2=729/2+2\sqrt{182}<783/2<400$.
The finite sum in the distance estimate of Section~\ref{subsec:total-analysis} satisfies
\[
 \frac9{16}T^2-\frac{(T-1)(T+2)}2=\frac{(T-4)^2}{16}\ge0.
\]

\paragraph{Anchoring constants and logarithmic comparisons.}
By squaring positive quantities, we obtain
\[
 \frac{11}{25}<\omega<\frac{221}{500},\qquad
 \alpha<\frac{11}{4},\qquad
 \vartheta\omega>\frac19,\qquad
 20\vartheta\omega>1.
\]
(For example, the bounds on $\omega$ follow from
$\omega^2=(3\sqrt{15}/16)(2-\sqrt3)$ when we isolate the radicals and square.)
We also need the following bounds on logarithms:
\begin{equation}\label{eq:parameter-log-bounds}
 \frac{79}{60}<\Theta=\log(2+\sqrt3)<\frac43,
 \qquad\log129<\frac{243}{50},\qquad
 \log(20\omega\sqrt{210})>\frac92.
\end{equation}
These bounds can be checked without floating-point evaluation of logarithms, by means of the series
\[
 \log z=2\sum_{k=0}^{n-1}\frac{w^{2k+1}}{2k+1}+R_n,
 \quad w=\frac{z-1}{z+1},\quad
 0<R_n<\frac{2w^{2n+1}}{(2n+1)(1-w^2)},\quad z>1.
\]
For $\Theta$, we use rational enclosures of $\sqrt3$ and $n=32$.
For $\log129=7\log2+\log(129/128)$, we use $n=16$ for each term.
For the last inequality, it is enough to note that
$20\omega\sqrt{210}>20(11/25)14>100$ and to verify $\log100>9/2$ by applying the same series to
$\log100=6\log2+\log(25/16)$.
All of these comparisons can be confirmed in rational interval arithmetic.

At $\lambda=1/400$, we have
$20\omega\sqrt{210}<20(221/500)(29/2)<129$, and consequently
\[
 \frac53+\frac{\log(20\omega\sqrt{210})+3/2}{3\Theta}
 <\frac53+\frac{159/25}{79/20}<\frac{82}{25}.
\]
It follows that the work bound satisfies
\[
 \mathcal B(1/400)
 <\frac{13}{2}\left(\frac{82}{25}+\frac{40}{11}\right)<45.
\]
At $\lambda=1$, the bound $\omega\sqrt{210}<7<e^2$ gives
\[
 \mathcal B(1)
 <\frac{13}{2}\left(\frac53+\frac{70}{79}+\frac{800}{11}\right)<500.
\]
For $x=\sqrt\lambda\in[1/20,1]$, we have
$K'(x)=32/\omega-1/(3\Theta x)>64-20/3>0$, so
$\mathcal B(\lambda)\le\mathcal B(1)$ on the whole interval.

For the optimization of the proximal scale in Proposition~\ref{prop:scale-choice}, the expression that determines the sign of the derivative at $x=1/20$ can be written as
\[
 \frac{8}{5\omega}-\frac53
 -\frac{\log(20\omega\sqrt{210})+7/2}{3\Theta}
 <\frac{40}{11}-\frac53-2=-\frac1{33}<0,
\]
where we used $\Theta<4/3$ and the last bound in \eqref{eq:parameter-log-bounds}.
At $x=1$, we have $32/\omega>64$, whereas
$\mathfrak a+2\mathfrak b<5/3+(2+7/2)/3<4$, so the sign is positive.
These two facts establish the unique interior minimizer in
Proposition~\ref{prop:scale-choice}.

\paragraph{Newton normalization.}
For $q\le1/33$, the bounds $\sqrt{56}<15/2$ and $14/33<1/2$ give $d(q)<8q<1/4$.
Using also $\sqrt2<10/7$, $\sqrt{14}<15/4$, and $\sqrt{3/4}>19/22$, we obtain
\[
 \frac{4511/396}{(19/22)(221/231)^2}<\frac{29}{2},\qquad
 \frac{29}{66}<\frac12.
\]
For $q\le1/100$, the sharper comparison is
\[
 \frac{3389/300}{(19/20)(197/200)^2}
 =\frac{27112000}{2212113}<13.
\]
The continuation invariant of Lemma~\ref{lem:continuation} follows from
\[
 \frac25<\left(\frac{633}{1000}\right)^2,\qquad
 \frac{(1/75+633/40000)^2}{(19/20)(39/40)}<\frac1{33^2},\qquad
 \frac{29}{2\cdot33^2}<\frac1{75}.
\]
In particular, the maximal decrement defined by \eqref{eq:components-continuation-constant} is greater than $1/40$.

\paragraph{Initialization and final refinement.}
The estimates used for the initialization phase of Algorithm~\ref{alg:components-newton} are
\[
 \frac1{110}+\frac{9}{4\cdot110^2}+\frac1{6\cdot110^3}
 <\frac1{107},\qquad
 106^2<2\cdot75^2<107^2.
\]
The first inequality implies \eqref{eq:init-bound}, while the second shows both that
$\sqrt2/107<1/75$ and that $1/107$ is the largest reciprocal-integer tolerance with this property.
During the final refinement, we have $(29/2)q_k\le29/150<1/4$.
Since $32/225<1/2<\log2$, the product bound for the metrics is less than two,
and the product bounds for the step lengths follow in the same way.
The quadratic form in the comparison of model values has determinant
$65/48-18/16=11/48>0$.
Finally, since $9/4+\sqrt{10}/50<3$, the bound $q_0\le1/75$ at the start of the final refinement yields
$a<3(j\psi+H\psi^3)$, and hence the bound $\kappa_0\le370(1+Z)$ in the proof of Theorem~\ref{thm:inner}.

% END sections/A_constants.tex

% BEGIN sections/B_numerics.tex
\section{Numerical tests of the algorithms and the bounds}\label{app:numerics}
We implemented Algorithms~\ref{alg:components-outer}--\ref{alg:components-newton} and ran them on small test problems for which a zero $x^\star$ and a valid bound $H\ge L$ are known. The purpose of these tests is to check the analysis, not to assess the method as a practical solver. Along each run, we compared the quantities that appear in the results of Section~\ref{sec:analysis} with the bounds claimed for them, and we recorded the work done at each level of the method. We also show how the residual decreases with the outer iteration count and with the number of linear solves. The tests cover only part of the range of problems and parameters that we planned; Section~\ref{app:numerics-runs} states which runs were completed.

\subsection{Implementation and checks}\label{app:numerics-impl}
The routines were implemented in Python, using NumPy with dense float64 linear algebra. Algorithms~\ref{alg:components-outer}--\ref{alg:components-newton} were implemented exactly as stated in Section~\ref{sec:components-overview}, with the constants \eqref{eq:components-local-constants} and \eqref{eq:components-epsilon-explicit}, in runs with a supplied distance bound ($\mathcal C=\varnothing$). The distance-doubling wrapper, Algorithm~\ref{alg:components-adaptive}, was not tested. Values and Jacobians of $A$ were computed from closed-form expressions, and every evaluation was counted, so that $N_A$, $N_{\partial A}$, $N_{\rm lin}$, and $N_{\rm FD}$ have the meanings given in Section~\ref{subsec:components-accounting}. No safeguards were added to the algorithms, except that the test code stopped the final refinement loop of Algorithm~\ref{alg:components-newton} after 60 steps; this limit was reached only in the stress test described below.

Some quantities that appear in the analysis are not computed by the algorithms: the zero $z_\nu$ of each local operator, the exact proximal point $P_{\eta_t}(x_t)$, and the normalized residual $q_\sigma(s)$ defined in \eqref{eq:normalized}. We computed these quantities separately, by Newton's method applied to the strongly monotone equations $F(z)=0$ and $G_t(z)=0$ and by a dense factorization of $\Smat_\sigma(s)$. These computations are not included in the oracle counts and do not affect the iterates. For each inequality that we checked, we recorded the ratio of the observed left-hand side to the claimed right-hand side; a ratio at most one means that the inequality held. Identities were checked by their relative error. The constants were evaluated separately, giving $c_\star\simeq1.3770607$, $\vartheta\simeq0.2679492$, $\alpha\simeq2.7320508$, $\omega\simeq0.4411128$, $\varepsilon_c\simeq0.0250287$, $\mathcal B(1)\simeq485.19$, and $\mathcal B(1/400)\simeq44.61$, in agreement with the values stated in the paper.

\subsection{Test problems}\label{app:numerics-problems}
Each test operator has the form
\begin{equation}\label{eq:numerics-operator}
 A(x)=K(x-x^\star)+\nabla f(x)-\nabla f(x^\star),
 \qquad f(x)=\sum_{i=1}^m\phi(a_i^\top x),
\end{equation}
where $K\in\R^{n\times n}$ is skew-symmetric and $\phi$ is convex. Since $\partial A(x)=K+\sum_i\phi''(a_i^\top x)a_ia_i^\top$ has a positive semidefinite symmetric part, $A$ is monotone, and $A(x^\star)=0$ by construction. We use three choices of $\phi$:
\begin{itemize}[nosep]
\item \emph{logistic}: $\phi(\tau)=\log(1+e^\tau)$;
\item \emph{quartic}: $\phi(\tau)=\tau^4/4$;
\item \emph{linear}: $m=0$, so that $A(x)=K(x-x^\star)$ and $L=0$.
\end{itemize}
The data are random, with fixed seeds. The matrix $K$ is the skew-symmetric part of a matrix with independent standard normal entries, scaled to a prescribed spectral norm. The solution $x^\star$ is a random unit vector, and $x_0=x^\star+d_0\bar d$, where $\bar d$ is a random unit vector and $d_0=\|x_0-x^\star\|$ is prescribed. The vectors $a_i$ have random directions and norms drawn uniformly from $[0.5,1.5]$.

For these operators, $\partial^2A(x)[u,v]=\sum_i\phi'''(a_i^\top x)(a_i^\top u)(a_i^\top v)a_i$, so $L$ is at most $\sup|\phi''''|$ times the largest value of $\sum_i|a_i^\top h|\,|a_i^\top u|\,|a_i^\top v|\,|a_i^\top z|$ over unit vectors $h,u,v,z$. For the logistic function, $\phi''''(\tau)=p(1-p)\bigl(1-6p(1-p)\bigr)$ with $p=1/(1+e^{-\tau})$; since $p(1-p)\in(0,1/4]$, we have $|\phi''''|\le1/8$, and we used the simple bound $H=\tfrac18\sum_i\|a_i\|^4$. For the quartic, $\phi''''=6$. By the Cauchy--Schwarz inequality, the sum above is at most $\max_i\|a_i\|^2\,\lambda_{\max}\bigl(\sum_ia_ia_i^\top\bigr)$, and we used $H=6\max_i\|a_i\|^2\lambda_{\max}\bigl(\sum_ia_ia_i^\top\bigr)$. For the linear operators, any $H>0$ is valid, and we used $H=1$. To see how conservative these bounds are, we computed lower estimates of $L$ by sampling (logistic) or by a power iteration for $6\max_{\|u\|=1}\sum_i(a_i^\top u)^4$, which equals $L$ for the quartic. These estimates, given in Table~\ref{tab:numerics-problems}, show that $H$ is at most $1.4$ to $4.7$ times $L$ on the nonlinear problems.

Table~\ref{tab:numerics-problems} lists the six problems. The first three are mild: $\|K\|$ is small relative to $HD^2$, and so is $\eta_0\|\partial A(x_0)\|=\lambda\|\partial A(x_0)\|/(HD^2)$, where we take $\lambda=1$ and $D=d_0$. The last three have a larger skew-symmetric part and a smaller initial distance, so that $\eta_0\|\partial A(x_0)\|$ is of order one or larger. In these ``stiff'' problems, the proximal subproblems are far from trivial from the first iteration on, and the anchoring stages and Newton continuation are exercised throughout the run.

\begin{table}[htbp]
\centering\small
\caption{Test problems. Here $d_0=\|x_0-x^\star\|$, $\eta_0=1/(Hd_0^2)$ (that is, $\lambda=1$ and $D=d_0$), and the last column gives a lower estimate of $L$ when one was computed.}
\label{tab:numerics-problems}
\begin{tabular}{@{}llrrrrrrr@{}}
\toprule
Problem & $\phi$ & $n$ & $m$ & $\|K\|$ & $d_0$ & $H$ & $\eta_0\|\partial A(x_0)\|$ & $L\ge$\\\midrule
(a) & logistic & 8 & 12 & 1 & 3 & 2.33 & 0.063 & 0.49\\
(b) & linear & 10 & 0 & 2 & 3 & 1 & 0.22 & 0\\
(c) & quartic & 6 & 8 & 1 & 2 & 14.6 & 0.093 & 10.2\\[2pt]
(a$'$) stiff & logistic & 12 & 16 & 20 & 1 & 3.20 & 6.4 & --\\
(b$'$) stiff & linear & 10 & 0 & 100 & 2 & 1 & 25 & 0\\
(c$'$) stiff & quartic & 6 & 8 & 30 & 1 & 43.1 & 0.71 & 23.9\\
\bottomrule
\end{tabular}
\end{table}

\subsection{Runs and coverage}\label{app:numerics-runs}
We planned to run every problem with $D\in\{d_0,2d_0\}$, $\lambda\in\{1,1/400\}$, and $T\in\{4,8,16,32,64\}$, with all checks enabled. This sweep stopped early because of an error in the test script (not in the algorithms), and it has not yet been repeated. The following runs were completed with all checks enabled:
\begin{itemize}[nosep]
\item problems (a) and (b), with all four combinations of $D$ and $\lambda$, at $T=4$ and $T=8$;
\item problems (a), (a$'$), (b$'$), and (c$'$), with $\lambda=1$ and $D=d_0$, at $T=32$. Only the residual ratio and the number of float64 violations were saved for (a$'$), so it is omitted from Table~\ref{tab:numerics-checks};
\item a stress test of Algorithm~\ref{alg:components-newton} alone: 120 calls on the local operators of problems (a), (b), and (b$'$), from random centers $w$, with $\nu$ drawn from $[10^{-4},10^3]\cdot\max\{H,1\}$ and $\|w-z_\nu\|$ from $[10^{-5},10]$. These calls reach regimes, such as very large $\|\partial F(w)\|^3/(H\|F(w)\|^2)$, that the full runs do not.
\end{itemize}
The checked runs therefore do not include problem (c), the values $\lambda=1/400$ and $D=2d_0$ at $T\ge16$, or the horizon $T=64$. A seventh problem, with a single logistic term for which $H=L$ exactly, was set up but not run. Separately, all six problems were run with $\lambda=1$, $D=d_0$, and $T\in\{8,16,32,64\}$, recording only residuals and oracle counts (without the reference computations of $z_\nu$ and $P_{\eta_t}(x_t)$). These runs, which include problem (c) and $T=64$, are the source of Figures~\ref{fig:numerics-iterations} and~\ref{fig:numerics-work}.

\subsection{Observed and claimed bounds}\label{app:numerics-checks}
Table~\ref{tab:numerics-checks} gives the largest ratio of an observed quantity to its claimed bound over all completed runs with checks, together with the stress test where it applies. For problem (a) the column includes the run with $T=32$. A dagger marks a float64 ratio greater than one that is caused by rounding error, as explained below; with this exception, every inequality held in every instance. In addition to the inequalities in the table, we checked the other intermediate inequalities of Sections~\ref{subsec:outer-analysis}--\ref{subsec:anchored-analysis}, including the residual--error coupling of Lemma~\ref{lem:coupling}, the movement along the anchored path (Lemma~\ref{lem:root-path}), the metric comparisons \eqref{eq:newton-metric} and \eqref{eq:positive}, and the bound $\kappa_0\le370(1+Z)$ in the proof of Theorem~\ref{thm:inner}. All of these held, with ratios at most one.

\begin{table}[htbp]
\centering\small
\caption{Largest ratio of observed quantity to claimed bound. A dash means that the quantity was not checked for that problem; a dagger marks a float64 value that exceeds one only because of rounding (see the text).}
\label{tab:numerics-checks}
\begin{tabular}{@{}p{.50\linewidth}llll@{}}
\toprule
Claim & (a) & (b) & (b$'$) & (c$'$)\\\midrule
$\|A(u_t)\|\le1728HD^3/(\lambda(t+1)^4)$ for every $t$ (Theorem~\ref{thm:main}) & 0.286 & 0.086 & 0.280 & 0.280\\
$N_{\rm FD}<\mathcal B(\lambda)T$ \eqref{eq:main-fd} & 0.123 & 0.123 & 0.0103 & 0.0103\\
$\|e_t\|\le\delta_T$ \eqref{eq:components-proximal-certificate} & 0.978 & 0.559 & 0.973 & 0.973\\
Outer radius bounds \eqref{eq:outer-radius} & 0.50 & 0.50 & 0.50 & 0.50\\
Potential identity \eqref{eq:potential-identity}, relative error & ${\le}4{\times}10^{-16}$ & ${\le}4{\times}10^{-16}$ & ${\le}4{\times}10^{-16}$ & ${\le}4{\times}10^{-16}$\\
$\sum_{t\ge1}(t+1)^2r_t^2<400D^2$ \eqref{eq:predictor-energy} & 0.019 & 0.021 & 0.064 & 0.053\\
$\|F(z)+H\|s\|^2s\|\le(H/4)\|s\|^3$ \eqref{eq:step-error} & 0.086 & $9{\times}10^{-5}$ & 7.24$^\dagger$ & 0.172\\
$\|s\|\le(4/\sqrt{15})\|w-z_\nu\|$ \eqref{eq:step-length} & 0.968 & 0.968 & 0.968 & 0.968\\
$\|z-z_\nu\|\le(c_\star H/\nu)\|w-z_\nu\|^3$ \eqref{eq:step-cubic} & 0.724 & 0.724 & 0.384 & 0.697\\
$q_\sigma(s)\le1/33$ before every Newton step & 0.49 & 0.49 & 0.58 & 0.57\\
$q_\sigma(s^+)\le(29/2)q_\sigma(s)^2$ \eqref{eq:newton-contract} & 0.052 & 0.053 & $1.6{\times}10^4$$^\dagger$ & 3.0$^\dagger$\\
$q_{\sigma_0}(s)\le\sqrt2/107$ after initialization & 0.70 & 0.60 & 0.70 & 0.70\\
$q_\sigma(s)<1/75$ after each continuation step & 0.009 & 0.012 & 0.018 & 0.017\\
Initialization tests $\le1+\lceil\log_2(110^3\max\{1,Z\})\rceil$ & 1 & 1 & 1 & 1\\
Continuation steps $\le\lceil\log(\sigma_0/H)/(-\log(1-\varepsilon_c))\rceil$ & 1 & 1 & 1 & 1\\
$N_{\rm FD}^{\rm inner}<(2\alpha+1)(M+2r/\rho)$ \eqref{eq:explicit-inner-count} & 0.464 & 0.464 & 0.297 & 0.297\\
\bottomrule
\end{tabular}
\end{table}

The bounds on the outer iteration and on the total work hold with a wide margin. The residual is at most $0.29$ times the bound of Theorem~\ref{thm:main} in the checked runs (and at most $0.37$ times the bound in the runs with $T=64$ of Section~\ref{app:numerics-figures}), the weighted predictor energy is less than $7\%$ of its bound, and the number of reflected steps is at most $12\%$ of $\mathcal B(\lambda)T$, and about $1\%$ at $T=32$. By contrast, several local bounds are nearly attained. The largest ratio for the step-length bound \eqref{eq:step-length} is $0.968$, which means that $\|s\|$ was almost equal to $\|w-z_\nu\|$; this is what one expects when the step is accurate, and the factor $4/\sqrt{15}\simeq1.033$ allows only about $3\%$ more. The acceptance test $\|e_t\|\le\delta_T$, the bound $M_t\le5/3+\log_+(\rho_t/\delta_T)/(3\Theta)$ on the refinement lengths (largest ratio $0.998$), and the bound \eqref{eq:q-change} on the change of $q_\sigma$ under a reduction of $\sigma$ (largest ratio $0.898$) are also close to tight.

The counts of initialization tests and continuation steps in Algorithm~\ref{alg:components-newton} equal their bounds. For continuation this is a matter of arithmetic, since the loop reduces $\sigma$ from $\sigma_0$ to $H$ by the fixed factor $1-\varepsilon_c$. In the checked runs of Algorithm~\ref{alg:components-outer}, the final refinement phase took no steps: the certificate \eqref{eq:components-model-certificate} already held when continuation ended.

\paragraph{Rounding errors.}
In the late inner steps of the stiff problems, the step length $\psi=\|s\|$ becomes so small that rounding errors in the model residual, of order $10^{-14}$ (roughly the machine precision times $\|\partial F(w)\|\,\|w\|$), exceed $H\psi^3$. Local quantities computed in float64 then exceeded their bounds in a few cases. The bound $q_\sigma(s^+)\le(29/2)q_\sigma(s)^2$ was exceeded in 2508 of 160310 Newton steps on problem (b$'$), in 15 steps on (a$'$), in 2 steps on (c$'$), and in about $1$--$4\%$ of the steps in the stress test; the bounds \eqref{eq:step-error} and \eqref{eq:step-residual} were exceeded in 6 and 4 steps on (b$'$). We replayed 50 of these steps from the same float64 state in 34-digit arithmetic. For the Newton steps, the hypothesis $q_\sigma(s)\le1/33$ of Lemma~\ref{lem:newton} held in every replay, and the exact ratio was at most $2\times10^{-11}$. For the bounds of Lemma~\ref{lem:step-contract}, the replay showed either that the exact ratios were at most one, or that the certificate \eqref{eq:components-model-certificate} was false in exact arithmetic, so that the float64 test had been passed only because of rounding and the hypothesis of the lemma did not hold. None of these cases is therefore a counterexample to the analysis. In two stress-test calls on problem (b$'$), with $Z=\|\partial F(w)\|^3/(H\|F(w)\|^2)\approx10^{12}$ and $\psi\approx10^{-6}$, the float64 certificate was never satisfied, and the final refinement stopped at the 60-step limit; in exact arithmetic, the same refinement ends after one step, within the bound of four steps given by the analysis. The quantities checked at the outer level are far above the rounding level and are not affected. We conclude that an implementation in floating-point arithmetic needs a safeguard on the final refinement loop, such as an iteration limit or a test that stops at the rounding level, as noted in Section~\ref{sec:discussion}.

% Embedded vector plots from the numerical appendix.
% The filecontents blocks write the two plot PDFs on first compilation.

% End of embedded figures.

\subsection{Residual and work}\label{app:numerics-figures}
\begin{figure}[htbp]
\centering
\includegraphics[width=\linewidth]{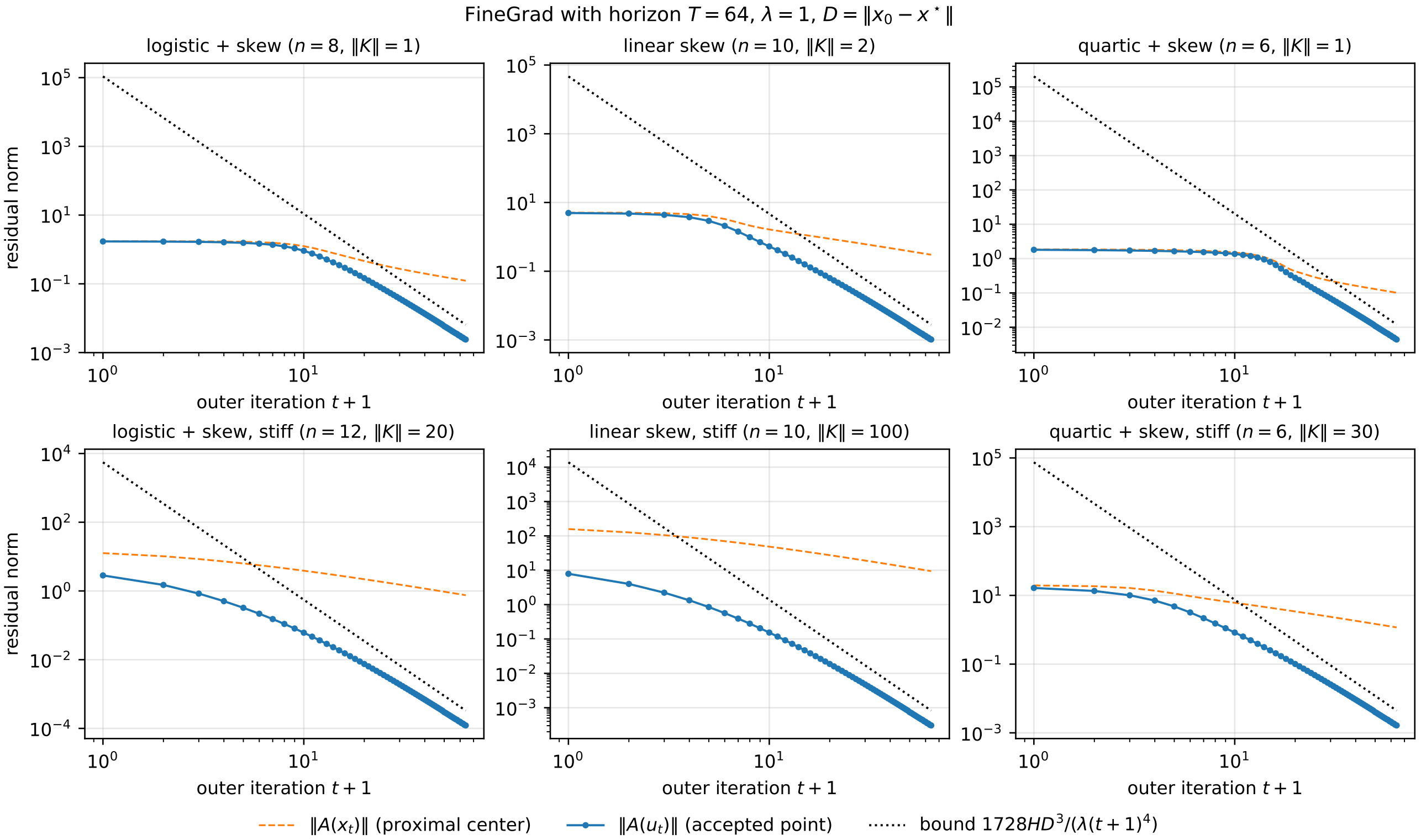}
\caption{Residual against the outer iteration count for runs of Algorithm~\ref{alg:components-outer} with $T=64$, $\lambda=1$, and $D=\|x_0-x^\star\|$, on the six problems of Table~\ref{tab:numerics-problems}. The top row shows the mild problems (a)--(c), and the bottom row the stiff problems (a$'$)--(c$'$). The dotted line is the bound of Theorem~\ref{thm:main}.}
\label{fig:numerics-iterations}
\end{figure}

Figure~\ref{fig:numerics-iterations} shows the residual $\|A(u_t)\|$ at the accepted points and the residual $\|A(x_t)\|$ at the proximal centers along runs with $T=64$, $\lambda=1$, and $D=d_0$, together with the bound $1728HD^3/(\lambda(t+1)^4)$ of Theorem~\ref{thm:main}. The residual at the accepted points stays below the bound at every iteration, by a factor of at least $2.7$. On the mild problems, the residual changes little over the first 4--15 iterations. The reason is that $\eta_0\|\partial A(x_0)\|$ is small for these problems (Table~\ref{tab:numerics-problems}), so the early proximal steps are short. Since $\eta_t$ grows like $t^3$, the residual begins to decrease rapidly once $\eta_t\|\partial A\|$ is of order one; for problem (a), this happens near $t=10$. On the stiff problems, $\eta_0\|\partial A(x_0)\|$ is already of order one or larger, and the residual decreases from the first iteration. Over the second half of each run, the slope of $\log\|A(u_t)\|$ against $\log(t+1)$ is about $-3.6$. This is slightly less steep than the slope $-4$ of the bound, so the ratio of the residual to the bound increases slowly with $T$ in this range, from at most $0.09$ at $T=8$ to $0.29$ at $T=32$ and $0.37$ at $T=64$. The residual at the proximal centers decreases much more slowly, roughly like $1/t$, because $x_t=(1-\beta_t)u_{t-1}+\beta_tx_0$ keeps the weight $\beta_t=4/(t+4)$ on the starting point. The accelerated rate holds at the points $u_t$, not at the centers, and this is why Algorithm~\ref{alg:components-outer} returns $u_{T-1}$.

\begin{figure}[htbp]
\centering
\includegraphics[width=\linewidth]{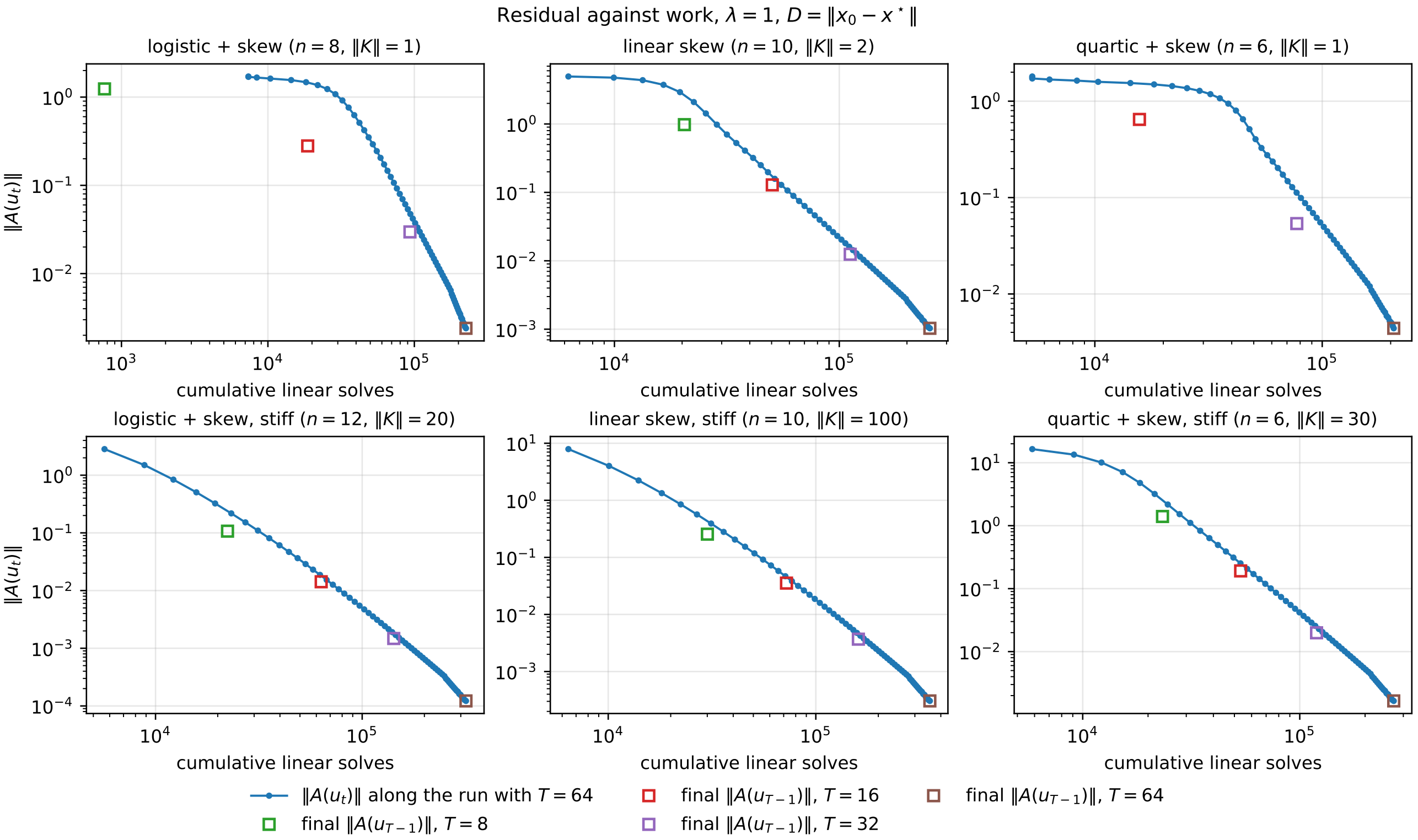}
\caption{Residual $\|A(u_t)\|$ against the cumulative number of linear solves, for the runs of Figure~\ref{fig:numerics-iterations} ($T=64$, line), and the final residual $\|A(u_{T-1})\|$ and total number of linear solves of runs with $T=8$, $16$, $32$, and $64$ (squares). The run of problem (c) with $T=8$ performs no linear solves and is not shown.}
\label{fig:numerics-work}
\end{figure}

Figure~\ref{fig:numerics-work} shows the residual $\|A(u_t)\|$ against the cumulative number $N_{\rm lin}$ of Newton linear solves along the same runs, together with the final residuals of separate runs with $T=8$, $16$, $32$, and $64$. Because the tolerance $\delta_T=D/T^{3/2}$ depends on $T$, a run with a shorter horizon is not a prefix of the run with $T=64$, so we show its final point separately. The numbers of operator and Jacobian evaluations are each about $2N_{\rm lin}$, as expected from Algorithm~\ref{alg:components-newton}, which evaluates $F$ and $\partial F$ at the two points $w\pm s$ for each Newton step. Over the second half of each run with $T=64$, the slope of $\log\|A(u_t)\|$ against $\log N_{\rm lin}$ is between $-3.5$ and $-3.35$. This is slightly less steep than the slope against $t$, because the work per outer iteration grows slowly along the run.

Almost all of the work is done in the continuation phase of Algorithm~\ref{alg:components-newton}. Each run with $T=64$ took $324$ reflected steps, about $5T$, which is far below the bound $\mathcal B(1)T\approx485T$, and between $226$ and $244$ of these steps called Algorithm~\ref{alg:components-newton}; the others returned at the floor test \eqref{eq:components-floor}. Each call, however, took many Newton steps: between $900$ and $1450$ on average, depending on the problem, and between $300$ and $1750$ in individual calls in the checked runs. Initialization ended with $\sigma_0/H$ between $2^{27}$ and $2^{57}$, and the number of continuation steps was about $39.5\log(\sigma_0/H)$, in agreement with the factor $1/[-\log(1-\varepsilon_c)]\simeq39.45$. The logarithmic factor in Theorem~\ref{thm:main} is therefore large in practice, and the conservative decrement $\varepsilon_c$, which our analysis requires, accounts for most of it. A larger, damped, or adaptive reduction of $\sigma$ would probably reduce this cost considerably, but it would need a different analysis.

The squares in Figure~\ref{fig:numerics-work} show how the horizon affects the work. On the stiff problems, they lie close to the line, so a run with a shorter horizon does about the same work as the longer run to reach the same residual. On the mild problems, a run with a short horizon reaches its final residual with less work than the run with $T=64$. For example, on problem (a), the run with $T=8$ uses $766$ linear solves to reach residual $1.24$, while the run with $T=64$ needs about $2.5\times10^4$ linear solves to reach the same residual. With a short horizon, the tolerance $\delta_T$ is larger, and most reflected steps return at the floor test without calling Algorithm~\ref{alg:components-newton}: 31 of the 32 reflected steps on problem (a) and all 32 on problem (c) when $T=8$.

% END sections/B_numerics.tex

\FloatBarrier

% BEGIN sections/references.tex

% END sections/references.tex

\end{document}